\documentclass[11pt]{amsart}
\usepackage[margin=1.1in]{geometry}
\usepackage{amsmath,amssymb,amsthm,mathtools}
\usepackage{booktabs,enumitem,array,longtable}
\usepackage{tikz}
\usepackage[hidelinks]{hyperref}
\hypersetup{pdftitle={Finiteness of central configurations of six bodies in the plane for all positive masses},
  pdfauthor={Tejasvi Singh Tomar}}

\newtheorem{theorem}{Theorem}[section]
\newtheorem{lemma}[theorem]{Lemma}
\newtheorem{proposition}[theorem]{Proposition}
\newtheorem{corollary}[theorem]{Corollary}
\theoremstyle{definition}
\newtheorem{definition}[theorem]{Definition}
\theoremstyle{remark}
\newtheorem{remark}[theorem]{Remark}
\newtheorem{example}[theorem]{Example}
\numberwithin{equation}{section}
\newcommand{\R}{\mathbb{R}}
\newcommand{\C}{\mathbb{C}}
\newcommand{\Q}{\mathbb{Q}}
\newcommand{\cZ}{\mathcal{Z}}
\newcommand{\cW}{\mathcal{W}}
\newcommand{\ord}{\operatorname{ord}}
\newcommand{\re}{\operatorname{Re}}
\newcommand{\im}{\operatorname{Im}}
\newcommand{\lean}[1]{\nolinkurl{#1}}
\newcommand{\lc}[2]{[#1]_{#2}}
\newcommand{\cert}{\ensuremath{^{\dagger}}}

\newcommand{\NumDiagrams}{82{,}712}
\newcommand{\NumClasses}{191}
\newcommand{\NumCells}{91{,}273}
\newcommand{\NumCellClasses}{69}
\newcommand{\NumSingle}{52{,}432}
\newcommand{\NumOneSign}{18{,}220}
\newcommand{\NumShort}{70{,}652} %
\newcommand{\NumLeft}{20{,}621}
\newcommand{\NumLeftSeven}{7{,}942}
\newcommand{\NumLeftEleven}{6{,}529}
\newcommand{\NumLeftOther}{5{,}792}
\newcommand{\NumWhole}{1{,}128}
\newcommand{\NumConj}{477}
\newcommand{\NumTriangleCells}{3{,}134}
\newcommand{\NumEnergy}{376} %
\newcommand{\NumCombined}{651} %
\newcommand{\NumBalance}{26} %
\newcommand{\NumCases}{eighteen} %
\newcommand{\FilesNFz}{25.1}\newcommand{\ShareNFz}{$33.7\pm1.1$}
\newcommand{\FilesNFn}{53.6}\newcommand{\ShareNFn}{$28.7\pm1.0$}
\newcommand{\FilesNFe}{0.006}\newcommand{\ShareNFe}{$<0.5$}
\newcommand{\FilesNFd}{0.77}\newcommand{\ShareNFd}{$0.32\pm0.07$}
\newcommand{\FilesTNa}{3.79}\newcommand{\ShareTNa}{$1.3\pm0.1$}
\newcommand{\FilesTNb}{1.22}\newcommand{\ShareTNb}{$1.3\pm0.1$}
\newcommand{\FilesTNc}{32.4}\newcommand{\ShareTNc}{$7.8\pm0.4$}
\newcommand{\FilesSS}{4.08}\newcommand{\ShareSS}{$7.3\pm0.7$}
\newcommand{\FilesEEIp}{1.17}\newcommand{\ShareEEIp}{$1.7\pm0.2$}
\newcommand{\FilesEEIs}{0.73}\newcommand{\ShareEEIs}{$1.1\pm0.2$}
\newcommand{\FilesEEII}{0.0004}\newcommand{\ShareEEII}{$<0.001$}
\newcommand{\FilesEEIIIk}{0.0006}\newcommand{\ShareEEIIIk}{$<0.001$}
\newcommand{\FilesEEIIIx}{9.21}\newcommand{\ShareEEIIIx}{$10.7\pm0.7$}
\newcommand{\FilesEEIV}{20.1}\newcommand{\ShareEEIV}{$6.0\pm0.4$}
\newcommand{\FilesNE}{0.083}
\newcommand{\FilesSEc}{0.001}
\newcommand{\FilesFS}{0.048}
\newcommand{\FilesOth}{0.033}
\newcommand{\FilesFol}{0.042}\newcommand{\ShareFol}{$<0.5$}
\newcommand{\TheoremName}{N6Final.\allowbreak AllMassesW4.\allowbreak mainTheorem6\_\allowbreak all\_\allowbreak masses}
\newcommand{\NumFiles}{152{,}435{,}735} %
\newcommand{\NumFilesOld}{152{,}434{,}230}
\newcommand{\NumFilesNew}{1{,}505}
\newcommand{\NumTB}{127}
\newcommand{\NumPacked}{16{,}410}
\newcommand{\NumSample}{16{,}788}
\newcommand{\NumLoaded}{202{,}019}
\newcommand{\SampleBound}{5{,}600}
\newcommand{\SampleAll}{about $27{,}000$} %
\newcommand{\NumHoursNew}{7.5 million}
\newcommand{\NumHoursErr}{2.4 percent} %
\newcommand{\NCALC}{11{,}641{,}284{,}761}
\newcommand{\NanodaText}{\lean{nanoda} took as given the theorems that a file takes from others. By December~28, 2026, it had also accepted the logic of 64{,}758{,}763 further files, with their closed calculations taken as stated, 1{,}681{,}597 of them with the large definitions of other files given by their types only. It refused none that it got with every definition written out. For 15{,}403 files it settled nothing: it ran out of time or memory, met a limit of its own, was stopped with its batch, or got only a shortened file, with definitions left out. For 12{,}433 of them it rejected such a shortened file. A missing definition can make it reject a right file, but not accept a wrong one. 402 were too large to be written for it, and the other 84{,}423{,}475 files were not given to it.\par \lean{nanoda} has also read the top of the proof, from the main theorem down: 44{,}489 theorems, which derive the main theorem from 61{,}404 statements that are proved in 10{,}426 files further down, and from 4{,}546 statements of Mathlib. It accepted all of these theorems and refused a wrong one that had been planted. The 61{,}404 statements themselves are not covered by this: for them there is Lean's kernel in every file, and \lean{nanoda}, with all calculations, in 10{,}397 of the 10{,}426 files by December~28, 2026; these hold 61{,}374 of the statements. The rest of the proof lies below these files.}
\newcommand{\NanodaSample}{$2{,}509$ further files}
\newcommand{\NanodaRow}{; 54{,}650 others; and 3{,}179{,}028 files that contain no closed calculation (see below), so that nothing in them was taken as stated} %
\newcommand{\CommandText}{291{,}146 files contain commands that start a search while Lean compiles the file, and the kernel checks what the search finds. The release contains the programs that these commands start, some in several forms. If a search left a part open, Lean would report an error in 183{,}746 of these files; in the other 107{,}400 it would report none, and a theorem can be missing. Then another form of the program is needed, or more time. We ran the searches alone, without Lean, for 104 files whose programs have several forms, drawn from ten groups of such files: for 98 the usual form found all that our file has, and for the other six another form did.}
\newcommand{\MakeText}{The program of the release put 1{,}220 of the assembled files together again from their compiled parts, 300 of them drawn at random and the 920 others for which a script in the first version of the release gives a wrong file; our own files were not made with this script. All have the published SHA-256 sum of the file as we keep it.}
\newcommand{\LeanVersion}{4.35.0}
\newcommand{\MathlibVersion}{v4.35.0}
\newcommand{\KiteHours}{4.7} %
\newcommand{\InMinkHours}{1.5} %
\newcommand{\RunADate}{By December 26, 2026,} %
\newcommand{\DataDOI}{10.5281/zenodo.25707532} %
\newcommand{\AllVersionsDOI}{10.5281/zenodo.25666395} %
\newcommand{\RepoURL}{https://github.com/tejasvi/smale6-six-bodies}
\newcommand{\RebuildDOI}{10.5281/zenodo.25680065}
\newcommand{\DataAvailability}{The release that belongs to this paper consists of the deposits \url{https://doi.org/\DataDOI} (all versions: \url{https://doi.org/\AllVersionsDOI}) and \url{https://doi.org/\RebuildDOI} and the repository \url{\RepoURL}. The first deposit contains the statement of the theorem in Lean; the last Lean text, which puts the proof together; the Lean sources of the computations that a reader can check; the Lean statements, with all their definitions, of the main results on which the last part of the proof rests, among them the large cases of Table~\ref{tab:cases}; the full systems of equations for the type (C) of diagram~$7$, for diagram~$47$ and for the last step of Proposition~\ref{prop:twenty} (folder \texttt{other-fields}); the list of the \NumCells{} cells, with the reasons of Proposition~\ref{prop:short} and of \S\ref{ss:others} and a program that counts the numbers of Sections~\ref{sec:diagrams} and~\ref{sec:triangles} from it; a dictionary between our notation and that of the files; and a list of all files of the proof with their checksums and imports, with a program that checks this list. What is needed to rebuild the proof is in the second deposit and in the repository: the Lean texts of the files that do not belong to a large family; for the families the programs with their tables, or the Lean texts; a table of these families; the list of the sums with which a compiled file can be compared; the programs of the author that assembled and checked the files; and a description of how the proof is rebuilt. The Lean texts of the families are packed. The packs and the large tables of the programs are on the page ``Releases'' of the repository, under \texttt{texts-v1}, \texttt{texts-v2}, \texttt{short-files-v1} and \texttt{tables-v1}. The repository (tag v1.1) also holds the files of the first deposit, without the list of all files.}
\newcommand{\ToolsStatement}{Generative AI tools were used to write code, run analyses and draft text; the author directed the work and takes full responsibility for its content.}
\newcommand{\RestText}{For each of the files in the first row of Table~\ref{tab:checks} one of three things has been shown. For 81{,}419{,}383 files the command with which Lean was called was read, or the programs that may have called it, as they were kept. For 48{,}429{,}746 files the command was not looked up one by one, but the scripts, commands and logs that were kept where they were compiled were searched. Neither way showed a case in which one of these files was compiled with the option that turns the kernel's check off. The other 22{,}570{,}196 files were checked again by the kernel with all their calculations, the last of them on December 27, 2026, and none was refused. One of these three things has also been shown for each of the 5{,}089{,}217 files from which the 16{,}410 assembled files were made.}
\newcommand{\GBAll}{1{,}760}
\newcommand{\GBMin}{3}
\newcommand{\GBMax}{48}
\newcommand{\GBHalf}{9}
\newcommand{\GBLists}{19}
\newcommand{\NumLib}{360{,}565} %
\newcommand{\NumGen}{152{,}058{,}760} %
\newcommand{\ShareProg}{$82.1$} %
\newcommand{\ShareSearch}{$0.1$} %
\newcommand{\SearchFailText}{In rare cases such a search ends without data. We ran all $112{,}043$ searches once, in a shorter form that uses only their last step, and $832$ of them ended in this way; the release contains our texts of the $23{,}546$ files that belong to them.}
\newcommand{\ShareBox}{$0.3$} %
\newcommand{\ShareText}{$17.5$} %
\newcommand{\HeadShare}{$19.5$} %
\newcommand{\SuchComments}{, apart from such comments and paths}
\newcommand{\NumCaseLib}{3{,}755} %
\newcommand{\NumCaseSame}{4{,}846}
\newcommand{\NumCaseOther}{36}
\newcommand{\NumCaseFiles}{4{,}882}
\newcommand{\LibTestText}{For 357{,}895 of the files that belong to no family we set out to compile the text again, each over our compiled files below it. For 327{,}198 of them we found the same definitions, statements and proofs as ours, by a comparison that reads by their content the helpers that Lean numbers itself, and leaves out some details, which the release names. For 71 this is not so; a table in the release says what differs. In 42 of these the text of the release was a wrong copy, and the release also contains the right one; in the other 29 every statement and every definition is the same but for names and helpers that Lean makes itself. The other 30{,}626 were not compiled to the end: some needed too much memory or time, most were not reached. We drew 3{,}000 of the 327{,}198 at random and compared them in full, with such helpers read by their content: 2{,}998 are the same, and two were not compiled to the end in this second run.}
\newcommand{\NumSixTexts}{28{,}521}
\newcommand{\NumSixHeads}{279}
\newcommand{\NumProgFiles}{124{,}863{,}175} %
\newcommand{\NumProgCompared}{124{,}769{,}411} %
\newcommand{\ProgTestSome}{As a test, the programs wrote \NumProgCompared{} of the \NumProgFiles{} files of their families again, at least one of each family,{} and each text was the same as ours, byte for byte\SuchComments. Files for which a program gave another text are not among them; they are counted with the texts, except for $23$ that we know of. The release contains our texts of all these files, and of those that were not compared.}
\newcommand{\ProgTest}{\ProgTestSome}
\newcommand{\SearchTestText}{We searched the data of 308 boxes anew. For two of them the programs found nothing in the time that they give themselves. For 99 all files came out the same as ours, byte for byte. For the other 207 the programs found other data, with the same statement at the top. We compiled the files of 53 of these boxes, and Lean accepted all of them; the others were not compiled.} %
\newcommand{\NumDrawn}{300} %
\newcommand{\NumRebuilt}{296} %
\newcommand{\NumNotRebuilt}{four} %
\newcommand{\WhyNotRebuilt}{stand on two large families whose files alone would have taken about $9{,}000$ vCPU-hours, and on nine files for each of which Lean needs more than four and a half hours} %
\newcommand{\NumRebuiltTotal}{49{,}570} %
\newcommand{\RebuiltCounts}{39{,}522 are the same as ours byte for byte, 2{,}349 more are the same in the layout in which we keep them, 7{,}641 more have the same content, three more have the same statements, and 55 agree in none of these. Of these 55 files, 53 differ from ours only in a number that Lean stores with a definition in order to choose which definition it unfolds first, and one differs in such numbers and in lemmas that Lean makes by itself. The text of the last one starts a search while Lean compiles it; the search found another cover, and the theorem at the end is the same} %
\newcommand{\NumLot}{4{,}208} %
\newcommand{\NumLotAll}{500} %
\newcommand{\LotCounts}{3{,}575 of these texts are the same as ours, byte for byte; in 622 only a comment was changed, and in eight only the path of a data file, with the same numbers in it; three belong to boxes that the program made anew, with the same statement at the top.} %
\newcommand{\HoursRebuild}{about 7.8 million} %
\newcommand{\HoursRebuildErr}{12 percent} %
\newcommand{\HoursSample}{1{,}000} %
\newcommand{\HoursMachine}{AMD processors of the Zen 5 generation in full use} %
\newcommand{\HoursKernelFiles}{961} %
\newcommand{\HoursKernel}{$92$} %
\newcommand{\FilesKept}{They are kept by the author for the time being.}
\newcommand{\AuthorAddress}{}
\newcommand{\ToolsHeading}{Acknowledgements}

\begin{document}

\title[Six bodies in the plane]{Finiteness of central configurations of six bodies\\ in the plane for all positive masses}
\author{Tejasvi Singh Tomar}
\AuthorAddress
\renewcommand{\urladdrname}{{\itshape ORCID}}
\urladdr{\href{https://orcid.org/0000-0003-4668-3639}{https://orcid.org/0000-0003-4668-3639}}
\subjclass[2020]{70F10, 70F15, 14Q20, 65G40}
\keywords{Central configurations, relative equilibria, six-body problem, Smale's sixth problem, singular sequences, computer-assisted proof, formal proof}

\begin{abstract}
We prove that for every choice of six positive masses the Newtonian six-body problem has only finitely many central configurations in the plane, up to similarity. This is the case of six bodies of Smale's sixth problem. We follow Albouy and Kaloshin: infinitely many central configurations would give an algebraic curve of complex solutions, and at some end of this curve mutual distances tend to zero or to infinity, but not all of them to zero. We show that no such curve exists. The known results for general masses use the terms of lowest order at such an end, and they leave out the exceptional masses for which these terms can balance each other. For these masses we use the terms of the next orders. In the difficult cases the bodies form two clusters far from each other, which is possible only for complex solutions, and the expansion of the energy in the inverse of their distance gives one equation for the masses at each order. We enclose all solutions of the leading equations for all masses, in exact integer arithmetic, and show that these equations never hold together with positive masses and a lower bound for the energy. A complete proof, with all computations, is formalized in the proof assistant Lean. Its parts were checked by Lean's kernel one by one, and programs of the author checked that they fit together.
\end{abstract}

\maketitle

\section{Introduction}\label{sec:intro}

A central configuration of $n$ bodies in the plane is a position in which the gravitational force accelerates every body straight towards the common centre of mass, with an acceleration proportional to the distance from it. Released from rest, such a configuration collapses homothetically, and with suitable velocities it rotates rigidly. In the second case one speaks of a relative equilibrium. Smale's sixth problem \cite{Sma98} asks whether, for every choice of positive masses, the number of central configurations in the plane is finite up to similarity. The question goes back to Chazy \cite{Cha18} and Wintner \cite{Win41}. We answer it for six bodies.

\begin{theorem}\label{thm:main}
For every choice of positive masses $m_1,\dots,m_6$ there are only finitely many central configurations of six bodies in the plane, up to translation, rotation, change of scale and reflection.
\end{theorem}

The bodies are numbered, and all their positions are different. The definition is given in \S\ref{ss:equations}. The theorem says nothing about configurations in space or about masses that are zero or negative. The proof depends on extensive computations, which are part of a formal proof in Lean (Section~\ref{sec:formal}).

Once the number is finite for all masses, general bounds for real algebraic sets give a bound that does not depend on the masses. Wintner \cite[\S360]{Win41} expected such a bound for every number of bodies.

\begin{corollary}\label{cor:bound}
For every choice of positive masses the number of central configurations of six bodies in the plane, up to translation, rotation, change of scale and reflection, is at most $7^{23}+180$.
\end{corollary}

The bound is certainly far from the true maximum. Kuz'mina \cite[Theorem~3]{Kuz77} obtained a bound of this kind in the same way, from a theorem of Milnor, for $n$ bodies and all masses for which the number is finite. For $n=6$ it is $152\cdot37^{18}\approx2.6\cdot10^{30}$, for the classes up to rotation and change of scale that do not lie on a line. Ours is about $2.7\cdot10^{19}$. The corollary is proved in Section~\ref{sec:proof} and is not part of the formal proof.

\subsection{Earlier work}
Hampton and Moeckel \cite{HM06} proved finiteness for four bodies. For five bodies Albouy and Kaloshin \cite{AK12} proved it when the masses lie outside a closed algebraic set of codimension two. Jensen and Leykin \cite{JL25} gave another proof for generic masses, by a computation in tropical geometry, and report that this computation has not been successful for six bodies so far. Four preprints of 2026, one of them by the present author, give proofs for five bodies and all positive masses \cite{CT26a,LL26a,Tom26,Wu26}. Positivity cannot be dropped: Roberts \cite{Rob99} found a continuum of relative equilibria of five bodies, one of them with negative mass. In space, five bodies that do not lie in a plane have finitely many central configurations for generic masses \cite{Moe01,HJ11}, and a preprint of 2026 gives a proof for all positive masses \cite{LL26b}.

For six bodies less was known. Xia \cite{Xia91} found the exact number, for every number of bodies, when each mass is much smaller than the one before. Moczurad and Zgliczy\'nski \cite{MZ19,MZ20} listed the planar central configurations of six equal masses and counted those of nearly equal masses, with computer assistance. Chang and Chen \cite{CC24,CC25} carried the method of \cite{AK12} over to six bodies and reduced the question to $117$ diagrams. They excluded $32$ of them at all positive masses (one of these because its mass relation has no positive solution), excluded $61$ others when the masses satisfy no relation from an explicit list, and left $24$ open. Two preprints of October 2026, by Chen and Tong \cite{CT26b} and by the present author \cite{TomG}, give finiteness for masses outside a proper algebraic subset. The first of them also gives arguments that exclude $45$ further diagrams at all positive masses, and it announces a second part on the exceptional masses. The nine diagrams on which most of the present work is done are among the $40$ that remain. Later preprints give generic finiteness for every number of bodies \cite{AM26b,Cha26,LL26c}. For almost all masses and every number of bodies, finiteness was announced by Palmore \cite[Corollary~2.1]{Pal75} in 1975, without proof. The generic results say nothing about the exceptional masses, which in \cite{TomG} include all mass vectors with three equal masses. A recent preprint \cite{Jo26} treats the masses $(1,1,1,1,1,\mu)$ for every $\mu>0$. We know of no earlier proof for all positive masses.

\subsection{The idea of the proof}\label{ss:idea}
Suppose that for some masses there are infinitely many central configurations. If we treat the position $z_k\in\C$ of a body and its complex conjugate $w_k$ as independent variables, the equations become polynomial, and infinitely many solutions form an algebraic curve. On this curve the potential $\sum_{k<l}m_km_l/r_{kl}$, where $r_{kl}$ are the mutual distances, is a positive constant $E$, which we call the energy. The curve is not compact, and at each of its ends some of the mutual distances tend to zero or to infinity. The product of the fifteen distances has as many zeros as poles on the curve. So there is an end at which it does not tend to zero: at this end the bodies do not all come together. This is the method of \cite{AK12}, in the form of our preprints \cite{Tom26,TomG}. It remains to exclude such ends.

The orders of vanishing of the coordinates and of the forces at an end can be described by a graph on the six bodies, its \emph{diagram}, and by two trees. Only finitely many combinations are possible. We call them \emph{cells}. For six bodies a list of \NumCells{} cells contains all that can occur at such an end. For at most twenty special types of ends we do not exclude the end itself. We show that a curve cannot have only such ends (\S\ref{ss:twenty}). The terms of lowest order in the equations of motion form a system of polynomial equations, the \emph{leading equations} of the cell. In more than three quarters of the cells they contradict each other, whatever the positive masses are. In all but $43$ of the other cells they can hold only when the masses satisfy a relation. This is where the generic results for six bodies stop, and it is the reason why they leave out an algebraic set of masses. Here we have to treat the masses that do satisfy these relations, and for this we use the next terms of the equations. For five bodies such terms were used in \cite{Tom26,CT26a,LL26a}, and for six bodies in \cite[\S6]{Jo26} at the masses $(1,1,1,1,1,\frac14)$. There remain \NumLeft{} cells (Table~\ref{tab:left}). Most of them are excluded by hand or by algebra. The $279$ cells of five diagrams, in which the bodies form two clusters, need nearly all of the computation. We use three arguments.

\begin{example}\label{ex:intro}
Suppose that three bodies $a,b,c$ come so close to each other that their mutual forces are larger than all other terms in their equations. Then these forces cancel among themselves. By \cite[\S5.3]{AK12} this is possible only if
\[
\frac1{\sqrt{m_c}}=\frac1{\sqrt{m_a}}+\frac1{\sqrt{m_b}}
\]
after a renaming of $a,b,c$. For all other masses the cell is excluded. For these masses, for instance $m_a=m_b=4m_c$, one has to look at the next terms: the forces of the three other bodies on $a$, $b$ and $c$.
\end{example}

\emph{Balanced triangles} (Section~\ref{sec:triangles}). In the situation of the example the three bodies lie on a line at leading order, and the potential energy of the triangle has a critical point with critical value zero. We show that therefore the forces of the other bodies on $a,b,c$ must have a fixed proportion, and that their relative orders in the coordinates $z$ and $w$ differ at most by a factor of two. This excludes more than three thousand cells.

\emph{Two clusters} (Sections~\ref{sec:clusters} to~\ref{sec:shared}). In the most difficult diagrams the bodies split into two clusters in a way that is possible only for complex configurations. In the coordinate $w$ the bodies of the first cluster move away from each other, and the second cluster shrinks to a point. In the coordinate $z$ it is the other way round (Figure~\ref{fig:clusters}). There are two triangles, or four bodies and a pair, or four bodies and a triangle with a common body. At leading order each cluster is a complex central configuration by itself, with a modified equation for the common body. The inverse $\tau$ of the distance between the clusters is a small parameter, and the configurations on the curve are the critical points of a function
\[
\Phi_A+\Phi_B+\tau V+\tau^2R+\cdots,
\]
whose value is constant along the curve. Hence the critical value does not depend on $\tau$, and its Taylor coefficients of order one, two, three and so on are zero. The first one is the interaction $V$ of the clusters at the leading solution, the second one contains the response of the clusters to the force between them, and so on. Each coefficient gives a complex equation for the masses. Since the ratios of six masses are five real numbers, one expects that three such equations have no common solution. When one cluster is much smaller than the other, it can be scaled by itself, and this relates the orders of the terms. It leads to further conditions on the leading solution, for instance that it is degenerate, that is, that its linearized equations have more solutions than the symmetries give (Theorems~\ref{thm:tight} and~\ref{thm:sixtysix}). In addition, $E$ is real and bounded below by H\"older's inequality, $\sigma^3<ME^3$ with $\sigma=\sum_{k<l}m_km_l$ and $M=\sum m_k$, and this excludes most of the complex solutions.

\emph{Enclosures of all solutions} (Section~\ref{sec:computing}). To show that these equations have no common solution at any positive masses, one has to know all complex solutions of the equations of four bodies, for all masses. In the diagrams $29$ and $94$ (Figure~\ref{fig:nine}), which together take more than half of the work, we prove that their number is bounded: for given masses, and for each choice of certain signs, there are at most four possible shapes in one coordinate, and for each of them at most $120$ solutions (Theorem~\ref{thm:onetwenty}). We cover the space of masses by boxes, enclose the solutions over each box in tubes that contain exactly one solution, and conclude by the count that there are no other solutions. On each tube one of the conditions fails. Either a mass that the equations determine is not real or not positive, or the energy is too small, or one of the relations of the first three orders does not hold. In a few places the relations of order four, five or six are needed. In the cases without such a bound we follow the solutions along paths from a point at which all of them are known, or we cover the space of all shapes. Renamings of the bodies and other symmetries, and the fact that some cases follow from others, reduce the list to \NumCases{} cases (Table~\ref{tab:cases}). In every case at most three parameters remain free, because the equations determine the other masses. This is what makes the computation possible.

What is new here, as far as we know, are the general form of the relations between two clusters, to all orders and for degenerate solutions, a bound for the number of solutions of the leading equations that holds for all masses, and the enclosure of all solutions over the whole space of masses.

\subsection{What is proved where}\label{ss:where}
A statement marked with $\dagger$ is not proved in full in this paper. The formal proof contains what the theorem needs of it, in most cases with a computation. The exact counts in Propositions~\ref{prop:enum}, \ref{prop:cells} and~\ref{prop:short} were made by a program and are not part of the formal proof. For the diagrams of Figure~\ref{fig:nine} we explain the reduction to a computation, and we give the proofs of the statements on which the computations rest: the next order at a balanced triangle (Proposition~\ref{prop:second}), the relations of all orders for two clusters (Theorem~\ref{thm:orders} and Proposition~\ref{prop:degenerate}), the relations for a small cluster (Theorems~\ref{thm:tight} and~\ref{thm:sixtysix}), the count (Lemma~\ref{lem:four} and Theorem~\ref{thm:onetwenty}), and the principles of enclosure (Lemmas~\ref{lem:tube}, \ref{lem:rigid} and~\ref{lem:path}). The enumeration of the cells, the exclusion of the \NumLeftOther{} cells of \S\ref{ss:others}, and the covers of Section~\ref{sec:computing} are too long to be printed. The formal proof contains them. It proves every statement that the theorem needs, but it does not follow the text line by line.

Lean is a program that checks a formal proof step by step, down to the axioms, and it has also carried out the computations. It has accepted the parts of the proof one by one. That they fit together was checked by programs of the author. A second pass of the kernel over all files repeated every step of logic, but not all calculations.{} The compiled files take \NumTB{} terabytes and are not public, but the release that belongs to this paper contains what is needed to rebuild the proof. To compile all files would take \HoursRebuild{} vCPU-hours, that is, hours of one virtual processor. A reader who does not repeat the check relies on the author's records of the runs, which are described in Section~\ref{sec:formal} and are not part of the release.{} Whoever accepts them has to read only the statement of the theorem and its definitions.

\subsection*{Notation}
Throughout, $m=(m_1,\dots,m_6)$ is a vector of positive masses, $M=\sum m_k$ and $\sigma=\sum_{k<l}m_km_l$. Pairs of bodies are written $kl$. The diagrams have the numbers of \cite{CC23}, the preprint of \cite{CC24,CC25}. We label their bodies in a uniform way, which is shown in Figure~\ref{fig:nine}. Approximate numbers come from floating-point computations and are not used in the proof. An index of notation stands at the end of the paper.
\section{Curves of configurations and their ends}\label{sec:curves}

This section reduces the theorem to a statement about the ends of algebraic curves of complex configurations. The idea is due to Albouy and Kaloshin \cite{AK12}, who follow sequences of complex configurations that leave every compact set. We use the form with curves and orders of vanishing of \cite{Tom26,TomG}.

\subsection{The equations}\label{ss:equations}
We identify the plane with $\C$. Six different points $q_1,\dots,q_6$ form a \emph{central configuration} for the masses $m_1,\dots,m_6>0$ if there are $\lambda\in\R$ and $c\in\C$ with
\begin{equation}\label{eq:cc}
\lambda(q_k-c)=\sum_{l\ne k}m_l\,\frac{q_k-q_l}{|q_k-q_l|^3}\qquad(k=1,\dots,6).
\end{equation}
Then $c$ is the centre of mass and $\lambda>0$: if we multiply \eqref{eq:cc} by $m_k$, or by $m_k\bar q_k$, and sum over $k$, we get $\lambda(\sum m_kq_k-Mc)=0$ and $\lambda\sum m_k(q_k-c)\bar q_k=\sum_{k<l}m_km_l/|q_k-q_l|>0$. After a similarity we may therefore assume that $c=0$, $\lambda=1$, and that $q_1-q_2$ is real and positive.

With $z_k=q_k$, $w_k=\bar q_k$, $z_{kl}=z_k-z_l$, $w_{kl}=w_k-w_l$ and $p_{kl}=1/|q_k-q_l|$ the equations become algebraic:
\begin{equation}\label{eq:sys}
z_k=\sum_{l\ne k}m_l\,p_{kl}^3\,z_{kl},\qquad w_k=\sum_{l\ne k}m_l\,p_{kl}^3\,w_{kl},\qquad p_{kl}^2\,z_{kl}\,w_{kl}=1 .
\end{equation}
Let $X_m$ be the set of all complex solutions $(z,w,p)\in\C^6\times\C^6\times\C^{15}$ of \eqref{eq:sys}. We call its points \emph{complex configurations}. The group $\C^*$ acts on $X_m$ by $s\cdot(z,w,p)=(sz,s^{-1}w,p)$; for $|s|=1$ this is a rotation of the plane. To remove it we put
\[
V_m=X_m\cap\{z_{12}=w_{12}\}.
\]
A point of $V_m$ is \emph{real} if $w_k=\bar z_k$ for all $k$ and $p_{kl}>0$ for all pairs. Every central configuration with masses $m$ is similar to a real point of $V_m$.

Summing the equations of \eqref{eq:sys} with the weights $m_k$ gives $\sum m_kz_k=\sum m_kw_k=0$. Put
\[
U=\sum_{k<l}m_km_l\,p_{kl},\qquad J=\sum_km_kz_kw_k .
\]
At a real point $U$ is the potential and $J$ the moment of inertia.

\begin{lemma}\label{lem:critical}
\begin{enumerate}[label=\textup{(\alph*)}]
\item Let $z_{kl}w_{kl}\ne0$ for all pairs, and regard $p_{kl}=(z_{kl}w_{kl})^{-1/2}$, for a local choice of the roots, as a function of $(z,w)$. Then the first two sets of equations in \eqref{eq:sys} hold if and only if $(z,w)$ is a critical point of $\Phi=U+\frac12J$.
\item On $X_m$ we have $U=J$ and $\sum_{k<l}m_km_l\,z_{kl}w_{kl}=MJ$.
\item $U$ is constant on every irreducible curve contained in $X_m$.
\end{enumerate}
\end{lemma}

\begin{proof}
Since $\partial p_{kl}/\partial w_k=-\frac12p_{kl}^3z_{kl}$, we have $\partial\Phi/\partial w_k=\frac12m_k\bigl(z_k-\sum_lm_lp_{kl}^3z_{kl}\bigr)$, and likewise for $\partial\Phi/\partial z_k$. This is (a). The functions $U$ and $J$ are homogeneous of degrees $-1$ and $2$ in $(z,w)$, so Euler's identity at a critical point of $\Phi$ gives $-U+J=0$. The second identity of (b) follows from $\sum m_kz_k=\sum m_kw_k=0$. Along a curve of critical points $\Phi$ is constant, and $\Phi=\frac32U$ there.
\end{proof}

\begin{proposition}\label{prop:curve}
Let $m_1,\dots,m_6>0$, and suppose that there are infinitely many central configurations with these masses, no two of them similar. Then $V_m$ contains an irreducible algebraic curve $C$ with infinitely many real points. Every such curve has the following properties.
\begin{enumerate}[label=\textup{(\alph*)}]
\item $U$ is constant on $C$. Its value $E$, which we call the energy, is a positive real number, and
\begin{equation}\label{eq:hoelder}
\sigma^3<M\,E^3 .
\end{equation}
\item For each $k$, $z_k$ vanishes identically on $C$ if and only if $w_k$ does.
\item Some $p_{kl}$ is not constant on $C$.
\end{enumerate}
\end{proposition}

\begin{proof}
In the coordinates $\frac12(z_k+w_k)$, $\frac1{2i}(z_k-w_k)$, $p_{kl}$ of $\C^{27}$ the real points of $V_m$ are the points of $V_m\cap\R^{27}$ with $p_{kl}>0$. They form a semialgebraic set, which is infinite by assumption and therefore contains a semialgebraic arc. The Zariski closure of the arc has dimension one, and one of its irreducible components contains infinitely many points of the arc.

(a) $U$ is constant on $C$ by Lemma~\ref{lem:critical}, and positive at a real point. At a real point with mutual distances $r_{kl}=1/p_{kl}$ we have $E=\sum m_km_lr_{kl}^{-1}$ and $ME=\sum m_km_lr_{kl}^2$. By H\"older's inequality
\[
\sigma=\sum_{k<l}\Bigl(\frac{m_km_l}{r_{kl}}\Bigr)^{2/3}\bigl(m_km_lr_{kl}^2\bigr)^{1/3}\le E^{2/3}(ME)^{1/3}=M^{1/3}E .
\]
Equality would make all $r_{kl}$ equal, which is impossible for more than three points of the plane.

(b) The map $c(z,w,p)=(\bar w,\bar z,\bar p)$ sends $V_m$ to itself and fixes its real points. Hence $c(C)$ is an irreducible curve that has infinitely many points in common with $C$, and $c(C)=C$. If $z_k\equiv0$ on $C$, then $w_k(Q)=\overline{z_k(c(Q))}=0$ for every point $Q$ of $C$, and conversely.

(c) Suppose that all $p_{kl}$ are constant on $C$. Then $z_{12}=w_{12}$ satisfies $z_{12}^2=p_{12}^{-2}$ and is a constant $a\ne0$. For $k\ge3$ the products $z_{1k}w_{1k}$ and $z_{2k}w_{2k}=(z_{1k}-a)(w_{1k}-a)$ are constant, so $z_{1k}w_{1k}$ and $z_{1k}+w_{1k}$ are constant, and $z_{1k}$, $w_{1k}$ take finitely many values. By $\sum m_kz_k=\sum m_kw_k=0$ all coordinates are constant on $C$, a contradiction.
\end{proof}

We call a curve as in Proposition~\ref{prop:curve} a \emph{positive curve}. The lower bound \eqref{eq:hoelder} for the potential has been used in the same way in \cite{CT26b,LL26a,Wu26}. Since $U=J=E$ at a real point of $C$, the number $E^3=U^2J$ is the square of the configurational measure $U\sqrt J$, and \eqref{eq:hoelder} is a lower bound for it that holds for all configurations. For us it is useful because it excludes complex solutions of leading equations that no algebraic relation excludes. Together with (b) and the reality of $E$ it is all that we use of the real points of $C$.

For a set $A$ of bodies put $\sigma(A)=\sum_{k<l\in A}m_km_l$, $M(A)=\sum_{k\in A}m_k$ and
\begin{equation}\label{eq:h}
h(A)=\sigma(A)\,M(A)^{-1/3} .
\end{equation}
Then \eqref{eq:hoelder} says $E>h(\{1,\dots,6\})$. At an end the bodies often split into groups whose energies can be computed separately. For this we need the following inequality.

\begin{lemma}\label{lem:hsum}
If $A$ and $B$ are disjoint, then $h(A\cup B)>h(A)+h(B)$.
\end{lemma}

\begin{proof}
The function $h$ is homogeneous in the masses, so we may assume that $a+b=1$ for $a=M(A)$, $b=M(B)$. The claim is $\sigma(A)(a^{-1/3}-1)+\sigma(B)(b^{-1/3}-1)<ab$. Since $\sigma(A)<\frac12a^2$ and $\sigma(B)<\frac12b^2$, the left side is less than $\frac12(a^{5/3}+b^{5/3}-a^2-b^2)<\frac12(1-a^2-b^2)=ab$.
\end{proof}

\subsection{Ends, exponents and types}\label{ss:ends}
Let $C$ be a positive curve and $\bar C$ its smooth projective model, that is, $C$ with its points at infinity added and its singular points resolved. For a point $P$ of $\bar C$ let $\nu_P$ be the order of vanishing at $P$. Put $Z^{\mathrm f}_{kl}=p_{kl}^3z_{kl}$ and $W^{\mathrm f}_{kl}=p_{kl}^3w_{kl}$ for the forces, and
\[
\cZ=(z_1,\dots,z_6,Z^{\mathrm f}_{12},\dots,Z^{\mathrm f}_{56}),\qquad\cW=(w_1,\dots,w_6,W^{\mathrm f}_{12},\dots,W^{\mathrm f}_{56}),
\]
and write $\nu_P(\cZ)$, $\nu_P(\cW)$ for the least order of a component. We call $z$ and $w$ the two \emph{colours}. The point $P$ is an \emph{end} of $C$ if $\nu_P(\cZ)+\nu_P(\cW)<0$. We then put $d_P=-\frac12(\nu_P(\cZ)+\nu_P(\cW))>0$.

Let $t$ be a local parameter at the end $P$. Near $P$ we apply the rotation by $s=t^\gamma$ with $\gamma=\frac12(\nu_P(\cW)-\nu_P(\cZ))$. The $p_{kl}$ and the products $z_{kl}w_{kl}$ do not change, all equations stay valid, except $z_{12}=w_{12}$, which we do not need any more, and all functions are Laurent series in $t^{1/2}$. Now $\cZ$ and $\cW$ have the same least order $-d_P$. In these coordinates we define the \emph{exponent} of a function $f\not\equiv0$ as
\[
e(f)=\frac{2}{d_P}\,\ord_t f ,
\]
and $e(f)=+\infty$ if $f\equiv0$. For $e\le e(f)$ let $\lc fe$ be the coefficient of $t^{d_Pe/2}$ in $f$, so that $\lc f{e(f)}\ne0$ is the \emph{leading coefficient} of $f$. Every component of $\cZ$ and of $\cW$ has exponent at least $-2$, and each of the two vectors has a component of exponent $-2$. We write
\[
\zeta_{kl}=e(z_{kl}),\qquad\omega_{kl}=e(w_{kl}),\qquad x_{kl}=\tfrac12(\zeta_{kl}+\omega_{kl}).
\]
Then $e(p_{kl})=-x_{kl}$, $e(Z^{\mathrm f}_{kl})=-\frac12(\zeta_{kl}+3\omega_{kl})$ and $e(W^{\mathrm f}_{kl})=-\frac12(3\zeta_{kl}+\omega_{kl})$. The vector $x(P)=(x_{kl})\in\Q^{15}$ is the \emph{type} of the end. The bodies $k$ and $l$ come together at $P$, in the sense that $p_{kl}\to\infty$, if $x_{kl}>0$; they stay at a finite distance if $x_{kl}=0$; and they move apart if $x_{kl}<0$.

\begin{proposition}\label{prop:balance}
A positive curve $C$ has at least one end, and
\begin{equation}\label{eq:balance}
\sum_{P\text{ end of }C}d_P\,x(P)=0 .
\end{equation}
In particular $C$ has an end with $\ell(x(P))\le0$, where $\ell(x)=\sum_{k<l}x_{kl}$.
\end{proposition}

\begin{proof}
If $P$ is not an end, the relations $-2\nu_P(p_{kl})=\nu_P(z_{kl})+\nu_P(w_{kl})\ge\nu_P(\cZ)+\nu_P(\cW)\ge0$ and $4\nu_P(p_{kl})=\nu_P(Z^{\mathrm f}_{kl})+\nu_P(W^{\mathrm f}_{kl})\ge0$ give $\nu_P(p_{kl})=0$. At an end $\nu_P(p_{kl})=-\frac12d_Px_{kl}(P)$. The sum of the orders of a rational function over all points of $\bar C$ is zero, which gives \eqref{eq:balance}. Some $p_{kl}$ is not constant by Proposition~\ref{prop:curve}(c), so there is an end. If $\ell(x(P))$ were positive at all ends, the sum of the entries of \eqref{eq:balance} would be positive.
\end{proof}

In tropical geometry \eqref{eq:balance} is known as the balancing condition, see for instance \cite[\S3.2]{JL25}.

The theorem follows if no positive curve, for any positive masses, has an end with $\ell(x(P))\le0$. We prove this except for certain special types, at most twenty for given masses, and for these the balance \eqref{eq:balance}, with a small computation, gives the contradiction (\S\ref{ss:twenty}).

\subsection{Orders at an end}\label{ss:orders}
We call the body $k$ \emph{$z$-circled} if $e(z_k)=-2$, and the pair $kl$ a \emph{$z$-stroke} if $e(Z^{\mathrm f}_{kl})=-2$. The names come from the figures in \cite{AK12}. A pair that is a $z$-stroke and a $w$-stroke is a \emph{$zw$-edge}.

\begin{lemma}\label{lem:orders}
At every end the following holds, and the same with $z$ and $w$ exchanged.
\begin{enumerate}[label=\textup{(\alph*)}]
\item $\zeta_{kl},\omega_{kl}\ge-2$, $\zeta_{kl}+3\omega_{kl}\le4$ and $3\zeta_{kl}+\omega_{kl}\le4$. Hence $\zeta_{kl},\omega_{kl}\le2$ and $-2\le x_{kl}\le1$.
\item $kl$ is a $z$-stroke if and only if $\zeta_{kl}+3\omega_{kl}=4$. Then $\zeta_{kl}=3x_{kl}-2$, $\omega_{kl}=2-x_{kl}$ and $0\le x_{kl}\le1$. The pair is a $zw$-edge if and only if $x_{kl}=1$.
\item In every triangle $klj$ the least of $\zeta_{kl},\zeta_{lj},\zeta_{jk}$ is attained at least twice.
\item If $k$ is $z$-circled and $l$ is not, then $\zeta_{kl}=-2$.
\end{enumerate}
\end{lemma}

\begin{proof}
(a) says that $z_{kl}=z_k-z_l$, $w_{kl}$, $Z^{\mathrm f}_{kl}$ and $W^{\mathrm f}_{kl}$ have exponents at least $-2$. (b) solves $\zeta+3\omega=4$, $\zeta+\omega=2x$, and uses $\omega\le2$. (c) follows from $z_{kl}+z_{lj}+z_{jk}=0$, and (d) from $z_{kl}=z_k-z_l$.
\end{proof}

\subsection{Comparison with the terms of Albouy and Kaloshin}\label{ss:dictionary}
An end of a curve corresponds to a singular sequence in \cite{AK12}, and strokes, circles and diagrams have the same meaning. If $\epsilon$ is the small parameter of \cite{AK12}, a quantity of exponent $e$ has the order $\epsilon^{e}$ there, so that the largest coordinates and forces have the order $\epsilon^{-2}$. In \cite{TomG} two notions were added. The type of an end lists the orders of all fifteen distances, and a \emph{cell} (\S\ref{ss:cells}) fixes, beyond the diagram, which terms of the equations are the largest ones. We exclude only curves that contain infinitely many real configurations. For complex configurations alone we claim nothing.

\subsection{Identities}\label{ss:identities}
We compare coefficients in identities that hold on $X_m$. The most important ones are the equations \eqref{eq:sys}, the identities $U=E$ and $\sum_{k<l}m_km_lz_{kl}w_{kl}=ME$, the relations $\sum m_kz_k=\sum m_kw_k=0$, and for every set $S$ of bodies
\begin{align}
&\sum_{k\in S}m_kz_k=\sum_{k\in S,\,l\notin S}m_km_l\,Z^{\mathrm f}_{kl},\qquad\text{and the same in }w,\label{eq:subset}\\
&\sum_{k\in S,\,l\notin S}m_km_l\,p_{kl}^3(z_kw_l-z_lw_k)=0 .\label{eq:torque}
\end{align}
In \eqref{eq:subset} the forces inside $S$ cancel. The identity \eqref{eq:torque} says that the total torque on $S$ vanishes. It follows from $\sum_{l\ne k}m_lp_{kl}^3(z_kw_l-z_lw_k)=0$, which is $w_k$ times the $z$-equation of $k$ minus $z_k$ times its $w$-equation.

All these identities have the form $\sum_ic_ig_i=0$, where $c_i$ is a nonzero polynomial in the masses, or $E$ or $ME$, and $g_i$ is a product of functions $z_k,w_k,z_{kl},w_{kl},p_{kl}$. We omit terms that vanish identically on $C$. At an end the terms of least exponent $e_0$ cancel:
\begin{equation}\label{eq:initial}
\sum_{e(g_i)=e_0}c_i\,\lc{g_i}{e_0}=0 .
\end{equation}
In particular there are at least two of them. For $S$ equal to one body, \eqref{eq:subset} is the equation of the body. In Sections~\ref{sec:triangles} to~\ref{sec:shared} we also use the coefficients of the next orders.
\section{Diagrams, cells, and the first exclusions}\label{sec:diagrams}

In this section we list what an end can look like. There are \NumClasses{} diagrams and \NumCells{} cells. Two simple tests exclude \NumShort{} of the cells, and Table~\ref{tab:left} shows the rest. Throughout, $m_1,\dots,m_6>0$, $C$ is a positive curve and $P$ an end of $C$.

\subsection{Diagrams}\label{ss:diagrams}
The \emph{diagram} of an end consists of its $z$-strokes, $w$-strokes, $z$-circled bodies and $w$-circled bodies. Relabelling the bodies together with their masses, and exchanging $z$ and $w$, maps ends to ends, so we consider diagrams up to these operations.

\begin{lemma}\label{lem:rules}
The diagram of an end satisfies the following rules, and the same rules with $z$ and $w$ exchanged.
\begin{enumerate}[label=\textup{(\roman*)}]
\item There is a $z$-stroke. A body without a $z$-stroke is not $z$-circled, and a body with exactly one $z$-stroke is $z$-circled.
\item A $w$-stroke joins two $z$-circled bodies or two bodies that are not $z$-circled.
\item If $k$ is $z$-circled, there is another $z$-circled body that is joined to $k$ by a path of $z$-strokes and not by a path of $w$-strokes.
\item If $k$ and $j$ are $z$-circled, $l$ is not, and $kl$ and $lj$ are $z$-strokes, then $kj$ is a $z$-stroke.
\item If $ab$ and $bc$ are $zw$-edges, then so is $ac$. The number of $zw$-edges is not one, and from each $zw$-edge $ab$ another $z$-stroke leaves $a$ or $b$.
\item The three edges of a triangle of strokes have the same colours and equal values of $\zeta$ and of $\omega$. In a cycle of four strokes, opposite edges do.
\end{enumerate}
\end{lemma}

These are the rules of \cite[\S3]{AK12}. Proofs in terms of exponents are in \cite[Lemma~2.11]{TomG}. Rule (iii) and the last statement of (v) use that no partial sum of the masses vanishes.

\begin{proposition}\cert\label{prop:enum}
Exactly \NumDiagrams{} labelled diagrams on six bodies satisfy the rules, as far as these concern strokes and circles. Up to relabelling and exchange of the colours they form \NumClasses{} classes.
\end{proposition}

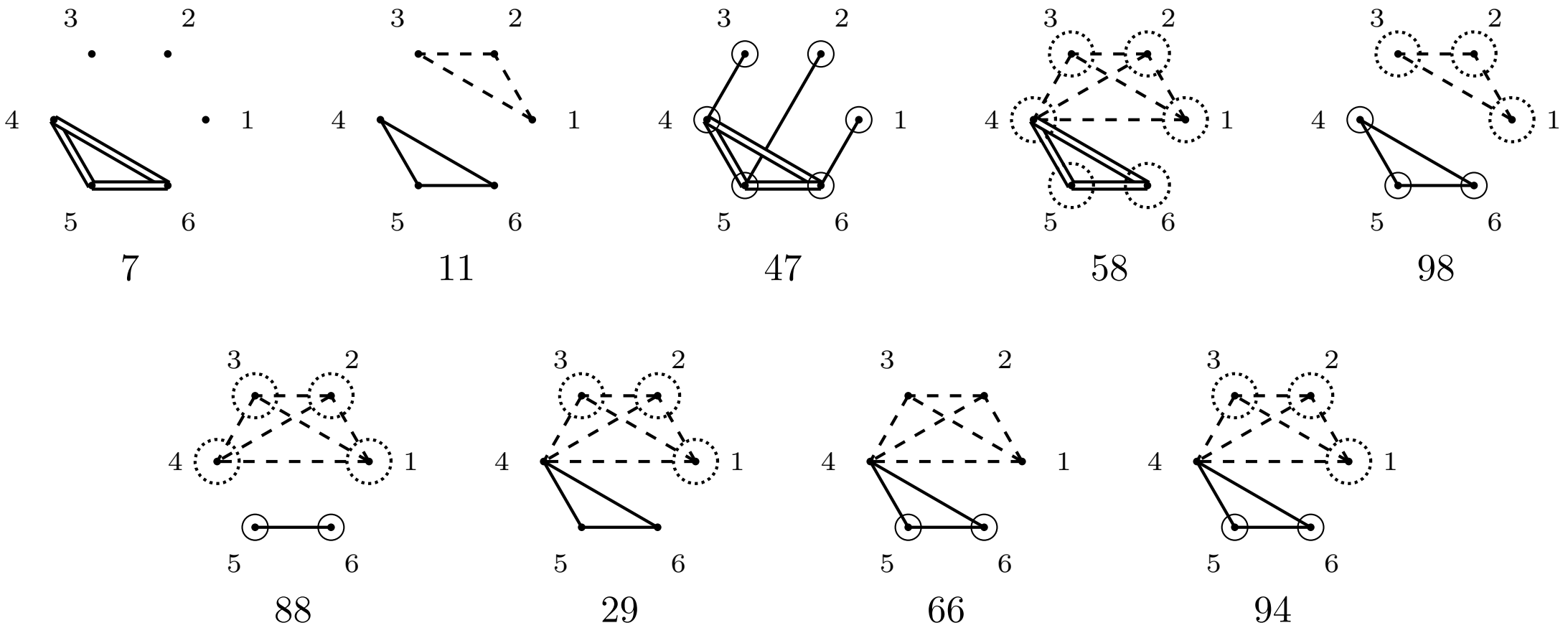
\begin{figure}[ht]
\centering
\begin{tikzpicture}[scale=0.70]
\newcommand{\dg}[7]{%
  \begin{scope}[shift={#1}]
    \foreach \k in {1,...,6} {\coordinate (v\k) at ({60*(\k-1)}:1);}
    \foreach \a/\b in {#2} {\draw[thick] (v\a)--(v\b);}
    \foreach \a/\b in {#3} {\draw[thick,dashed] (v\a)--(v\b);}
    \foreach \a/\b in {#4} {\draw[thick,double,double distance=1.1pt] (v\a)--(v\b);}
    \foreach \k in {#5} {\draw (v\k) circle (0.17);}
    \foreach \k in {#6} {\draw[densely dotted,thick] (v\k) circle (0.29);}
    \foreach \k in {1,...,6} {\fill (v\k) circle (0.05); \node[font=\tiny] at ({60*(\k-1)}:1.55) {\k};}
    \node[font=\small] at (0,-1.95) {#7};
  \end{scope}}
\dg{(0,0)}{}{}{4/5,4/6,5/6}{}{}{7}
\dg{(4.3,0)}{4/5,4/6,5/6}{1/2,1/3,2/3}{}{}{}{11}
\dg{(8.6,0)}{1/6,2/5,3/4}{}{4/5,4/6,5/6}{1,2,3,4,5,6}{}{47}
\dg{(12.9,0)}{}{1/2,1/3,1/4,2/3,2/4,3/4}{4/5,4/6,5/6}{}{1,2,3,4,5,6}{58}
\dg{(17.2,0)}{4/5,4/6,5/6}{1/2,1/3,2/3}{}{4,5,6}{1,2,3}{98}
\dg{(2.15,-4.5)}{5/6}{1/2,1/3,1/4,2/3,2/4,3/4}{}{5,6}{1,2,3,4}{88}
\dg{(6.45,-4.5)}{4/5,4/6,5/6}{1/2,1/3,1/4,2/3,2/4,3/4}{}{}{1,2,3}{29}
\dg{(10.75,-4.5)}{4/5,4/6,5/6}{1/2,1/3,1/4,2/3,2/4,3/4}{}{5,6}{}{66}
\dg{(15.05,-4.5)}{4/5,4/6,5/6}{1/2,1/3,1/4,2/3,2/4,3/4}{}{5,6}{1,2,3}{94}
\end{tikzpicture}
\caption{Nine diagrams, with their numbers in \cite{CC23} and with our labels: $z$-strokes solid, $w$-strokes dashed, $zw$-edges double, $z$-circles solid, $w$-circles dotted.}\label{fig:nine}
\end{figure}

This is \cite[Proposition~3.1]{TomG}. The search assigns to each of the fifteen pairs one of four kinds, no stroke, $z$-stroke, $w$-stroke or $zw$-edge. It tests triangles and four-cycles as soon as they are complete, and then enumerates the circles. Chang and Chen \cite{CC23} give a list of $117$ diagrams. They lie in $117$ different classes, and we use their numbers. The other $74$ classes violate one of the further rules in \cite{CC23} or in \cite{AK12}; we treat all \NumClasses{} classes in the same way and do not need this. Figure~\ref{fig:nine} shows the nine diagrams on which most of the work is done.

\subsection{Cells}\label{ss:cells}
For a given diagram the exponents at an end satisfy linear equations and inequalities. We sort the possibilities into finitely many cells. Let $O$ denote the centre of mass, with $z_O=w_O=0$. By Lemma~\ref{lem:orders}(c), applied to the bodies and $O$, the numbers $e(z_p-z_q)$ for $p,q\in\{1,\dots,6,O\}$ are described by a rooted tree $T_z$ whose leaves carry the bodies and $O$: every internal node has a height, heights increase from the root to the leaves, and $e(z_p-z_q)$ is the height of the lowest common ancestor of $p$ and $q$. A body with $z_k\equiv0$ shares the leaf of $O$. In the same way there is a tree $T_w$.

A \emph{cell} of a diagram consists of two trees without heights and, for each of fourteen identities, a set of at least two of its terms. The identities are the twelve equations \eqref{eq:sys} for $z$ and $w$, $U=E$, and $\sum m_km_lz_{kl}w_{kl}=ME$. For a cell the following linear conditions on the heights must have a solution.
\begin{enumerate}[label=\textup{(\arabic*)}]
\item The heights increase strictly from the root to the leaves. The root of each tree has a height of at least $-2$, and it has at least three children, because $\sum m_kz_k=\sum m_kw_k=0$.
\item For all pairs $\zeta_{kl}+3\omega_{kl}\le4$, with equality for the $z$-strokes and for no other pair, and $3\zeta_{kl}+\omega_{kl}\le4$, with equality for the $w$-strokes and for no other pair.
\item $e(z_k)=-2$ for the $z$-circled bodies and for no others, and $e(w_k)=-2$ for the $w$-circled bodies and for no others.
\item In each of the identities the terms of the chosen set have the same exponent, and all other terms have larger exponents.
\end{enumerate}
Every end lies in exactly one cell of its diagram.

\begin{example}\label{ex:cell}
Here is one of the cells of diagram~$98$. The root of $T_z$ has the leaves $4,5,6$ and one further node, and at this node hang the leaves $1,2,3$ and $O$. The tree $T_w$ is the same with $\{1,2,3\}$ and $\{4,5,6\}$ exchanged. The least terms of the $z$-equation of a body $k\in\{4,5,6\}$ are $z_k$ and the forces of the two other bodies of $\{4,5,6\}$, and those of the $z$-equation of a body of $\{1,2,3\}$ are its coordinate and the forces inside $\{1,2,3\}$. In $U=E$ the least terms are $E$ and the terms of the six pairs inside the two triangles. The conditions on the heights leave only the value $-2$ for the roots and $2$ for the other nodes. So the bodies form two clusters that are far from each other in both colours, as in Section~\ref{sec:clusters}.
\end{example}

\begin{proposition}\cert\label{prop:cells}
There is an explicit list of \NumCells{} cells, which belong to \NumCellClasses{} of the \NumClasses{} diagrams, such that every end with $\ell(x(P))\le0$ lies in a cell of the list.
\end{proposition}

This is \cite[Proposition~4.5]{TomG}. The list contains, for one labelled diagram from each class, the cells for which the conditions (1) to (4) have a solution with $\ell(x)\le0$. Cells that a symmetry of the diagram maps to each other are counted separately. The trees are built by inserting one body after the other, and a branch of the search is given up when its linear conditions have no solution. The certificate for this is a combination of the conditions with nonnegative coefficients (Farkas multipliers) that reads $0>0$. The other $122$ diagrams never occur at an end with $\ell\le0$.

\subsection{Two reasons why a cell contains no end}\label{ss:short}
Fix a cell. The leading coefficients of the $z_{kl}$, $w_{kl}$ and $p_{kl}$ are nonzero numbers $Z_{kl}$, $W_{kl}$, $P_{kl}$ with $P_{kl}^2Z_{kl}W_{kl}=1$, and each identity of \S\ref{ss:identities} whose set of least terms is constant on the cell gives one polynomial relation \eqref{eq:initial} between them, the masses and $E$. We call these relations the \emph{leading equations} of the cell.

There is no end in a cell if one of its identities has a single term of least exponent. There is also none if the leading equations imply $H(m)=0$ for a polynomial $H\ne0$ in the masses whose coefficients all have the same sign.

\begin{proposition}\cert\label{prop:short}
In \NumSingle{} of the \NumCells{} cells one of the identities has a single term of least exponent. For $38{,}798$ further cells there is an explicit identity
\[
\sum_ic_if_i=H(m)
\]
in which the $f_i$ are leading equations of the cell, the $c_i$ are polynomials and $H\ne0$ is a polynomial in the masses alone. In \NumOneSign{} of them all coefficients of $H$ have the same sign. So \NumShort{} cells contain no end of a positive curve.
\end{proposition}

The first statement is a comparison of linear forms. The identities of the second one were found by elimination, and they are verified by multiplying out.

\begin{example}\label{ex:binary}
Suppose that $5$ and $6$ are the only $z$-circled bodies and that $k\ne5,6$ satisfies $e(w_k)<e(w_5),e(w_6)$. With $Z_5=\lc{z_5}{-2}$, $Z_6=\lc{z_6}{-2}$ and $W_k$ the leading coefficient of $w_k$, the relation $\sum m_jz_j=0$ gives $m_5Z_5+m_6Z_6=0$, and $p_{jk}^2z_{jk}w_{jk}=1$ gives $P_{jk}^2=-1/(Z_jW_k)$ for $j=5,6$. If the torque \eqref{eq:torque} of $\{5,6\}$ has its least terms at the body $k$ only, it reads $m_5P_{5k}+m_6P_{6k}=0$. Squaring, we obtain $m_5^2/Z_5=m_6^2/Z_6$, and hence $m_5^3+m_6^3=0$, which is impossible.
\end{example}

There remain \NumLeft{} cells. For all but $43$ of them there is an identity as in the proposition, but with a polynomial $H$ that has coefficients of both signs. So the leading equations may have solutions, at masses on the hypersurface $H=0$. For the $43$ others, which belong to the diagrams $64$, $66$, $88$, $89$, $93$, $94$ and $98$, no such identity is known, and the leading equations may have solutions for all masses. Table~\ref{tab:left} shows where the \NumLeft{} cells are treated. We exclude them with the next orders of the identities, with Proposition~\ref{prop:curve}, and by computation.

\begin{table}[ht]
\centering
\small
\begin{tabular}{@{}lrl@{}}
\toprule
diagram & cells left & treated in\\
\midrule
$7$ & \NumLeftSeven & \S\ref{ss:seven}\\
$11$ & \NumLeftEleven & \S\ref{ss:seven}, Appendix~\ref{sec:appeleven}\\
$47$ & $70$ & \S\ref{ss:fortyseven}\\
$58$ & $9$ & \S\ref{ss:twenty}\\
$98$ & $49$ & \S\ref{ss:ninetyeight}\\
$88$ & $9$ & \S\ref{ss:eightyeight}\\
$94$ & $63$ & \S\S\ref{ss:ninetyfour}, \ref{ss:threeequal}\\
$29$ & $81$ & \S\ref{ss:twentynine}\\
$66$ & $77$ & \S\ref{ss:sixtysix}\\
the others & \NumLeftOther & \S\ref{ss:others}\\
\bottomrule
\end{tabular}

\smallskip
\caption{The \NumLeft{} cells that Proposition~\ref{prop:short} does not exclude.}\label{tab:left}
\end{table}

\subsection{Types that the balance of the ends excludes}\label{ss:twenty}
For different bodies $a,b,c$ let $S$ be the set of the three others, and let $T(a,b;c)\in\Q^{15}$ be the type with
\[
x_{ab}=x_{ac}=x_{bc}=1,\qquad x_{al}=x_{bl}=-\tfrac12,\qquad x_{cl}=x_{ll'}=0\qquad(l,l'\in S).
\]
It satisfies $\ell(T(a,b;c))=0$. We do not show that ends of these types do not exist. We show that they cannot be the only ends of a positive curve with $\ell\le0$. An example is diagram~$58$, with $\{a,b,c\}=\{4,5,6\}$ and $c=4$.

We begin with a triangle in which the forces cancel in one colour. It will occur again in diagram~$29$. Its mass relation \eqref{eq:law} is \cite[\S5.4, (20)]{AK12}.

\begin{lemma}\label{lem:half}
Let $a,b,c$ be three bodies, and let the pairs $ab$, $ac$, $bc$ have the same exponents $\zeta$ and the same exponents $\omega$, with leading coefficients $Z_{kl}$, $W_{kl}$, $P_{kl}$. Suppose that in the colour $z$ the forces between them cancel at leading order,
\begin{equation}\label{eq:halfbal}
\sum_{l\ne k}m_lP_{kl}^3Z_{kl}=0\qquad(k\in\{a,b,c\}),
\end{equation}
and that the centre of mass of $a$ and $b$ lies at $c$ at leading order, $m_aZ_{ac}+m_bZ_{bc}=0$. Then $P_{ac}=P_{bc}$ and
\begin{equation}\label{eq:law}
m_c^2(m_a+m_b)^4=m_a^3m_b^3 .
\end{equation}
In particular $m_c<\min(m_a,m_b)$.
\end{lemma}

\begin{proof}
Put $Z_a=Z_{ac}$ and $Z_b=Z_{bc}$, so that $Z_{ab}=Z_a-Z_b$ and $m_bZ_b=-m_aZ_a$. The equations \eqref{eq:halfbal} for $k=c$ and $k=a$ read
\[
m_aP_{ac}^3Z_a+m_bP_{bc}^3Z_b=0,\qquad m_bP_{ab}^3(Z_a-Z_b)+m_cP_{ac}^3Z_a=0 .
\]
The first one gives $P_{bc}=\theta P_{ac}$ with $\theta^3=1$, and the second one $(m_a+m_b)P_{ab}^3=-m_cP_{ac}^3$. In the relation $W_{ab}=W_{ac}-W_{bc}$ we insert $W_{kl}=1/(P_{kl}^2Z_{kl})$ and obtain
\[
m_am_bP_{ac}^2=(m_a+m_b)(m_a+\theta m_b)P_{ab}^2 .
\]
The cube of this relation is $m_a^3m_b^3=m_c^2(m_a+m_b)(m_a+\theta m_b)^3$. Hence $(m_a+\theta m_b)^3>0$. For $\theta\ne1$ the argument of $m_a+\theta m_b$ lies strictly between $0$ and $\pm\frac{2\pi}3$, and the cube is not positive. Hence $\theta=1$, and \eqref{eq:law} follows. If $m_a\le m_b$, then \eqref{eq:law} gives $m_c^2<m_a^3m_b^3/m_b^4\le m_a^2$.
\end{proof}

\begin{lemma}\label{lem:law}
Let $P$ be an end of type $T(a,b;c)$. Then the masses satisfy \eqref{eq:law}. If $m_a=m_b$, then $m_a=4m_c$, and $c$ is neither $z$-circled nor $w$-circled.
\end{lemma}

\begin{proof}
The pairs in $\{a,b,c\}$ are $zw$-edges, so $\zeta=\omega=1$ there. Let $l\in S$. Since $x_{cl}=0$ and $x_{al}=-\frac12$, Lemma~\ref{lem:orders}(c) for the triangle $acl$ leaves only $(\zeta_{cl},\omega_{cl})=(-2,2)$ and $(2,-2)$. The same case holds for all $l\in S$, because otherwise $x_{ll'}=-2$ for two of them. After an exchange of the colours $(\zeta_{cl},\omega_{cl})=(2,-2)$ for $l\in S$. Then also $\zeta_{ll'}=2$ for $l,l'\in S$, and $\zeta_{al}=\zeta_{bl}=1$, $\omega_{al}=\omega_{bl}=-2$.

In the $z$-equation of $l\in S$ all terms on the right have exponent at least $2$. Hence $e(z_l)\ge2$, and $e(z_c)\ge2$. Therefore the coefficients of $z_a$ and $z_b$ at exponent $1$ are $Z_{ac}$ and $Z_{bc}$, and $\sum m_kz_k=0$ gives $m_aZ_{ac}+m_bZ_{bc}=0$. At exponent $-2$ the $z$-equations of $a$, $b$, $c$ contain only the forces inside $\{a,b,c\}$. So Lemma~\ref{lem:half} applies.

If $m_a=m_b$, then \eqref{eq:law} gives $m_a=4m_c$. Moreover $Z_{bc}=-Z_{ac}$ and $P_{ac}=P_{bc}$, so $W_{bc}=-W_{ac}$ and $W_{ab}=2W_{ac}$. The forces inside $\{a,b,c\}$ on $a$ in the colour $w$ at exponent $-2$ add up to $(2m_bP_{ab}^3+m_cP_{ac}^3)W_{ac}$, which is zero by the second equation in the proof of Lemma~\ref{lem:half}, and the other forces on $a$ have larger exponent. Hence $a$ is not $w$-circled, and since $\omega_{ac}=1$, neither is $c$. In the colour $z$ we have $e(z_c)\ge2$.
\end{proof}

\begin{proposition}\cert\label{prop:twenty}
A positive curve has an end $P$ with $\ell(x(P))\le0$ whose type is none of the types $T(a,b;c)$.
\end{proposition}

\begin{proof}
Suppose that all ends with $\ell\le0$ have types $T(a,b;c)$. These types have $\ell=0$, so by \eqref{eq:balance} no end has $\ell>0$, and all ends have such types. We number the bodies so that $m_1\le\dots\le m_6$. By Lemma~\ref{lem:law}, $c$ is the lightest body of $\{a,b,c\}$, so the type is determined by the triple $\{a,b,c\}$. Let $w_T\ge0$ be the sum of the numbers $d_P$ over the ends whose type has the triple $T$. Then
\begin{equation}\label{eq:twentybalance}
\sum_Tw_T\,x(T)=0\in\Q^{15},\qquad\text{not all }w_T\text{ zero}.
\end{equation}

Put $L=\{1,2,3\}$ and $H=\{4,5,6\}$, and let $\varphi(x)$ be three times the sum of the $x_{kl}$ with $k,l\in L$ plus the sum of the $x_{kl}$ with $k,l\in H$. The value of $\varphi$ on the type with triple $T$ is $9$ for $T=L$, $\frac12$ if $T$ has two bodies in $L$, $0$ if it has one, and $3$ for $T=H$. So $w_T=0$ unless $T=\{j,a,b\}$ with $j\in L$ and $a,b\in H$. For these nine triples the lightest body is $j$. The entry $ja$ of \eqref{eq:twentybalance} says that $s_{ja}=\sum_bw_{jab}$ is the mean of the two numbers $s_{j'a}$ with $j'\in L\setminus\{j\}$. So $s_{ja}$ does not depend on $j$, and since $w_{jab}=\frac12(s_{ja}+s_{jb}-s_{jc'})$ for $H=\{a,b,c'\}$, neither does $w_{jab}$. The entry $ab$ of \eqref{eq:twentybalance} then says that $w_{jab}$ is the mean of $w_{jac'}$ and $w_{jbc'}$. Hence all nine weights are equal, and they are positive.

Therefore there are ends for all nine triples. By \eqref{eq:law}, a pair $a,b\in H$ determines $m_j$, and $m_1=m_2=m_3$. The pairs $4,6$ and $5,6$ give $g(m_4)=g(m_5)$ with $g(u)=u^3/(u+m_6)^4$. This function is strictly increasing for $u<3m_6$, so $m_4=m_5$. By Lemma~\ref{lem:law}, applied to the triple $\{1,4,5\}$, $m_4=4m_1$, and the triple $\{1,4,6\}$ gives $m_6=4\mu m_1$ with $(\mu+1)^4=16\mu^3$, that is,
\begin{equation}\label{eq:fourmasses}
(\mu-1)(\mu^3-11\mu^2-5\mu-1)=0 .
\end{equation}
Up to scale, two vectors of masses $(1,1,1,4,4,4\mu)$ with $\mu>0$ are left.

At an end of type $T(4,5;1)$ body~$1$ is not circled, by Lemma~\ref{lem:law}, and $m_4=m_5$. We exclude such an end for these two vectors of masses. The cluster $\{1,2,3,6\}$ satisfies the equations that we study in \S\ref{ss:block}, with body $1$ in the place of the common body, and the torque of $\{4,5\}$ gives the relation \eqref{eq:T1shared} with $\rho=1$. The pairs $14$ and $15$ contribute to this torque only at larger exponents. This follows from the equations of body $1$ and from Proposition~\ref{prop:second} for the balanced triangle $\{1,4,5\}$, where $\varepsilon_z=3$ and $\varepsilon_w=\frac32$. (These parts of Sections~\ref{sec:triangles} and~\ref{sec:shared} do not depend on the present proposition.) So this last step is a finite computation. Let $X_2,X_3,X_6$ be the leading coefficients of the coordinates $w$ of the bodies $2,3,6$ relative to body $1$. Put $x=X_3/X_2$ and $t=4\mu$. With $X_2+X_3+tX_6=0$ the torque relation becomes, after the square roots are removed, one of the four equations
\[
\bigl((1+x)^2\pm t^3x\bigr)^2=4x(1+x)^2,\qquad\bigl(x^2-1\pm t^3x\bigr)^2=-4x(1+x)^2 .
\]
Which of them it is depends on the signs $s_k$, and equal signs give the first one with the upper sign. The elimination of the other unknowns from the equations of the cluster leaves two more polynomial equations for $x$ and $u=P_{13}/P_{12}$, whose degrees in $u$ are $132$ and $156$. They are too long to be printed. For both values of $\mu$ and every root $x$ of the four equations, a common solution $u$ has $xu^2=1$. Then $Y_2=Y_3$, which is impossible at an end. This is proved with resultants modulo a prime number, $8089$ for $\mu=1$ and $3967$ for the other value, because a resultant that is different from zero modulo a prime is different from zero. (For equal signs both polynomials are first divided by a power of the factor that belongs to $xu^2=1$.) A short program in the release repeats the elimination and this last step. Two special cases of the elimination are excluded separately. For $u^3=1$ the equations do not determine the mass of body $1$. This does not occur, because the masses of $2$, $3$, $6$ are not equal, see \S\ref{ss:block}. For $t^6x^4=(1+x)^4(x^2\pm1)^2$ this equation takes the place of the two others, and it has no common root with the four equations above. The result is easily confirmed in floating-point arithmetic. If the mass of body $1$ is left free, the equations of the cluster have $1{,}872$ solutions for each of the two values of $\mu$, as in Example~\ref{ex:480}, and the masses of body $1$ that come out of them differ from $1$ by more than $0.09$ for $\mu=1$ and by more than $0.29$ for the other value. So there is no end of this type, and the assumption was wrong.
\end{proof}

We use this proposition for the nine cells of diagram~$58$ that are left and for some cells of the diagrams $30$ and $43$, in which the exponents force the type to be one of the $T(a,b;c)$. From now on $P$ is an end with $\ell(x(P))\le0$ whose type is none of these.
\section{Balanced triangles}\label{sec:triangles}

Often three bodies come so close to each other that the forces between them are larger than all other terms in their equations. These forces then cancel among themselves. In this section we show what this means at leading order and at the next order. This excludes more than three thousand cells (\S\ref{ss:others}), and it is used again in \S\S\ref{ss:seven} and~\ref{ss:twentynine}.

\subsection{The shape}\label{ss:shape}

\begin{definition}\label{def:balanced}
Let $T=\{a,b,c\}$ be three bodies such that $\zeta_{kl}=\alpha$ and $\omega_{kl}=\beta$ for the three pairs in $T$, and let $Z_{kl}$, $W_{kl}$, $P_{kl}$ be the leading coefficients of $z_{kl}$, $w_{kl}$, $p_{kl}$. The triangle $T$ is \emph{balanced} at the end $P$ if
\begin{equation}\label{eq:balanced}
\sum_{l\in T\setminus\{k\}}m_lP_{kl}^3Z_{kl}=0,\qquad\sum_{l\in T\setminus\{k\}}m_lP_{kl}^3W_{kl}=0\qquad(k\in T).
\end{equation}
\end{definition}

The word means that the forces inside $T$ cancel. It has nothing to do with the balanced configurations of Albouy and Chenciner. For example, a triangle of $zw$-edges is balanced if none of its bodies is circled and no other stroke meets it, because then the equations of its bodies at exponent $-2$ are \eqref{eq:balanced}.

The mass relation in the following lemma was found by Albouy and Kaloshin \cite[\S5.3, (16)]{AK12}.

\begin{lemma}\label{lem:balanced}
Let $T$ be balanced. Then there is $\lambda\ne0$ with $W_{kl}=\lambda Z_{kl}$ for the pairs in $T$. After a renaming of $a,b,c$,
\begin{equation}\label{eq:rootlaw}
\frac1{\sqrt{m_c}}=\frac1{\sqrt{m_a}}+\frac1{\sqrt{m_b}},\qquad\frac{Z_{ac}}{Z_{ab}}=\sqrt{\frac{m_c}{m_b}},\qquad\frac{Z_{cb}}{Z_{ab}}=\sqrt{\frac{m_c}{m_a}} .
\end{equation}
So the leading positions of $T$ lie on a line, with the lightest body $c$ between $a$ and $b$.
\end{lemma}

\begin{proof}
Write $Z_{kl}=Z_k-Z_l$, $W_{kl}=W_k-W_l$ and $c_{kl}=m_km_lP_{kl}^3$. Let $L$ be the symmetric $3\times3$ matrix with
\[
(Lv)_k=\sum_{l\ne k}c_{kl}(v_k-v_l).
\]
Then \eqref{eq:balanced} says that $LZ=LW=0$, and $L(1,1,1)=0$. Since $L\ne0$, the vectors $(1,1,1)$, $Z$ and $W$ are linearly dependent, and neither $Z$ nor $W$ is constant. Hence $W_{kl}=\lambda Z_{kl}$ with $\lambda\ne0$. From $P_{kl}^2Z_{kl}W_{kl}=1$ we get $P_{kl}=\sigma_{kl}\kappa/Z_{kl}$ with $\kappa^2=1/\lambda$ and signs $\sigma_{kl}=-\sigma_{lk}$. The equations \eqref{eq:balanced} of $a$ and of $b$ become
\[
\frac{Z_{ac}^2}{Z_{ab}^2}=\pm\frac{m_c}{m_b},\qquad\frac{Z_{cb}^2}{Z_{ab}^2}=\pm\frac{m_c}{m_a}.
\]
Since $Z_{ac}+Z_{cb}=Z_{ab}$, we have $\varepsilon\sqrt{m_c/m_b}+\varepsilon'\sqrt{m_c/m_a}=1$ with $\varepsilon,\varepsilon'\in\{\pm1,\pm i\}$. If one of the two numbers $\varepsilon,\varepsilon'$ were not real, the imaginary part would be different from zero, or the real part equal to zero. So both are real, and $1/\sqrt{m_c}=\varepsilon/\sqrt{m_b}+\varepsilon'/\sqrt{m_a}$. If $\varepsilon=\varepsilon'=1$, this is \eqref{eq:rootlaw}. If one of them is $-1$, we get the same statement with another body in the middle.
\end{proof}

\subsection{The next order}\label{ss:next}
For a set $T$ of three bodies we collect the terms in their equations that do not come from the forces inside $T$:
\begin{equation}\label{eq:outer}
F_k=m_k\Bigl(z_k-\sum_{l\notin T}m_lZ_{kl}^{\mathrm{f}}\Bigr),\qquad G_k=m_k\Bigl(w_k-\sum_{l\notin T}m_lW_{kl}^{\mathrm{f}}\Bigr)\qquad(k\in T),
\end{equation}
where $Z^{\mathrm f}_{kl}$ and $W^{\mathrm f}_{kl}$ are the forces of \S\ref{ss:ends}. By \eqref{eq:sys}, $F_k=\sum_{l\in T}m_km_lp_{kl}^3z_{kl}$ and $G_k=\sum_{l\in T}m_km_lp_{kl}^3w_{kl}$. With $U_T=\sum_{k<l\in T}m_km_lp_{kl}$ this gives the identities
\begin{equation}\label{eq:virialT}
\sum_{k\in T}F_k=\sum_{k\in T}G_k=0,\qquad\sum_{k\in T}w_kF_k=\sum_{k\in T}z_kG_k=U_T .
\end{equation}

Let $T$ be balanced. The forces inside $T$ have the exponents $-\frac12(\alpha+3\beta)$ in the colour $z$ and $-\frac12(3\alpha+\beta)$ in the colour $w$, and since they cancel, $F_k$ and $G_k$ have larger exponents. Let
\[
\varepsilon_z=\min_{k\in T}e(F_k)+\tfrac12(\alpha+3\beta)>0,\qquad\varepsilon_w=\min_{k\in T}e(G_k)+\tfrac12(3\alpha+\beta)>0
\]
be the relative orders of the outer terms (with the value $\infty$ if all outer terms of a colour vanish identically), and let $\hat F=(\hat F_a,\hat F_b,\hat F_c)$ and $\hat G$ be the vectors of the coefficients of the $F_k$, $G_k$ at the least exponents. Put
\[
f=(Z_b-Z_c,\;Z_c-Z_a,\;Z_a-Z_b).
\]

\begin{proposition}\label{prop:second}
Let $T$ be balanced at an end.
\begin{enumerate}[label=\textup{(\alph*)}]
\item If $\varepsilon_z<2\varepsilon_w$, then $\hat F$ is a multiple of $f$. In particular all three bodies of $T$ have an outer term of the least order.
\item It is impossible that $2\varepsilon_z<\varepsilon_w$.
\item If $2\varepsilon_z=\varepsilon_w$ and $\hat F=cf$, then $\sum_{k\in T}Z_k\hat G_k=\kappa c^2$ with a number $\kappa\ne0$ that depends only on the masses and the leading coefficients of $T$.
\end{enumerate}
The same holds with $z$ and $w$ exchanged.
\end{proposition}

For five bodies statement (b) is \cite[Lemma~8.12]{CT26a}, with the same proof.

\begin{proof}
We rescale $z_{kl}$ and $w_{kl}$ on $T$ by powers of $t$ so that they have limits $Z_{kl}$, $W_{kl}$, and a further scaling of $w$ gives $\lambda=1$, $W=Z$. Consider the function
\[
u(X,Y)=\sum_{k<l\in T}m_km_l\bigl((X_k-X_l)(Y_k-Y_l)\bigr)^{-1/2}
\]
near $(Z,Z)$, with the branches that give $P_{kl}$. Then $\partial u/\partial Y_k=-\frac12F_k$ and $\partial u/\partial X_k=-\frac12G_k$ in the rescaled quantities, so \eqref{eq:balanced} says that $(Z,Z)$ is a critical point of $u$.

The function $u$ is invariant under translations of $X$ and of $Y$ and homogeneous of degree $-\frac12$ in $X$ and in $Y$. So the orbit $K$ of $(Z,Z)$ under translations and scalings of $X$ and $Y$ consists of critical points, and $u=0$ on $K$ by Euler's identity. For a pair $kl$ the second derivatives of $m_km_l(xy)^{-1/2}$ at $x=y=Z_{kl}$ are $\frac34c_{kl}$, $\frac14c_{kl}$, $\frac34c_{kl}$. So the Hessian of $u$ at $(Z,Z)$ is
\[
\mathcal H=\begin{pmatrix}\frac34L&\frac14L\\[2pt]\frac14L&\frac34L\end{pmatrix}.
\]
The matrix $L\ne0$ is symmetric and annihilates $(1,1,1)$ and $Z$. Hence $L=\ell\,ff^{\mathsf T}$ with $\ell\ne0$, and the kernel of $\mathcal H$ has dimension four. This is the dimension of $K$. Hence $u$ is nondegenerate in the directions transversal to $K$. It follows that near $(Z,Z)$ the distance of a point from $K$ is $O(|du|)$, and that $u=O(|du|^2)$.

(a) Let $\delta=\min(\varepsilon_z,\varepsilon_w)$. Then $u$ has relative order at least $2\delta$, and $2\delta>\varepsilon_z$ by assumption. By \eqref{eq:virialT}, $\sum_k\hat F_k=0$ and $\sum_kZ_k\hat F_k=0$. The solutions of these two equations are the multiples of $f$.

(b), (c) Let $\varepsilon_w\ge2\varepsilon_z$. By (a), $\hat F=cf$, and $c\ne0$. The leading part of $du$ is $-\frac12(0,cf)$ at the order $\varepsilon_z$. A displacement $(\xi,\eta)$ transversal to $K$ with $\mathcal H(\xi,\eta)=-\frac12(0,cf)$ satisfies $L\xi=-\frac13L\eta$ and $L\eta=-\frac34cf$, hence $\ell\langle f,\eta\rangle=-\frac34c$. The value of $u$ at the order $2\varepsilon_z$ is therefore
\[
\tfrac12\bigl\langle(\xi,\eta),\mathcal H(\xi,\eta)\bigr\rangle=-\tfrac14c\,\langle f,\eta\rangle=\frac{3c^2}{16\,\ell}\ne0 .
\]
On the other hand $u=\sum_kz_kG_k$ has relative order at least $\varepsilon_w$ by \eqref{eq:virialT}. If $\varepsilon_w>2\varepsilon_z$, this is a contradiction, and if $\varepsilon_w=2\varepsilon_z$, comparing coefficients gives (c) with $\kappa=3/(16\ell)$.
\end{proof}

\begin{example}\label{ex:onebody}
Suppose that $T$ is balanced and that among all outer terms of its bodies one alone has the least relative order in both colours, for instance the force of a body $l\notin T$ that is closer to $c$ than to $a$ and $b$. If it belongs to the colour $z$, then $\varepsilon_z<\varepsilon_w$ and $\hat F$ has only one nonzero entry. This contradicts (a).
\end{example}

\subsection{The cells outside the nine diagrams}\label{ss:others}
Of the \NumLeftOther{} cells in the last line of Table~\ref{tab:left}, \NumWhole{} belong to the diagrams $18$, $19$, $27$, $36$, $77$, $81$ and $89$, which are excluded as a whole, by algebra and the energy bound and without a cover.\cert{} We give the argument for one of them.

\begin{example}\label{ex:eightyone}
In diagram~$81$ there is one $z$-stroke $56$, with $5$ and $6$ $z$-circled, and one $w$-stroke $34$, with $3$ and $4$ $w$-circled. The torques of $\{5,6\}$ and $\{3,4\}$ give $m_1=m_2$, $m_3=m_4$ and $m_5=m_6$, and the only pairs with $x\ge0$ are $12$, $34$ and $56$. They have $x=0$, and each of them is a complex relative equilibrium of two bodies, with $P_{kl}^3=1/(m_k+m_l)$ \cite[Proposition~6.8]{TomG}. So $E\le h(\{1,2\})+h(\{3,4\})+h(\{5,6\})$, and by Lemma~\ref{lem:hsum} this is less than $h(\{1,\dots,6\})$, which contradicts \eqref{eq:hoelder}.
\end{example}

The other cells are excluded one by one, for the following reasons.\cert
\begin{enumerate}[label=(\arabic*)]
\item \emph{Conjugation}, \NumConj{} cells. A body lies identically at the centre of mass in one colour and not in the other. This contradicts Proposition~\ref{prop:curve}(b).
\item \emph{A balanced triangle}, \NumTriangleCells{} cells of the diagrams $8$, $12$, $13$, $15$, $16$ and $17$. The masses satisfy \eqref{eq:rootlaw}, and the trees of the cell determine which bodies of the triangle feel the outer terms of least order. Lemma~\ref{lem:balanced} and Proposition~\ref{prop:second} are combined with the leading equations, sometimes after a subdivision of the cell by the order of the outer terms.
\item \emph{The energy}, \NumEnergy{} cells. The terms of exponent zero in $U=E$, after identities such as \eqref{eq:virialT} have been used, would give $E=0$, or a value of $E$ that violates \eqref{eq:hoelder}.
\item \emph{A combination} of these arguments with each other, with the leading equations and with the equations of the next orders, \NumCombined{} cells. Example~\ref{ex:ninetynine} is a simple case. Seven of the cells, in the diagrams $30$, $101$, $102$ and $117$, need a computation of their own.
\item \emph{The balance of the ends}, \NumBalance{} cells of the diagrams $30$ and $43$. In these cells the exponents force the type of the end to be one of the $T(a,b;c)$ of \S\ref{ss:twenty}.
\end{enumerate}
The release contains the list of all \NumLeftOther{} cells, each with its trees and the reason for its exclusion (see Data availability at the end).

\begin{example}\label{ex:ninetynine}
One cell of diagram~$99$ is left. The $z$-strokes are $34$ and $56$, the $w$-strokes are $36$ and $45$, and the bodies $3,4,5,6$ are circled in both colours. In the cell $x=0$ holds for these four pairs and for the pair $12$, and $x=-2$ for the others. So at the exponent $-2$ the coefficients of the $z_k$ satisfy $Z_3=Z_6$ and $Z_4=Z_5$, and in the $z$-equations of $3,4,5,6$ there are only the forces of the two $z$-strokes. The equations of $3$ and $4$ give $m_3Z_3+m_4Z_4=0$ and $P_{34}^3=1/(m_3+m_4)$, those of $5$ and $6$ give $m_6Z_3+m_5Z_4=0$ and $P_{56}^3=1/(m_5+m_6)$. Hence $m_3m_5=m_4m_6$. In the same way $P_{kl}^3=1/(m_k+m_l)$ holds for the pairs $36$ and $45$, by the $w$-equations, and for the pair $12$. So $E\le h(\{1,2\})+h(\{3,4\})+h(\{5,6\})+h(\{3,6\})+h(\{4,5\})$. In a suitable unit of mass
\[
m_3=pr,\quad m_4=qr,\quad m_5=qs,\quad m_6=ps\qquad\text{with }p+q=r+s=1 .
\]
Since $x^{5/3}\le x-\frac23x(1-x)$ for $0\le x\le1$, the last four terms add up to
\[
pq\,(r^{5/3}+s^{5/3})+rs\,(p^{5/3}+q^{5/3})\le pq+rs-\tfrac83\,pqrs<pq+rs-2pqrs=h(\{3,4,5,6\}) .
\]
By Lemma~\ref{lem:hsum} $E<h(\{1,\dots,6\})$, which contradicts \eqref{eq:hoelder}.
\end{example}

\subsection{The diagrams 7 and 11}\label{ss:seven}
In these diagrams no body is circled. Diagram~$11$ has a triangle of $z$-strokes and a triangle of $w$-strokes. The next lemma excludes it. Its proof compares exponents for all positions of the two triangles and uses Lemma~\ref{lem:balanced} and \eqref{eq:hoelder} once. It is given in Appendix~\ref{sec:appeleven}.

\begin{lemma}\label{lem:eleven}
If an end $P$ of a positive curve has diagram $11$, then $\ell(x(P))>0$.
\end{lemma}

Diagram~$7$ has a triangle $T=\{4,5,6\}$ of $zw$-edges, which is balanced, and three bodies without strokes.

\begin{proposition}\cert\label{prop:seven}
Let $P$ be an end with diagram $7$ and $\ell(x(P))\le0$. After a renaming of the bodies its type has the following form. The three pairs in $\{4,5,6\}$ have $x=1$, the pairs in a second set have $x=0$, and all remaining pairs have a common value $x=-n<0$. The second set is one of
\[
\text{\textup{(A)} }\{16,23,25,34\},\qquad\text{\textup{(B)} }\{16,23\},\qquad\text{\textup{(C)} }\{12,13,24,25,26,34,35,36\}.
\]
None of the three types occurs at an end of a positive curve.
\end{proposition}

The leading equations, and for some types comparisons of the next order as in Proposition~\ref{prop:second}, exclude for all masses every type with $\ell\le0$ except (A), (B) and (C).\cert{} The types (A) and (B) are excluded by the following argument.

\emph{Types} (A) \emph{and} (B). We determine the exponents. On $T$ we have $\zeta=\omega=1$. Since $x_{14}=x_{15}=-n$ and $x_{16}=0$, Lemma~\ref{lem:orders}(c) for the triangles $146$ and $156$ gives, up to an exchange of the colours, $\zeta_{1k}=-1-2n$ for $k\in T$, $\omega_{16}=1+2n$ and $\omega_{14}=\omega_{15}=1$. Let $l$ be one of the bodies $2,3$. If $x_{kl}=0$ for some $k\in T$, the same argument applies to $l$. Otherwise the numbers $\zeta_{kl}$ and $\omega_{kl}$ do not depend on $k\in T$. In both cases the triangles $1lk$ and $x_{1l}=-n$ leave only $\zeta_{kl}=-1-2n$ for all $k\in T$, with the same choice of the colours as for body $1$, and it follows that $\omega_{kl}\ge1$ for all pairs. Hence $e(w_k)\ge1$ for all $k$, with equality for at least two of the bodies of $T$. The forces between $T$ and the other bodies have larger exponents than $1$ in the colour $w$. Therefore $\varepsilon_w=3$ in the notation of Proposition~\ref{prop:second}.

In the colour $z$ the bodies of $T$ have a common coefficient $Z_T$ at the exponent $-1-2n$, and the only forces between $T$ and the other bodies with this exponent are those of the pairs with $x=0$. So at this exponent the outer term $F_k$ of a body $k\in T$ has the coefficient
\[
m_k\bigl(Z_T-m_lP_{kl}^3(Z_T-Z_l)\bigr)\quad\text{if }x_{kl}=0\text{ for some }l\in\{1,2,3\},\qquad m_kZ_T\quad\text{otherwise}.
\]
In type (B) these three numbers are not all zero, so $\varepsilon_z=1-2n<\frac12\varepsilon_w$. This contradicts Proposition~\ref{prop:second}(b). In type (A) we get the same contradiction unless
\[
Z_T=m_1P_{16}^3(Z_T-Z_1)=m_2P_{25}^3(Z_T-Z_2)=m_3P_{34}^3(Z_T-Z_3).
\]
Suppose this. The $z$-equations of the bodies $1,2,3$ are $Z_1=m_6P_{16}^3(Z_1-Z_T)$, $Z_2=m_5P_{25}^3(Z_2-Z_T)$ and $Z_3=m_4P_{34}^3(Z_3-Z_T)$, so $P_{kl}^3=1/(m_k+m_l)$ for the pairs $16$, $25$, $34$. For the pair $23$ we have $(\zeta_{23},\omega_{23})=(-1,1)$. In the colour $w$ at the exponent $1$ the only force on the bodies $1$, $2$, $3$ is that between $2$ and $3$, and $\omega_{16}$, $\omega_{25}$, $\omega_{34}$ are larger than $1$. So the coefficients satisfy $W_1=W_6=0$, $W_5=W_2$, $W_4=W_3$, and the equations of $2$ and $3$ give $m_2W_2+m_3W_3=0$ and $P_{23}^3=1/(m_2+m_3)$. From $\sum m_kw_k=0$ we get $m_4W_4+m_5W_5=0$. Hence $m_2m_4=m_3m_5$, and body $6$ lies at the centre of mass of $4$ and $5$. By \eqref{eq:rootlaw} this is possible only if $m_4=m_5$, and then $m_2=m_3$. By \eqref{eq:virialT} the pairs in $T$ contribute $U_T=\sum_{k\in T}(z_k-z_6)G_k$ to $U$, and this has an exponent of at least $2$. Therefore the equation $U=E$ at the exponent zero says that $E$ is the sum of the terms of the pairs $16$, $23$, $25$, $34$, and $E\le h(\{1,6\})+2h(\{2,5\})+h(\{2,3\})$. With $m_2=m_3=a$ and $m_4=m_5=b$ we have
\[
(2a+2b)^{1/3}\bigl(2h(\{2,5\})+h(\{2,3\})\bigr)=2^{4/3}ab+a^2\Bigl(1+\frac ba\Bigr)^{1/3}<a^2+4ab+b^2 ,
\]
so $2h(\{2,5\})+h(\{2,3\})<h(\{2,3,4,5\})$. By Lemma~\ref{lem:hsum} $E<h(\{1,\dots,6\})$, which contradicts \eqref{eq:hoelder}.

\emph{Type} (C). Here the bodies form a rectangle. In the colour $z$, after an exchange of the colours if necessary, $1$ and $2$ are close to each other, and so are $3,4,5,6$. In the colour $w$ the groups are $\{1,3\}$ and $\{2,4,5,6\}$. Let $\zeta_{12}=\zeta_{3k}=\beta_1$ and $\omega_{13}=\omega_{2k}=\beta_2$ for $k\in T$. Then $\beta_1,\beta_2\le1$, because $\zeta=\omega=1$ on $T$, and $n=\frac12(\beta_1+\beta_2)>0$. The leading equations of the bodies $1$, $2$, $3$ and of $T$ as a whole give
\[
m_1M_T=m_2m_3\quad\text{with }M_T=m_4+m_5+m_6,\qquad P_{12}^3=\frac1{m_1+m_2},\qquad P_{13}^3=\frac1{m_1+m_3} .
\]
To find $n$ we vary $\Phi$. We multiply the $w$-distance between the groups $\{1,3\}$ and $\{2,4,5,6\}$ by $e^{g}$ and the $z$-distances inside $\{1,2\}$ and inside $\{3,4,5,6\}$ by $e^{-g}$, and we keep the centres of mass. Then the product $z_{kl}w_{kl}$ changes only at exponents $\ge2n$ for the pairs with $x=0$. It is multiplied by $e^{g}$, at leading order, for the pairs with $x=-n$, and by $e^{-g}$ for the pairs in $T$. Because of $m_1M_T=m_2m_3$ the function $J$ changes only at exponents $\ge2n$. At a critical point of $\Phi$ the derivative with respect to $g$ is zero, so
\begin{equation}\label{eq:typeC}
m_2m_3p_{23}+m_1\sum_{k\in T}m_kp_{1k}=U_T
\end{equation}
up to terms of exponents $\ge2n$. The left side has the coefficient $V=m_2m_3P_{23}+m_1\sum_{k\in T}m_kP_{1k}$ at the exponent $n$. The leading coefficients satisfy $Z_{23}W_{23}=-Z_{1k}W_{1k}$, so $P_{23}=\pm iP_{1k}$, and $V\ne0$ for all choices of the signs. The outer terms of $T$ have relative orders $\varepsilon_z,\varepsilon_w\ge1$, so $U_T$ has only exponents $\ge1$, by the proof of Proposition~\ref{prop:second}. Hence $n\ge1$, and $\beta_1=\beta_2=1$: in one of the colours the bodies $2$ and $3$ are as close to $T$ as the bodies of $T$ are to each other.

By \eqref{eq:rootlaw} we may assume that $m_4=1$, $m_5=r^{-2}$, $m_6=(1-r)^{-2}$ with $0<r\le\frac12$, after a renaming in $T$. The outer terms of $T$ have the form $\hat F=c\,f$ and $\hat G=c'f$, by Proposition~\ref{prop:second}(a). For body $3$ this means
\[
(m_3+M_T)P_{34}^3=1+\kappa,\qquad(m_3+M_T)P_{35}^3=1-r^3\kappa,\qquad(m_3+M_T)P_{36}^3=1-(1-r)^3\kappa,
\]
with $\kappa\ne0$. Since the $P_{3k}^{-2}$ are proportional to the distances of $3$ from the bodies of $T$ in the colour $z$, they satisfy $P_{34}^{-2}=rP_{35}^{-2}+(1-r)P_{36}^{-2}$. This is one equation for $\kappa$, with finitely many solutions for given $r$. The numbers $P_{2k}$ satisfy the same equations with $m_2$ in the place of $m_3$ and with a solution $\kappa'$ of the same equation. So for given $r$ and one of finitely many choices of $\kappa$ and $\kappa'$ only $m_2$ and $m_3$ are free. At the exponent $1$ the relation \eqref{eq:typeC} is
\[
m_2m_3P_{23}+m_1\sum_{k\in T}m_kP_{1k}=\frac{3c^2-2cc'+3c'^2}{16\,\ell} .
\]
The right side is the coefficient of $U_T$, computed as in the proof of Proposition~\ref{prop:second}(c) with the same $\ell$ and with $\lambda=1$. This is a complex equation for the two real numbers $m_2$ and $m_3$, and the terms with the exponent $2$ give a second one. (It is too long to be printed here, and stands with all its definitions in the release, see Data availability.) A cover of the interval $0<r\le\frac12$ shows that they have no common solution, whatever the signs of the $P_{kl}$ are.\cert{} In this case neither \eqref{eq:hoelder} nor the reality of $E$ is used.

\subsection{Diagram 47}\label{ss:fortyseven}

\begin{proposition}\cert\label{prop:fortyseven}
No end of a positive curve has diagram $47$.
\end{proposition}

Here $\{4,5,6\}$ is a triangle of $zw$-edges, the bodies $1,2,3$ are joined to $6,5,4$ by one $z$-stroke each, and all bodies are $z$-circled. The forces inside $\{4,5,6\}$ cancel in the colour $w$. Most of the $70$ cells of this diagram are excluded by the arguments of \S\ref{ss:others}. Four cells need more.

In three of them the leading equations are the same. Let $Z_k$ be the coefficient of $z_k$ at the exponent $-2$, normalized such that $Z_4=Z_5=Z_6=1$. Then $Z_1=Z_2=X$, and we put $Z_3=x$. The pairs with $x_{kl}=0$ are the three $z$-strokes $16$, $25$, $34$ and the pair $12$, so $E$ is the sum of their terms. With $m_6=1$ and $\mu=m_5$ the leading equations give $m_2=\mu m_1$, $m_4=\mu^{3/2}/(1+\mu)^2$ and $m_1(1+\mu)X+m_3x+1+\mu+m_4=0$. For given masses the leading equations leave a one-parameter family of solutions with the parameter $x$, and $E$ becomes a function $E_0(x)$. At an end $E_0'(x)=0$. The sum $V(x)$ of the terms of the pairs that move apart is the term of the next order in $U=E$, so $V(x)=0$. The terms after that form a quadratic form in the displacement of $x$ and a small quantity. Up to constant factors its coefficients are $E_0''(x)$, $V'(x)$ and an explicit number $E_2$, and as in Proposition~\ref{prop:degenerate}(a) it must have a double zero. With a suitable normalization of $E_2$ this means
\[
V'(x)^2=E_0''(x)\,E_2 .
\]
Now we count. By the symmetry that exchanges $5$ and $6$ we may assume $0<\mu\le1$. We write $(X-1)/(1-x)=\bigl((\theta^2-1)/(2\theta)\bigr)^2$ with a complex number $\theta$. The equation $E_0'=0$ gives $x$ and $X$ as algebraic functions of $\mu$ and $\theta$, and $V=0$ and the centre of mass give $m_1$, $m_3$ and one more equation. Since $\theta$ and $1/\theta$ belong to the same solution, we may assume $|\theta|\le1$. So $(\mu,\theta)$ runs over a compact set of dimension three. A cover of this set shows that at each point one of the masses $m_1$, $m_3$ is not positive, or the last equation for $\theta$ does not hold, or the condition for the double zero does not hold.

In the fourth cell $x_{kl}=0$ for the pairs in $\{1,2,3\}$ as well, and $x_{kl}=-\frac12$ for the six pairs between $\{1,2,3\}$ and $\{4,5,6\}$ that are not $z$-strokes. We write $k'=7-k$, so that the $z$-strokes are the pairs $kk'$. The coefficients of the $w_k$ at the exponent $1$ satisfy
\[
W_{k'}=W_k\quad(k\le3),\qquad\sum_{k\le3}m_kW_k=0,\qquad\sum_{k\le3}m_{k'}W_k=0 .
\]
The sum $V$ of the terms of the six pairs with $x=-\frac12$ is the term of the next order in $U=E$, so $V=0$. The vectors $(m_1,m_2,m_3)$ and $(m_6,m_5,m_4)$ are not proportional. Otherwise the forces inside $\{4,5,6\}$ would cancel in the colour $z$ too, and Lemma~\ref{lem:balanced} would give $|W_p-W_q|=\kappa\sqrt{m_pm_q}$ for $p,q\ge4$. The largest of these three numbers is the sum of the two others, say of $\kappa a$ and $\kappa b$, and up to a factor the real part of $V$ would be $\pm a^{3/2}\pm b^{3/2}\pm(a+b)^{3/2}\ne0$. So $(W_1,W_2,W_3)$ is a multiple of the vector product of $(m_1,m_2,m_3)$ and $(m_6,m_5,m_4)$, and we may assume that it is real. The forces inside $\{4,5,6\}$ are in balance in the colour $w$, and the terms of these pairs cancel in $U=E$ at the exponent $-1$. This gives
\[
\frac{(m_4m_5)^{2/3}}{(W_4-W_5)^{1/3}}+\frac{(m_5m_6)^{2/3}}{(W_5-W_6)^{1/3}}+\frac{(m_6m_4)^{2/3}}{(W_6-W_4)^{1/3}}=0
\]
with real cube roots. (The cube roots of unity that could stand in front of the three terms are equal, because $W_4-W_5$, $W_5-W_6$ and $W_6-W_4$ do not all have the same sign.) The terms of $V$ are real or imaginary, up to a common factor, so $V=0$ gives two more real equations. The three equations leave finitely many curves for the ratios $m_1:m_2:m_3$ and $m_4:m_5:m_6$. Over a point of these curves the $P_{kl}$ with $k,l\le3$ satisfy
\[
W_k=\sum_{l\le3}m_lP_{kl}^3(W_k-W_l),\qquad\frac1{P_{12}^2(W_1-W_2)}+\frac1{P_{23}^2(W_2-W_3)}+\frac1{P_{31}^2(W_3-W_1)}=0,
\]
and $P_{13}/P_{12}$ is a root of a polynomial of degree twelve. Put $\lambda=(m_1+m_2+m_3)/\sum_{k\le6}m_k$. The $z$-equations of $1,2,3$ give $m_{k'}P_{kk'}^3=1-\lambda$. Let $Z_k$ for $k\le3$ be the coefficient of $z_k$ at the exponent $-1$, relative to the centre of mass of $\{1,2,3\}$, so that $Z_k-Z_l=P_{kl}^{-2}(W_k-W_l)^{-1}$. At the exponent $1$ the pairs inside $\{1,2,3\}$ contribute to $U$ the same amount as the three $z$-strokes, and the six other pairs contribute a multiple of $V$, which is zero; the pairs inside $\{4,5,6\}$ contribute only from the exponent $2$ on, by \eqref{eq:virialT}. So the equation $U=E$ becomes
\[
\sum_{k\le3}m_km_{k'}P_{kk'}\Bigl(\lambda Z_k-\sum_{l\le3}m_lP_{kl}^3(Z_k-Z_l)\Bigr)=0 .
\]
So each root determines $\lambda$, up to the choice of the cube roots $P_{kk'}$, and $\lambda$ has to be real and to lie between $0$ and $1$. A cover of the curves shows that for all roots with this property $U=E$ fails at the next exponent, which is $\frac32$.
\section{Two clusters that move apart}\label{sec:clusters}

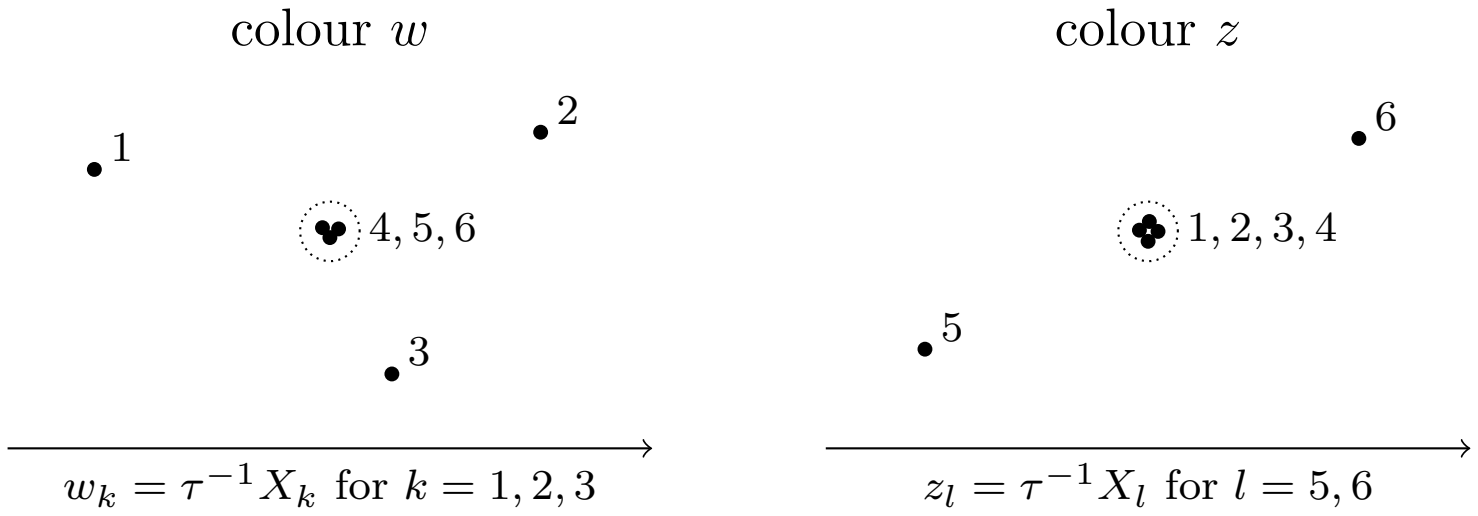
\begin{figure}[ht]
\centering
\begin{tikzpicture}[scale=0.82]
  \begin{scope}
    \draw[->] (-2.6,-1.35)--(2.6,-1.35);
    \node[font=\small] at (0,2.05) {colour $w$};
    \foreach \x/\y/\n in {-1.9/0.9/1,1.7/1.2/2,0.5/-0.75/3} {\fill (\x,\y) circle (0.06); \node[font=\scriptsize] at (\x+0.22,\y+0.18) {\n};}
    \fill (0,0.35) circle (0.06); \fill (0.07,0.42) circle (0.06); \fill (-0.06,0.43) circle (0.06);
    \node[font=\scriptsize] at (0.75,0.40) {$4,5,6$};
    \draw[densely dotted] (0,0.40) circle (0.24);
    \node[font=\scriptsize] at (0,-1.65) {$w_k=\tau^{-1}X_k$ for $k=1,2,3$};
  \end{scope}
  \begin{scope}[shift={(6.6,0)}]
    \draw[->] (-2.6,-1.35)--(2.6,-1.35);
    \node[font=\small] at (0,2.05) {colour $z$};
    \fill (-1.8,-0.55) circle (0.06); \node[font=\scriptsize] at (-1.58,-0.37) {5};
    \fill (1.7,1.15) circle (0.06); \node[font=\scriptsize] at (1.92,1.33) {6};
    \fill (0,0.32) circle (0.06); \fill (0.08,0.40) circle (0.06); \fill (-0.07,0.41) circle (0.06); \fill (0.01,0.48) circle (0.06);
    \node[font=\scriptsize] at (0.92,0.40) {$1,2,3,4$};
    \draw[densely dotted] (0,0.40) circle (0.24);
    \node[font=\scriptsize] at (0,-1.65) {$z_l=\tau^{-1}X_l$ for $l=5,6$};
  \end{scope}
\end{tikzpicture}
\caption{The two clusters of diagram~$94$ near an end, $\tau\to0$. In the colour $w$ the bodies $1,2,3$ are far from each other and from the rest, in the colour $z$ the bodies $5$ and $6$. Within each cluster the products $z_{kl}w_{kl}$ stay finite.}\label{fig:clusters}
\end{figure}

In the diagrams $29$, $66$, $88$, $94$ and $98$ the bodies form two clusters. In the colour $w$ the bodies of the first cluster are far from each other and from the rest, and the second cluster shrinks to a point. In the colour $z$ it is the other way round (Figure~\ref{fig:clusters}). This cannot happen for real configurations, where $w_k=\bar z_k$. The products $z_{kl}w_{kl}$ stay bounded inside the clusters, and between the clusters they tend to infinity. So the interaction of the clusters is weak, and we treat it by perturbation theory. In this section we do this for the diagrams $88$, $94$ and $98$, in which each cluster keeps a finite size. In the diagrams $29$ and $66$ one of the clusters also shrinks in the product $zw$. The modifications for them are described in Section~\ref{sec:shared}.

\subsection{Split ends}\label{ss:split}

\begin{definition}\label{def:split}
Let $A\cup B=\{1,\dots,6\}$ with $|A\cap B|\le1$. An end \emph{splits} into the clusters $A$ and $B$ if
\begin{align*}
&(\zeta_{kl},\omega_{kl})=(2,-2)\ \text{ for }k,l\in A,\qquad(\zeta_{kl},\omega_{kl})=(-2,2)\ \text{ for }k,l\in B,\\
&(\zeta_{kl},\omega_{kl})=(-2,-2)\ \text{ for }k\in A\setminus B,\ l\in B\setminus A,
\end{align*}
and if a body $s\in A\cap B$ satisfies $e(z_s),e(w_s)\ge2$.
\end{definition}

So $x=0$ for the pairs inside the clusters and $x=-2$ for the pairs between them.

\begin{lemma}\label{lem:split}
An end with diagram $88$ splits into $A=\{1,2,3,4\}$ and $B=\{5,6\}$, an end with diagram $94$ into $A=\{1,2,3,4\}$ and $B=\{4,5,6\}$, and an end with diagram $98$ into $A=\{1,2,3\}$ and $B=\{4,5,6\}$.
\end{lemma}

\begin{proof}
All pairs of $A$ are $w$-strokes, and all $w$-circled bodies lie in $A$. By Lemma~\ref{lem:rules}(vi) the pairs of $A$ have a common value $x$, and $\omega=3x-2$, $\zeta=2-x$ by Lemma~\ref{lem:orders}. If a body of $A$ is not $w$-circled, then $\omega=-2$ on its pairs with circled bodies, and $x=0$. If all are circled and $x>0$, then all $w_k$ with $k\in A$ have the same coefficient $W\ne0$ at exponent $-2$, and $\sum m_kw_k=0$ gives $W\sum_{k\in A}m_k=0$, a contradiction. The same argument applies to $B$ and $z$. For $k\in A\setminus B$ and $l\in B\setminus A$, $k$ is $w$-circled and not $z$-circled, and $l$ is $z$-circled and not $w$-circled, so $\zeta_{kl}=\omega_{kl}=-2$. For $k\in A\setminus B$ all terms on the right of the $z$-equation have exponent at least $2$, so $e(z_k)\ge2$, and the same holds for $z_s=z_k-z_{ks}$. The argument for $w_s$ is the same.
\end{proof}

Put $\tau=t^{d_P}$, so that a function of exponent $e$ has order $\frac e2$ in $\tau$. At a split end we use the coordinates $X_k$, $Y_k$ given by
\begin{equation}\label{eq:XY}
\begin{aligned}
&w_k=\tau^{-1}X_k,\quad z_k=\tau\,Y_k\quad(k\in A\setminus B),\qquad z_l=\tau^{-1}X_l,\quad w_l=\tau\,Y_l\quad(l\in B\setminus A),\\
&z_s=\tau\,Y_s,\quad w_s=\tau\,Y_s'\quad(s\in A\cap B).
\end{aligned}
\end{equation}
We call $X_k$ the \emph{far} and $Y_k$ the \emph{near} coordinate. A common body $s$ has a far coordinate in each cluster, $X_s=\tau^2Y_s'$ in $A$ and $X_s'=\tau^2Y_s$ in $B$, and both tend to zero. Let $q\in\C^{12}$ be the vector of these coordinates. For $\tau\ne0$ it is a rescaling of $(z,w)$. Along the end, $q$ has a limit $q_0$, and by Definition~\ref{def:split} the limits of $X_k$, and of the differences $X_k-X_l$, $Y_k-Y_l$ inside a cluster, are not zero.

\subsection{An expansion in the distance between the clusters}\label{ss:reduced}
By Lemma~\ref{lem:critical} complex configurations are the critical points of $\Phi=U+\frac12J$, and $\Phi=\frac32E$ is constant on $C$. We write $\Phi$ in the new coordinates and denote it by $\Phi_\tau(q)$. For a pair between the clusters
\[
p_{kl}^2=\frac{-\tau^2}{(X_k-\tau^2Y_l)(X_l-\tau^2Y_k)},\qquad p_{kl}=\tau D_{kl}\bigl(1+O(\tau^2)\bigr),\qquad D_{kl}^2=-\frac1{X_kX_l}.
\]
Hence
\begin{equation}\label{eq:Phitau}
\Phi_\tau(q)=\Phi_A(q)+\Phi_B(q)+\tau\,V(q)+\tau^2R(q)+O(\tau^3).
\end{equation}
Here $\Phi_A$ is the function $U+\frac12J$ of the cluster $A$ alone,
\[
\Phi_A=\sum_{k<l\in A}\frac{m_km_l}{\sqrt{(X_k-X_l)(Y_k-Y_l)}}+\frac12\sum_{k\in A}m_kX_kY_k,
\]
with $X_s=0$ for a common body, $\Phi_B$ is defined in the same way, and
\[
V=\sum_{k\in A\setminus B,\;l\in B\setminus A}m_km_lD_{kl}.
\]
If $A$ and $B$ are disjoint, then $R=0$. If they have the common body $s$, the small numbers $X_s=\tau^2Y_s'$ and $X_s'=\tau^2Y_s$ contribute to $R$, and
\begin{equation}\label{eq:R}
2R=Y_s'\sum_{k\in A\setminus s}m_kY_k+Y_s\sum_{l\in B\setminus s}m_lY_l+m_sY_sY_s'\qquad\text{at the critical points of }\Phi_A+\Phi_B .
\end{equation}
Indeed, $R=Y_s'\,\partial U_A/\partial X_s+Y_s\,\partial U_B/\partial X_s'+\frac12m_sY_sY_s'$. Since $U_A$ is invariant under translations of $X$, $\partial U_A/\partial X_s=-\sum_{k\ne s}\partial U_A/\partial X_k$, and this is $\frac12\sum_{k\ne s}m_kY_k$ at a critical point.

The function $\Phi_0=\Phi_A+\Phi_B$ is invariant under $(X,Y)\mapsto(cX,c^{-1}Y)$ on each of the two clusters separately. The first of these scalings combined with the inverse of the second is the rotation of the whole configuration. The same scaling on both clusters amounts to a change of $\tau$ into $c^{-1}\tau$ in \eqref{eq:XY}. Hence critical points of $\Phi_0$ come in orbits of the group $(\C^*)^2$, and we call a critical point $q_0$ \emph{nondegenerate} if the kernel of the Hessian $\mathcal H_0$ of $\Phi_0$ at $q_0$ is the tangent space $\mathfrak g$ of the orbit.

\begin{theorem}\label{thm:orders}
Let $q_0$ be the limit of $q$ at a split end of a positive curve.
\begin{enumerate}[label=\textup{(\alph*)}]
\item $q_0$ is a critical point of $\Phi_A+\Phi_B$, and
\begin{equation}\label{eq:T1}
V(q_0)=0 .
\end{equation}
\item The energy is $E=E_A+E_B$, where $E_A=\sum_{k<l\in A}m_km_lP_{kl}$ and $E_B=\sum_{k<l\in B}m_km_lP_{kl}$ with the limits $P_{kl}$ of the $p_{kl}$. In particular $E_A+E_B$ is real and positive, and $\sigma^3<M(E_A+E_B)^3$.
\item If $q_0$ is nondegenerate, then the vector $\xi$ with $\mathcal H_0\xi=-dV(q_0)$ exists, and it is unique modulo $\mathfrak g$, and
\begin{align}
c_2&:=R+\tfrac12\,dV(\xi)=0,\label{eq:T2}\\
c_3&:=R_3+dR(\xi)+\tfrac12D^2V(\xi,\xi)+\tfrac16D^3\Phi_0(\xi,\xi,\xi)=0\label{eq:T3}
\end{align}
at $q_0$, where $R_3$ is the coefficient of $\tau^3$ in $\Phi_\tau$. More generally, the critical value of $\Phi_\tau$ near $q_0$ has an expansion $\Phi_0(q_0)+\sum_{j\ge1}c_j\tau^j$, and all its coefficients $c_j$ vanish.
\item If $q_0$ is degenerate, there is a vector $v\in\ker\mathcal H_0$ outside of $\mathfrak g$ with $dV(q_0)(v)=0$.
\end{enumerate}
\end{theorem}

\begin{proof}
For $t\ne0$ the point $q(t)$ is a critical point of $\Phi_{\tau(t)}$, and $\Phi_{\tau(t)}(q(t))=\frac32E$. The function $\Phi_\tau(q)$ is analytic in $(\tau,q)$ near $(0,q_0)$. In the limit, $q_0$ is a critical point of $\Phi_0$. Differentiating the constant $\Phi_{\tau(t)}(q(t))$ with respect to $t$, we get
\begin{equation}\label{eq:dtau}
\tau'(t)\,\frac{\partial\Phi_\tau}{\partial\tau}\bigl(q(t)\bigr)=0,
\end{equation}
so $\partial\Phi_\tau/\partial\tau$ vanishes on the arc for $t\ne0$. Its limit is $V(q_0)$. This proves (a). The pairs between the clusters do not contribute to the limit of $U=E$, which gives (b) together with Proposition~\ref{prop:curve}(a).

(c) $V$ is invariant under the rotation and homogeneous under the common scaling, so $dV(q_0)$ vanishes on $\mathfrak g$ by \eqref{eq:T1}, and $\xi$ exists. Let $\Sigma$ be an affine subspace through $q_0$ that is transversal to $\mathfrak g$. The restriction of $\Phi_0$ to $\Sigma$ has a nondegenerate critical point at $q_0$, so for small $\tau$ the restriction of $\Phi_\tau$ to $\Sigma$ has exactly one critical point $q^*(\tau)$ near $q_0$. It depends analytically on $\tau$. The rotation and the common scaling, with the corresponding change of $\tau$, move the points $q(t)$ into $\Sigma$ without changing the value of $\Phi$. Then $q(t)$ becomes $q^*(\tau)$ for a small $\tau$, which is not constant in $t$, and the analytic function $c(\tau)=\Phi_\tau(q^*(\tau))$ has the value $\frac32E$ at infinitely many points near $0$. Hence $c$ is constant. With $q^*=q_0+\tau\xi+\tau^2\xi_2+\dots$ the coefficient of $\tau^2$ is $R+dV(\xi)+\frac12\mathcal H_0(\xi,\xi)=R+\frac12dV(\xi)$. In the coefficient of $\tau^3$ the terms with $\xi_2$ are $dV(\xi_2)+\mathcal H_0(\xi,\xi_2)=0$, and \eqref{eq:T3} remains.

(d) If $\ker\mathcal H_0/\mathfrak g$ has dimension at least two, the linear form $dV(q_0)$, which vanishes on $\mathfrak g$, has such a zero for trivial reasons. So let $\ker\mathcal H_0=\mathfrak g\oplus\C v$. As in (c) we move the arc into a space $\Sigma$ transversal to $\mathfrak g$, with a new parameter $\tau$. Then \eqref{eq:dtau} holds for the moved arc. In the directions of $\Sigma$ transversal to $v$ the function $\Phi_0$ is nondegenerate. We eliminate these directions by the implicit function theorem and obtain a function $g(\tau,s)$ of $\tau$ and the coordinate $s$ along $v$, with
\[
g=g(0,0)+b\,\tau s+c\,\tau^2+O\bigl((|\tau|+|s|)^3\bigr),\qquad b=dV(q_0)(v).
\]
On the arc $\partial g/\partial\tau=\partial g/\partial s=0$, by \eqref{eq:dtau} and since $q(t)$ is critical. If $b\ne0$, the first equation gives $s=O(|\tau|+s^2)$, hence $s=O(\tau)$, and the second gives $b\tau=O(\tau^2)$, so $\tau=0$ near the end, a contradiction.
\end{proof}

We call $c_j=0$ the \emph{relation of order} $j$, with $c_1=V(q_0)$. By \eqref{eq:force} below, $dV$ is the force that the clusters exert on each other at first order, and we call the displacement $\xi$ their \emph{response} to it. The vector $\xi$ is unique only modulo $\mathfrak g$. Its choice has no influence on $c_2$, and none on $c_3$ if $c_2=0$. For $c_4$ and $c_5$ there are formulas similar to \eqref{eq:T3}. The relation of order two has a form that holds for degenerate solutions as well. Let $H$ be the matrix of $\mathcal H_0$ on $\Sigma$ and $b$ the vector of the derivatives of $V$ along $\Sigma$. Then
\[
\det\begin{pmatrix}H&b\\ b^{\mathsf T}&2R\end{pmatrix}=0
\]
at every split end. If $H$ is invertible, the determinant is $2c_2\det H$. Otherwise the vector $v$ of part (d) gives a vector in the kernel of the matrix. The next relations at a degenerate solution are the following.

\begin{proposition}\label{prop:degenerate}
In the situation of Theorem~\textup{\ref{thm:orders}} let $\ker\mathcal H_0=\mathfrak g\oplus\C v$, and let $g(\tau,s)$ be the function in the proof of part \textup{(d)}. There is a vector $\xi$ with $\mathcal H_0\xi=-dV$, and the number $c_2=R+\frac12dV(\xi)$ does not depend on its choice. Put
\[
C(\tau,s)=R_3\tau^3+\tau^2dR(\delta)+\tfrac12\tau D^2V(\delta,\delta)+\tfrac16D^3\Phi_0(\delta,\delta,\delta),\qquad\delta=\tau\xi+sv,
\]
and let $b_2=\frac12D^2V(v,v)+\frac12D^3\Phi_0(v,v,\xi)$ be the coefficient of $s^2\tau$ in $C$, and $k$ the coefficient of $s^4$ in $g(0,s)$.
\begin{enumerate}[label=\textup{(\alph*)}]
\item If $c_2\ne0$, then $D^3\Phi_0(v,v,v)=0$ and $b_2^2=4c_2k$. The arc satisfies $\tau=-\frac{b_2}{2c_2}s^2+O(s^3)$, and the terms with $s^5$, $s^3\tau$ and $s\tau^2$ of $g$ add up to zero for $\tau=-\frac{b_2}{2c_2}s^2$.
\item If $c_2=0$, then the binary cubic form $C$ vanishes or has a multiple zero.
\item Let $c_2=0$, and suppose that the direction of the arc has the limit $(1:\nu)$, and that $(1:\nu)$ is a zero of $C$ of multiplicity two. Then the arc, moved into $\Sigma$, satisfies $s=\nu\tau+O(\tau^2)$, where $s$ is an analytic function of $\tau$ that is determined by $\partial g/\partial s=0$, and all coefficients of the power series $g(\tau,s(\tau))-g(0,0)$ vanish.
\end{enumerate}
\end{proposition}

\begin{proof}
By part (d) of the theorem $dV$ vanishes on the kernel of $\mathcal H_0$, so $\xi$ exists, and $c_2$ is well defined. The terms of degree two in $g$ are $\frac12\mathcal H_0(\delta,\delta)+\tau\,dV(\delta)+\tau^2R=c_2\tau^2$. The part $q_2$ of degree two in $q-q_0$ enters the terms of degree three only by $\mathcal H_0(\delta,q_2)+\tau\,dV(q_2)=0$. So
\[
g(\tau,s)=g(0,0)+c_2\tau^2+C(\tau,s)+O\bigl((|\tau|+|s|)^4\bigr).
\]
On the arc $\partial g/\partial\tau=\partial g/\partial s=0$. If $c_2\ne0$, the first equation gives $\tau=O(s^2)$, and the second one $D^3\Phi_0(v,v,v)\,s^2=O(s^3)$. Therefore the coefficient of $s^3$ vanishes, and with $\tau=\theta s^2$ we get
\[
g-g(0,0)=s^4F(\theta)+s^5G_1(\theta)+O(s^6),\qquad F(\theta)=c_2\theta^2+b_2\theta+k .
\]
The two equations give $F'(\theta)=O(s)$ and $4F(\theta)-2\theta F'(\theta)=O(s)$ on the arc. Hence $\theta$ tends to the zero $\theta_0$ of $F'$, $\theta=\theta_0+O(s)$ and $F(\theta_0)=0$. So $F(\theta)=c_2(\theta-\theta_0)^2=O(s^2)$, and since $g$ is constant on the arc, $G_1(\theta_0)=0$. This is (a). If $c_2=0$, we divide both equations by $(|\tau|+|s|)^2$ and see that both derivatives of $C$ vanish in the limit direction of the arc. This is (b). For (c) we put $s=\nu'\tau$. Then $g-g(0,0)=\tau^3G(\tau,\nu')$ with an analytic function $G$, $G(0,\nu')=C(1,\nu')$, and $\partial^2G/\partial\nu'^2\ne0$ at $(0,\nu)$. Hence $\partial G/\partial\nu'=0$ has exactly one solution $\nu'(\tau)$ near $\nu$, and it is analytic. Since $g$ is constant on the arc, the claim follows.
\end{proof}

 For disjoint clusters the relation \eqref{eq:T1} is also the leading equation of the torque of $B$, as in \cite[\S5.0]{AK12}. If there is a common body $s$, the torque of $B\setminus A$ also contains terms with $p_{ls}$ of larger size, which cancel by the equations of the body $s$, see \cite[\S8.6]{AK12}. The higher relations need only the leading solution $q_0$ and linear algebra with the matrix $\mathcal H_0$. For five bodies, expansions beyond the leading order at an end were used in \cite[\S5]{Tom26}, \cite[\S8.1]{CT26a} and \cite[\S\S6--9]{LL26a}. The last of these also starts from the critical points of $U+\frac12J$, and for two pairs with a common body it uses the critical value as a function of one parameter in the same way (\S6 there). Degenerate leading solutions for five bodies are treated in \cite[\S5.4]{Tom26} and \cite[\S7.7]{LL26a}.

\subsection{What the relations say}\label{ss:mean}
The first order force between the clusters is
\begin{equation}\label{eq:force}
\frac{\partial V}{\partial X_k}=-\frac{m_k}{2X_k}\sum_{l\in B\setminus A}m_lD_{kl}\qquad(k\in A\setminus B),
\end{equation}
and the same with $A$ and $B$ exchanged. It acts only on the far coordinates. In the diagrams $88$ and $94$ the far bodies of $B$ are $5$ and $6$, with $m_5X_5+m_6X_6=0$, and \eqref{eq:T1} says that $m_5\sum_km_kD_{5k}=-m_6\sum_km_kD_{6k}$. By \eqref{eq:force} the forces on $5$ and $6$ are proportional to their masses. The cluster $B$ answers to such a force by a common shift of its near coordinates, on which $V$ does not depend. Hence only the cluster $A=\{1,2,3,4\}$ contributes to $dV(\xi)$ in \eqref{eq:T2}. In diagram~$88$ we have $R=0$, and the second order relation concerns the response of $A$ alone. In diagram~$94$ it is an equation between this response and the products of near coordinates in \eqref{eq:R}. In diagram~$98$ both clusters respond.

A count of parameters shows what to expect. For given masses the leading equations $d\Phi_0=0$ have, in general, finitely many solutions modulo $(\C^*)^2$. The ratios of the six masses are five real parameters. Each of the relations \eqref{eq:T1}, \eqref{eq:T2}, \eqref{eq:T3} is a complex equation, that is, two real ones. So at a general point the third order should leave no solution. There are two reasons why this is not a proof. First, one has to show that for no masses the solutions satisfy these relations, although their number and position change with the masses. This is done by computation (Section~\ref{sec:computing}). Second, a solution with symmetry satisfies more relations than expected. One such case is that of four equal masses at the vertices of a square in diagram~$88$. It is described in Example~\ref{ex:square}. Two others are those of three equal masses in the diagrams $98$ and $94$. There the solution can be degenerate, and terms of the order $\frac52$ in $\tau$ and of the order six are needed (\S\ref{ss:ninetyeight} and \S\ref{ss:threeequal}).

\begin{example}\label{ex:square}
In diagram~$88$ let $m_1=\dots=m_4=1$ and $m_5=m_6=m$, and let the cluster $A$ be a square, $X_k=a\,i^k$ and $Y_k=a\,i^{-k}$ with $a^3=\frac1{\sqrt2}+\frac14$. We scale the pair such that $X_l=Y_l$ for $l=5,6$. For eight choices of the signs of the $D_{kl}$, up to a common sign, $V=0$ for every $m$. Then also $c_2=c_3=0$, so the relations of the first three orders hold. For four of these choices $c_4$ vanishes at $m\approx5.338$, so the relation of order four does not exclude the end for every $m$. But \eqref{eq:hoelder} reads
\[
(6+8m+m^2)^3<(4+2m)E^3,\qquad E=\frac{1+2\sqrt2}a+\frac{m^2}{(2m)^{1/3}},
\]
and it holds only for $m<0.0242$. For these $m$ we have $|c_4|>7.3\,m^{1/3}$, so \eqref{eq:hoelder} and the relation of order four together exclude the end. In the formal proof the square is excluded by exact estimates.
\end{example}

The inequality in part (b) of Theorem~\ref{thm:orders} complements the relations of higher order. If $q_0$ is a complex solution far away from real ones, then usually $E_A+E_B$ is not real, or $\sigma^3\ge M|E_A+E_B|^3$.
\section{Clusters without a common body: diagrams 98 and 88}\label{sec:disjoint}

We show that no end of a positive curve has diagram $98$ or $88$. By Lemma~\ref{lem:split} an end with diagram $98$ splits into two triangles, and an end with diagram $88$ into four bodies and a pair. The clusters $A$ and $B$ have no common body, so the function $\Phi_0=\Phi_A+\Phi_B$ is a sum of functions of different variables. For the limits $X_k$, $Y_k$, $P_{kl}$ the equation $d\Phi_A=0$ is the system of a \emph{complex central configuration} of the cluster $A$:
\begin{equation}\label{eq:core}
X_k=\sum_{l\in A\setminus k}m_lP_{kl}^3(X_k-X_l),\quad Y_k=\sum_{l\in A\setminus k}m_lP_{kl}^3(Y_k-Y_l),\quad P_{kl}^2(X_k-X_l)(Y_k-Y_l)=1,
\end{equation}
and in addition $X_k\ne0$ for all $k\in A$. The real central configurations are the solutions with $Y_k=\bar X_k$ and $P_{kl}>0$. If $\theta^3=1$, then $(X,\theta Y,\theta P)$ is a solution together with $(X,Y,P)$, and its energy $E_A$ is multiplied by $\theta$. When we speak of the shape of a solution, or say that it is real, we mean this up to rotations, scalings and such factors $\theta$.

\subsection{Two triangles}\label{ss:ninetyeight}

\begin{lemma}\label{lem:three}
Let $A$ have three bodies, and let $\mu$ be the sum of their masses. A solution of \eqref{eq:core} satisfies either $P_{kl}^3=1/\mu$ for the three pairs, or $Y=\kappa X$ with $\kappa\ne0$.
\end{lemma}

\begin{proof}
As in the proof of Lemma~\ref{lem:balanced} let $L$ be the symmetric matrix with $(Lv)_k=\sum_{l\ne k}m_km_l(P_{kl}^3-\frac1\mu)(v_k-v_l)$. Since $\sum m_kX_k=\sum m_kY_k=0$, the equations \eqref{eq:core} say that $LX=LY=0$, and $L(1,1,1)=0$. If $X$, $Y$ and $(1,1,1)$ are independent, then $L=0$. Otherwise $Y=\kappa X+c(1,1,1)$, and $c=0$ because of the centre of mass.
\end{proof}

We call the solutions with $P_{kl}^3=1/\mu$ of \emph{Lagrange type} and the others \emph{collinear}. The first ones are the equilateral triangle, with $P_{12}=P_{13}=P_{23}$, and further solutions in which the $P_{kl}$ differ by cube roots of unity. The collinear ones are the configurations of Euler and complex ones. See \cite[Lemma~6.9]{TomG} for a list of all shapes.

The bound \eqref{eq:hoelder} is strong for three bodies.

\begin{lemma}\label{lem:threeenergy}
For a solution of \eqref{eq:core} with three bodies one of the following holds: it is a configuration of Euler, collinear with all $P_{kl}>0$; or $\re E_A\le h(A)$.
\end{lemma}

For the solutions of Lagrange type this is clear, since $|P_{kl}|=M(A)^{-1/3}$ and so $|E_A|\le h(A)$ (see also \cite[Proposition~5.21]{CT26b}). The proof for the others is elementary. It is given in Appendix~\ref{sec:app}. By Lemma~\ref{lem:hsum} it is impossible that $\re E_A\le h(A)$ and $\re E_B\le h(B)$, because then $E\le h(A)+h(B)<h(A\cup B)$, a contradiction to \eqref{eq:hoelder}. So \emph{in diagram $98$ one of the two triangles is a configuration of Euler}.

The relation of order one reads
\begin{equation}\label{eq:nine}
\sum_{j\in A,\,l\in B}m_jm_lD_{jl}=0,\qquad D_{jl}=\pm\frac{i}{\sqrt{X_jX_l}} .
\end{equation}
The solutions of \eqref{eq:core} and the relation \eqref{eq:nine} depend on the masses of $A$ and of $B$ only up to a common factor in each triangle. If both triangles are collinear and real, the terms of \eqref{eq:nine} with $X_jX_l<0$ are real and those with $X_jX_l>0$ imaginary, and both partial sums vanish. This is impossible if all signs in one of the two sums are equal, or if one term is larger than the sum of the others, which settles many cases. In the remaining cases the next orders have to be used. For real configurations on a line the second order has a simple form.

\begin{lemma}\label{lem:conley}
Let $X\in\R^n$, and let $(X,X,P)$ with $P_{kl}=1/|X_k-X_l|$ be a solution of \eqref{eq:core} for a cluster of $n$ bodies. Let $N$ be the diagonal matrix of the masses and $L$ the symmetric matrix with $(Lv)_k=\sum_{l\ne k}m_km_lP_{kl}^3(v_k-v_l)$.
\begin{enumerate}[label=\textup{(\alph*)}]
\item $N^{-1}L$ has the eigenvalue $0$ with the eigenvector $e_0=(1,\dots,1)$ and the eigenvalue $1$ with the eigenvector $e_1=X$. The other eigenvalues $\lambda_2,\dots,\lambda_{n-1}$ are real and larger than $1$.
\item The solution is nondegenerate. Let $e_j$, $2\le j\le n-1$, be eigenvectors for $\lambda_j$ with $\langle e_i,Ne_j\rangle=\delta_{ij}$, and let $b\in\C^n$ be a force on the far coordinates with $\sum_kb_kX_k=0$. With the Hessian $\mathcal H$ of $\Phi_A$ and $\beta_j=\langle b,e_j\rangle$
\[
\bigl\langle b,\mathcal H^{-1}b\bigr\rangle=\sum_{j=2}^{n-1}\frac{3\lambda_j}{(1+2\lambda_j)(\lambda_j-1)}\,\beta_j^2 .
\]
\end{enumerate}
\end{lemma}

\begin{proof}
(a) The first two statements are clear from the definition and from \eqref{eq:core}. The last statement is due to Conley, see \cite{Pac87}, \cite[\S2.9]{Moe15} and \cite[p.~2]{AS25}. Conley's proof uses that the flow of $\dot v=-N^{-1}Lv$ maps the cone $v_1\le\dots\le v_n$ into itself. We use the theorem of Perron and Frobenius for the same cone. Let $X_1<\dots<X_n$. We describe a vector $v$ modulo constants by the differences $u_k=v_{k+1}-v_k$. For $i\ne k$ the coefficient of $u_i$ in $(N^{-1}Lv)_{k+1}-(N^{-1}Lv)_k$ is a sum of terms $m_l(P_{kl}^3-P_{k+1,l}^3)$ with $l>i>k$, or $m_l(P_{k+1,l}^3-P_{kl}^3)$ with $l\le i<k$. These terms are negative, because the closer pair has the larger $P$. Hence all entries outside the diagonal are negative in the coordinates $u$. The vector with the entries $X_{k+1}-X_k>0$ is an eigenvector for the eigenvalue $1$. By the theorem of Perron and Frobenius this eigenvalue is simple and smaller than all others. The eigenvalues are real, because $N$ and $L$ are symmetric and $N$ is positive.

(b) As in the proof of Proposition~\ref{prop:second},
\[
\mathcal H=\begin{pmatrix}\frac34L&\frac14L+\frac12N\\[2pt]\frac14L+\frac12N&\frac34L\end{pmatrix}.
\]
On the space of the pairs $(xe_j,ye_j)$ this is the form with the matrix $\frac14\bigl(\begin{smallmatrix}3\lambda_j&\lambda_j+2\\\lambda_j+2&3\lambda_j\end{smallmatrix}\bigr)$, whose determinant is $\frac14(1+2\lambda_j)(\lambda_j-1)$. It is zero only for $j=1$, and there the kernel is spanned by $(X,-X)$, the tangent vector of the orbit. The first entry of the inverse matrix is $3\lambda_j/\bigl((1+2\lambda_j)(\lambda_j-1)\bigr)$ for $j\ne1$, and for $j=0$ it vanishes. The component $\beta_1$ of $b$ is zero by assumption.
\end{proof}

So if the $\beta_j$ are real up to a common factor, then $\langle b,\mathcal H^{-1}b\rangle=0$ only if all $\beta_j$ vanish, that is, if $b$ is proportional to the masses.

For three bodies we have to know which solutions are degenerate.

\begin{lemma}\label{lem:degkinds}
Let $A$ have three bodies. If a solution of \eqref{eq:core} is degenerate, then $Y$ is a multiple of $X$, and either $X_1,X_2,X_3$ are the vertices of an equilateral triangle, or $\sum_{k<l}(m_k+m_l)P_{kl}^3=\frac12$. If $Y=X$ is real, the solution is nondegenerate, whatever the signs of the $P_{kl}$.
\end{lemma}

\begin{proof}
Let $\mu=M(A)$. If $Y$ is not a multiple of $X$, then $P_{kl}^3=1/\mu$ by Lemma~\ref{lem:three}. The products $R_{kl}=(X_k-X_l)(Y_k-Y_l)$ and the centres of mass are then coordinates transversal to the orbit, and
\[
\Phi_A=\sum_{k<l}m_km_l\Bigl(R_{kl}^{-1/2}+\frac1{2\mu}R_{kl}\Bigr)+\frac1{2\mu}\Bigl(\sum_km_kX_k\Bigr)\Bigl(\sum_km_kY_k\Bigr) .
\]
The second derivatives of $R^{-1/2}+R/(2\mu)$ are not zero, so the solution is nondegenerate.

Let $Y=\kappa X$, and define $L$ and $N$ for this solution as in Lemma~\ref{lem:conley}. As in the proof of that lemma we see that the kernel of the Hessian consists of the vectors $(a,\kappa b)$ with $(L+\frac12N)(a+b)=0$ and $(L-N)(a-b)=0$. The matrix $N^{-1}L$ has the eigenvalues $0$ and $1$, with the eigenvectors $(1,1,1)$ and $X$. Therefore the solution is degenerate only if the kernel of $L-N$ has dimension two, or if the third eigenvalue $\lambda_2$ is $-\frac12$. In the first case $P_{kl}^3=1/\mu$ for the three pairs, all $|X_k-X_l|$ are equal, and $X_1,X_2,X_3$ are the vertices of an equilateral triangle. In the second case the trace of $N^{-1}L$ gives $\sum_{k<l}(m_k+m_l)P_{kl}^3=\frac12$.

Let $Y=X$ be real. We use the notation of Appendix~\ref{sec:app}, with $\mu=1$, and put $x_i=\varepsilon_iu_i$ and $P_i=1/u_i$, so that $x_1+x_2+x_3=0$ and $g_iP_i^3=g_i+K/x_i$ by \eqref{eq:app1}. Here $K\ne0$, since three numbers $\pm1$ do not add up to zero. The product of the two eigenvalues $1$ and $\lambda_2$ is
\[
\lambda_2=\frac1{m_1m_2m_3}\sum_{i<j}g_iP_i^3\,g_jP_j^3=1+\frac K{m_1m_2m_3}\sum_i\frac{h-g_i}{x_i},
\]
because $\sum_{i<j}g_ig_j=m_1m_2m_3$ and $\sum_{i<j}1/(x_ix_j)=0$. After a change of the sign of $X$ and a renaming $x_1,x_2>0>x_3$. Since $x_1,x_2<|x_3|$, the last sum is larger than $2g_3/|x_3|$. So $\lambda_2>1$ if $K>0$. If $K<0$, then $P_1^3,P_2^3<1<P_3^3$. Hence $|x_1|,|x_2|<|x_3|<1$, so $P_1,P_2<-1$, and
\[
1+\lambda_2=(m_2+m_3)P_1^3+(m_1+m_3)P_2^3+(m_1+m_2)P_3^3<-\frac{2m_3}{|x_3|^3}<0 .
\]
In both cases $\lambda_2$ is different from $1$ and from $-\frac12$.
\end{proof}

\begin{proposition}\cert\label{prop:ninetyeight}
No end of a positive curve has diagram $98$.
\end{proposition}

One triangle is a configuration of Euler, as we have seen. For the other one we distinguish the following cases.
\begin{enumerate}[label=\textup{(\alph*)}]
\item It is collinear and real.
\item It is equilateral, and its three masses are not all equal.
\item It is equilateral with three equal masses.
\item It does not have a real shape.
\end{enumerate}
In (a), (b) and (d) the proof contains a cover of a space of shapes or of masses. Case (c) is excluded by hand.

\begin{proof}[Proof in case \textup{(c)}]
Let $A=\{1,2,3\}$ be the equilateral triangle, with masses $m$, and let $\eta=e^{2\pi i/3}$. After rotations and scalings $X_j=r\eta^j$ and $Y_j=r'\eta^{-j}$ for $j\in A$, and $X_l=Y_l\in\R$ for $l\in B$. Since $E$ and $E_B$ are real, so is $E_A$, and $rr'>0$. Both triangles are nondegenerate by Lemma~\ref{lem:degkinds}. With square roots $d_l$ of $-1/X_l$ we have
\[
D_{jl}=\varepsilon_{jl}\,r^{-1/2}\eta^jd_l,\qquad\varepsilon_{jl}\in\{1,-1\}.
\]
Put $s_l=\sum_{j\in A}\varepsilon_{jl}\eta^j$. If the three signs are equal, then $s_l=0$, and otherwise $|s_l|=2$.

\emph{Order two.} By \eqref{eq:nine} the force $f$ on the far coordinates of $A$ satisfies $\sum_jf_jX_j=0$. Hence $f_j=\alpha+\beta\eta^j$ with constants $\alpha$, $\beta$. The part $\alpha$ is answered by a common shift of the near coordinates and contributes nothing. The substitution $X_j\to\eta^{-1}X_{j+1}$, $Y_j\to\eta Y_{j+1}$ fixes the configuration and the function $\Phi_A$, and it changes the force $(\eta^j)_j$ into $\eta^2(\eta^j)_j$. The contribution of the other part is a constant times $\beta^2$, and by the invariance this constant is equal to $\eta^4$ times itself. Hence it vanishes, and $A$ does not contribute to $c_2$. The force on $l\in B$ is a constant times $b_l=m_ld_ls_l/X_l$. By Lemma~\ref{lem:conley}, $c_2$ is a constant different from zero times $\beta_2^2$, and $c_2=0$ only if $d_ls_l/X_l$ is the same number for the three bodies of $B$. If this number is not zero, then $|s_l|=2$ and $|X_l|^{3/2}$ is the same for three different points of the line, which is impossible. Therefore $s_l=0$ for all $l\in B$, and we may choose the roots $d_l$ such that all $\varepsilon_{jl}$ are $1$.

\emph{Order three.} Now there is no force on $B$, and by \eqref{eq:force} the force on $A$ does not depend on $j$. So $\xi$ is a common shift of the near coordinates of $A$. The function $V$ does not depend on them, and $\Phi_0$ is an affine function along such a shift. Hence $c_3$ is the coefficient of $\tau^3$ in $\Phi_\tau$, and from the expansion of $p_{jl}$ we get
\[
c_3=\frac12\sum_{j\in A,\,l\in B}m\,m_lD_{jl}\Bigl(\frac{Y_l}{X_j}+\frac{Y_j}{X_l}\Bigr)=\frac{3m}{2r^{3/2}}\sum_{l\in B}m_ld_l\Bigl(X_l+\frac{rr'}{X_l}\Bigr).
\]
The number $d_l$ is real for $X_l<0$ and imaginary for $X_l>0$, and on one side of the centre of mass there is only one body of $B$. Its term is the only one in the real or in the imaginary part of the sum, and it is not zero. Hence $c_3\ne0$, in contradiction to Theorem~\ref{thm:orders}.
\end{proof}

In the other cases no single relation decides. In (a) the shapes of the two triangles run over a set of dimension two, and in (b) the masses of the equilateral triangle do. At each point one of the relations of order one, two and three fails, or \eqref{eq:hoelder} is violated; the latter is needed when one of the triangles is much lighter than the other. In case (d) the relations of order one and two and \eqref{eq:hoelder} suffice if the three numbers $P_{kl}^3$ are equal. For a complex triangle with $Y=\kappa X$ the relation of order three is used as well.\cert

In case (d) the triangle $A$ could be degenerate, in the two ways of Lemma~\ref{lem:degkinds}. The relations of Theorem~\ref{thm:orders} and Proposition~\ref{prop:degenerate} exclude this without a cover.

\begin{proposition}\label{prop:degtriangle}
Let $A$ and $B$ be the triangles at an end with diagram $98$, let $B$ be a configuration of Euler, and let $Y=\kappa X$ on $A$. Then the solution on $A$ is nondegenerate.
\end{proposition}

\begin{proof}
By Lemma~\ref{lem:degkinds} and its proof a degenerate solution has $P_{kl}^3=1/M(A)$ for the three pairs, or $\sum_{k<l}(m_k+m_l)P_{kl}^3=\frac12$. The second case is excluded in Appendix~\ref{sec:appsecond}. Suppose that the first one holds. Then $X_1,X_2,X_3$ are the vertices of an equilateral triangle, and by the proof of Lemma~\ref{lem:degkinds} the kernel of the Hessian of $\Phi_A$ consists of the vectors $(u,-\kappa u)$ with $\sum_{j\in A}m_ju_j=0$. This is one dimension more than the tangent vector. By Theorem~\ref{thm:orders}(d) $dV$ therefore vanishes on the whole kernel. We write $D_{jl}=\varepsilon_{jl}x_jd_l$ with $x_j^2=1/X_j$, $d_l^2=-1/X_l$, $\varepsilon_{jl}=\pm1$, and put $W_j=\sum_{l\in B}\varepsilon_{jl}m_ld_l$. Let $l_0$ be the body of $B$ that is alone on its side of the centre of mass, and $a,b$ the two others.

\emph{The masses of $A$ are equal.} By \eqref{eq:force} $dV(u,-\kappa u)=-\frac12\sum_jm_ju_jx_jW_j/X_j$. Hence $x_jW_j/X_j$ does not depend on $j$, and neither does $W_j^2/X_j^3$. Up to a common real factor $W_j^2$ is one of the four numbers $(\alpha\pm i\beta)^2$, $(\alpha\pm i\beta')^2$, where $\alpha=|m_{l_0}d_{l_0}|>0$ and $\beta$, $\beta'$ are the sum and the difference of $|m_ad_a|$ and $|m_bd_b|$. If two of the $W_j^2$ are equal, say for $j=1,2$, then $X_1^3=X_2^3$. So the centre of mass has the same distance from the vertices $1$ and $2$ and sees them at the angle $\frac{2\pi}3$. It lies inside the triangle, so it is its centre, and the masses are equal. If the three numbers are different, two of them are conjugate, say $W_2^2=\overline{W_1^2}$. Then $|X_1|=|X_2|$, and after a rotation $X_2=\bar X_1$ and $X_3>0$. From $X_1^3/X_3^3=W_1^2/W_3^2$ and the same with $X_2$ we see that $W_3^2$ is real. Hence $\beta'=0$, $W_3^2=\alpha^2$, and $X_1^3/X_3^3=(1+it)^2$ with a real $t\ne0$. If the sides of the triangle have length $1$ and $y=1/X_3$, then $X_1/X_3=1+y\,e^{5\pi i/6}$. The relation $(\im)^2=4(1-\re)$, which holds for $(1+it)^2$, becomes
\[
y^2(y-\sqrt3)^2\bigl(y-\tfrac{\sqrt3}2\bigr)^2=6\,y(\sqrt3-y).
\]
For $y=\sqrt3$ we have $t=0$, for $y>\sqrt3$ the signs are different, and for $0<y<\sqrt3$ we get $y(\sqrt3-y)(y-\frac{\sqrt3}2)^2=6$, while the left side is at most $\frac9{64}$. So this case does not occur.

\emph{Equal masses.} Let $m$ be the mass, $X_j=\eta^j$ and $x_j=\eta^j$. The kernel is spanned by the tangent vector and $v=(\eta^{2j};-\kappa\eta^{2j})$. With $s_l=\sum_j\varepsilon_{jl}\eta^j$ we have $V=m\sum_lm_ld_ls_l=0$, and the complex conjugate of $dV(v)=0$ is $\sum_lm_l\bar d_ls_l=0$. Since $d_{l_0}$ is real and $d_a,d_b$ are imaginary, or the other way round, $s_{l_0}=0$ and $m_ad_as_a+m_bd_bs_b=0$.

If all $s_l$ are zero, we may take $\varepsilon_{jl}=1$. As in case (c) above $\xi$ is a common shift, so $c_2=0$, and the cubic form of Proposition~\ref{prop:degenerate} is
\[
C(\tau,s)=\tau\Bigl(\frac{9m}8\sum_{l\in B}m_ld_l\,s^2+\frac{3m}2\sum_{l\in B}m_ld_lY_l\,\tau^2\Bigr).
\]
Neither of the two sums is zero, because $l_0$ gives the only real or the only imaginary term. Therefore $C$ has no multiple zero, and there is no end.

Otherwise $s_a=2e_a\eta^i$ and $s_b=2e_b\eta^i$ with the same $i$ and with signs $e_a,e_b$ such that $m_ad_ae_a+m_bd_be_b=0$, and all $W_j$ are equal to $W=\pm m_{l_0}d_{l_0}\ne0$. So the force on $A$ is the same for the three bodies, and $\xi$ is a common shift on $A$. On $B$ the force is not proportional to the masses, because it is zero on $l_0$ alone, and $c_2\ne0$ by Lemma~\ref{lem:conley}. We compute the terms in Proposition~\ref{prop:degenerate}(a).
\begin{itemize}
\item $b_2=\frac12D^2V(v,v)=\frac38m\sum_jW_j=\frac98mW\ne0$. Hence $\tau$ is asymptotic to $\theta_0s^2$ with $\theta_0=-b_2/(2c_2)\ne0$.
\item The substitution $X_j\to\eta^{-1}X_{j+1}$, $Y_j\to\eta^{-1}Y_{j+1}$ fixes the solution and multiplies $\Phi_A$ and $v$ by $\eta$. Therefore $g(0,s)-g(0,0)$ contains only the powers $s^n$ with $n\equiv1$ modulo $3$, and no term with $s^5$.
\item By the same symmetry $X_j=\eta^j\chi(\eta^js)$ on the arc of critical points for $\tau=0$, with a power series $\chi$. The coefficient of $s^3\tau$ in $g$ is the coefficient of $s^3$ in $V=m\sum_lm_ld_l\sum_j\varepsilon_{jl}\eta^j\chi(\eta^js)^{-1/2}$. It is a constant times $\sum_lm_ld_ls_l=0$.
\item The coefficient of $s\tau^2$ is $D^2V(\xi,v)=\frac m4\sum_lm_ld_l\bar s_l\xi_l/X_l$, where $\xi_l$ are the components of $\xi$ along the $X_l$, $l\in B$. Since $\bar s_l=\eta^is_l$ and $2c_2=dV(\xi)=-\frac m2\sum_lm_ld_ls_l\xi_l/X_l$, it is $-\eta^ic_2$.
\end{itemize}
So the three terms add up to $-\eta^ic_2\theta_0^2s^5\ne0$ for $\tau=\theta_0s^2$, in contradiction to Proposition~\ref{prop:degenerate}(a).
\end{proof}

Here the terms with $s^5$ are needed. A computation shows that in the last case the relation $b_2^2=4c_2k$ of Proposition~\ref{prop:degenerate}(a) holds on a curve of masses, and that on a part of this curve \eqref{eq:hoelder} holds as well.

\subsection{Four bodies and a pair}\label{ss:eightyeight}
In diagram~$88$ the cluster $B=\{5,6\}$ has a simple solution. From \eqref{eq:core} we get $m_5X_5+m_6X_6=0$ and $P_{56}^3=1/(m_5+m_6)$, so
\begin{equation}\label{eq:pair}
E_B=\theta\,\frac{m_5m_6}{(m_5+m_6)^{1/3}},\qquad\theta^3=1 .
\end{equation}
In the notation of Lemma~\ref{lem:hsum} this is $E_B=\theta\,h(B)$. Since $E=E_A+E_B$ is real, there are two possibilities. If $\theta=1$, then $E_A$ is real, and $E>h(A\cup B)>h(A)+h(B)$ gives $E_A>h(A)$. If $\theta\ne1$, then $E_A$ is not real and determines the energy of the pair, $h(B)=\frac2{\sqrt3}|\im E_A|$, and
\begin{equation}\label{eq:eff}
E=\re E_A-\tfrac1{\sqrt3}\,|\im E_A|>h(A)+h(B)>h(A) .
\end{equation}
So in both cases the energy of the four bodies alone satisfies the bound for four bodies, with $E$ in the place of $E_A$ in the second case. In the second case we can say more. From $m_5m_6\le\frac14b^2$ with $b=m_5+m_6$ we get $h(B)\le\frac14b^{5/3}$, hence $b\ge b_0$ with $b_0^{5/3}=\frac8{\sqrt3}|\im E_A|$. Since $(\sigma(A)+M(A)b)^3/(M(A)+b)$ increases with $b$, \eqref{eq:hoelder} implies
\begin{equation}\label{eq:sharper}
(\sigma(A)+M(A)b_0)^3<(M(A)+b_0)\,E^3,
\end{equation}
an inequality that contains only quantities of the cluster $A$.

From $m_5X_5+m_6X_6=0$ and $D_{jk}^2=-1/(X_jX_k)$ it follows that $m_6D_{6k}=\pm i\rho\,m_5D_{5k}$ with
\[
\rho=(m_6/m_5)^{3/2}.
\]
So \eqref{eq:T1} becomes
\begin{equation}\label{eq:T188}
\sum_{k=1}^4\frac{\varepsilon_km_k}{\sqrt{X_k}}\,(1+is_k\rho)=0,\qquad\varepsilon_k,s_k\in\{1,-1\}.
\end{equation}
This is the reduction of \cite[\S8.2]{AK12}. All factors $1+is_k\rho$ have the same modulus. Hence \eqref{eq:T188} implies the four inequalities
\begin{equation}\label{eq:polygon}
\frac{m_k}{\sqrt{|X_k|}}\le\sum_{l\ne k}\frac{m_l}{\sqrt{|X_l|}}\qquad(k=1,\dots,4),
\end{equation}
which do not contain $m_5$ and $m_6$ \cite[Lemma~6.17]{TomG}. The relation of order two involves the masses $m_5$, $m_6$ only through $\rho$ and the signs, so up to the order two everything depends on the three ratios of $m_1,\dots,m_4$ and on $\rho$. The size of $m_5+m_6$ enters in the third order and in the bound \eqref{eq:hoelder}.

The cluster $A=\{1,2,3,4\}$ is a complex central configuration of four bodies. The real ones are described by the relations of Dziobek (\cite{Dzi00}, see \cite[\S2.2]{HM06} and \cite[\S3]{Moe01}), and these have a complex form, which is used for the masses $(1,1,1,\mu)$ in \cite[\S7]{Jo26}; see also \cite[\S5.21]{CT26b}.

\begin{lemma}\label{lem:dziobek}
Let $M_4=m_1+\dots+m_4$, and let $(X,Y,P)$ be a solution of \eqref{eq:core} for $A=\{1,2,3,4\}$ for which $X$, $Y$ and $(1,1,1,1)$ are linearly independent. Then there are complex numbers $d_1,\dots,d_4$, unique up to a common sign, with
\begin{equation}\label{eq:dziobek}
M_4P_{kl}^3=1+d_kd_l\qquad(k\ne l),
\end{equation}
and
\[
\sum_km_kd_k=0,\qquad\sum_km_kd_kX_k=\sum_km_kd_kY_k=0 .
\]
With $R_{kl}=P_{kl}^{-2}=(X_k-X_l)(Y_k-Y_l)$ and $R_{kk}=0$, the sum $\sum_lm_ld_lR_{kl}$ does not depend on $k$.
\end{lemma}

\begin{proof}
Let $L$ be the symmetric $4\times4$ matrix with $(Lv)_k=\sum_{l\ne k}m_km_l\bigl(P_{kl}^3-\frac1{M_4}\bigr)(v_k-v_l)$. As before it annihilates $X$, $Y$ and $(1,1,1,1)$, so $L$ has rank at most one. It is a complex symmetric matrix, hence $M_4L=-vv^{\mathsf T}$ for a vector $v$ with $\sum v_k=\sum v_kX_k=\sum v_kY_k=0$. Its entries with $k\ne l$ give $m_km_l(M_4P_{kl}^3-1)=v_kv_l$, and $d_k=v_k/m_k$ has the stated properties. Finally
\[
\sum_lm_ld_l(X_k-X_l)(Y_k-Y_l)=\sum_lm_ld_lX_lY_l . \qedhere
\]
\end{proof}

By \eqref{eq:dziobek} the ten numbers $d_1,\dots,d_4$ and $R_{12},\dots,R_{34}$ satisfy ten equations at given masses, the six equations $R_{kl}^3(1+d_kd_l)^2=M_4^2$, the relation $\sum m_kd_k=0$, and three equations from the last statement of the lemma. At generic masses the system \eqref{eq:core} for four bodies has $20{,}316$ solutions up to rotation \cite[Lemma~6.19 and the proof of Theorem~6.20]{TomG}, most of them far from real. We divide them according to their reality.

\begin{enumerate}[label=(\Roman*)]
\item \emph{Planar shapes with real distances.} $Y=c\bar X$ with $c>0$. Then the numbers $R_{kl}$ are positive and the $P_{kl}$ are real. If all $P_{kl}$ are positive, $X$ is a central configuration of four bodies in the plane. Otherwise it is one for a potential in which some pairs repel each other. If $1$ and $2$ are the bodies with the largest distance, there are $27$ patterns of signs with at least one negative $P_{kl}$, up to the exchange of $1$ with $2$ and of $3$ with $4$.
\item \emph{Two real null axes.} After a rotation and a scaling $X$ and $Y$ are both real, but not proportional. Such an $(X,Y)$ is a central configuration in the plane with the indefinite metric $dX\,dY$.
\item \emph{Kites.} After a renaming $m_1=m_2$, and after a rotation $X_2=\bar X_1$ and $X_3,X_4>0$.
\item \emph{All other solutions.} They include the solutions $Y=\kappa X$ that are not real, which are not covered by Lemma~\ref{lem:dziobek} and satisfy rational equations in $X$ alone, and the kites for which $X_3$ and $X_4$ have different signs.
\end{enumerate}

\begin{proposition}\cert\label{prop:eightyeight}
No end of a positive curve has diagram $88$.
\end{proposition}

We describe how the four cases are excluded. The computations are collected in Table~\ref{tab:cases}. Degenerate solutions of \eqref{eq:core} are included. In the cases (I) to (III) the determinant in \S\ref{ss:reduced} is not zero at them, or the bound for the energy fails. In case (IV) the bound for the energy or the relation of order one excludes them.\cert

\emph{Case} (I). We normalize the shape by $X=(0,1,x_3+iy_3,x_4+iy_4)+\text{const}$ such that all distances are at most $1$. If the four bodies do not lie on a line, the masses are determined by the shape, and one relation between the four real numbers $x_3,y_3,x_4,y_4$ remains, so there is a family with three parameters. (Collinear shapes with $P_{kl}>0$ are excluded without a cover: by Lemma~\ref{lem:conley} the relation of order two says that $\beta_2^2$ and $\beta_3^2$ with positive weights add up to zero, and a distinction by the numbers of bodies on the two sides of the centre of mass shows that this contradicts \eqref{eq:T188}.\cert) The relation \eqref{eq:T188} selects a surface in it and determines $\rho$. The relation of order two excludes nearly all of this surface, and the third order and \eqref{eq:hoelder} exclude the rest, with one exception, the square with four equal masses. There the relations of order one, two and three can be satisfied, for $m_5=m_6$, and the fourth order and \eqref{eq:hoelder} have to be used together. For the sign patterns with a negative $P_{kl}$ the inequality $E_A>0$, the bound \eqref{eq:hoelder} and the signs of the areas of the triangles, which occur in \eqref{eq:dziobek}, exclude most patterns by algebra alone. A few patterns need the same treatment as the positive one. For one of them there is a configuration on a line at which the first four orders vanish together. Its approximate values are
\[
X\approx(0,\,1,\,0.0403,\,0.4101)+\text{const},\qquad m_1:m_2:m_3:m_4\approx0.0002:0.5000:0.0001:0.4997,
\]
with $P_{13},P_{23}<0$ and $m_5=m_6\approx0.092\,M(A)$. There \eqref{eq:hoelder} is violated. The formal proof does not use this; it uses the relation of order five.\cert

\emph{Case} (II). In the real case the numbers $v_k$ of Lemma~\ref{lem:dziobek} are proportional to the signed areas of the four triangles, up to a common factor that is real or imaginary, and \eqref{eq:dziobek} compares their signs with the order of the distances. This argument and \eqref{eq:polygon} leave one pattern of signs of the $P_{kl}$ and one order of the bodies. There a short computation shows that the relations of order one, two and four and \eqref{eq:hoelder} have no common solution. The relation of order three is not needed.

\emph{Case} (III). The composition of complex conjugation with the exchange of the bodies $1$ and $2$ maps the solutions of \eqref{eq:core} with $m_1=m_2$ to solutions. If $X$ is a kite, the first statement to prove is that $Y$ is a kite as well, that is, $cY_2=\overline{cY_1}$ with $cY_3$, $cY_4$ real for some $c\ne0$. All other solutions with this $X$ violate \eqref{eq:sharper} or $E>h(A)$, with $E$ as in \eqref{eq:eff}.\cert{} If $X$ and $Y$ are kites, the seven complex unknowns of \eqref{eq:core} are replaced by seven real ones, over the two ratios $m_3/m_1$, $m_4/m_1$. The relation \eqref{eq:T188} then becomes one real equation, whose solutions form curves, and at each point of these curves a sign that follows from the second and third order, or from the bound \eqref{eq:hoelder}, is wrong. At one point of one curve the fourth order is needed. It is approximately the kite with $m_3/m_1=0.98458$ and $m_4/m_1=0.57356$, with $m_5=m_6=8.66\cdot10^{-5}\,m_1$. There the relations of the first three orders and \eqref{eq:hoelder} hold, and $c_4\ne0$.\cert

\emph{Case} (IV). Here we do not use any symmetry. Over small boxes in the space of the three ratios of $m_1,\dots,m_4$ the solutions form \emph{sheets}, the graphs of continuous functions, and all of them are found by following them from two points of this space (\S\ref{ss:complete}). For most sheets the number $E_A$ violates \eqref{eq:eff} or \eqref{eq:sharper} for each of the three cube roots of unity by which $P$ can be multiplied. For the others \eqref{eq:T188} has no solution $\rho>0$, or the second or third order is not zero.\cert

In all these arguments only the leading solution of the cluster $A$ and the masses occur. In particular we never use that the near coordinates $Y_k$ are different from zero.
\section{Clusters with a common body: diagrams 94, 29 and 66}\label{sec:shared}

In these diagrams the four bodies of $Q=\{1,2,3,4\}$ are joined by $w$-strokes, the triangle $\{4,5,6\}$ by $z$-strokes, and body~$4$ belongs to both clusters. In diagram~$94$ both clusters have finite size. In diagram~$29$ the triangle is smaller than $Q$: its bodies come together, $p_{45},p_{46},p_{56}\to\infty$. In diagram~$66$ it is the other way round. The first two diagrams have the same leading equations for $Q$ and the same relation of order one. We study these equations first. They have finitely many solutions over a point of the mass space, and the bound on their number is the basis of the computations.

\subsection{The equations of the cluster of four bodies}\label{ss:block}
Consider masses $m_1,\dots,m_4$ and the system
\begin{equation}\label{eq:KC}
\begin{gathered}
X_4=0,\qquad X_k=\sum_{l\in Q\setminus k}m_lP_{kl}^3(X_k-X_l),\qquad Y_k=\sum_{l\in Q\setminus k}m_lP_{kl}^3(Y_k-Y_l)\qquad(k=1,2,3),\\
\sum_{k\le3}m_kP_{k4}^3X_k=0,\qquad P_{kl}^2(X_k-X_l)(Y_k-Y_l)=1\qquad(k<l\in Q).
\end{gathered}
\end{equation}
It describes a complex central configuration of four bodies in which body $4$ lies at the centre of mass in the far coordinate, while in the near coordinate no equation for body $4$ is required. Its equations imply $\sum_{k\le3}m_kX_k=0$. In diagram~$94$ it consists of the equations of $d\Phi_A=0$ in Section~\ref{sec:clusters}, see also \cite[Lemma~6.16(b)]{TomG}. Its solutions are the critical points, under the condition $X_4=0$, of
\[
\Phi_Q=\sum_{k<l\in Q}\frac{m_km_l}{\sqrt{(X_k-X_l)(Y_k-Y_l)}}+\frac12\sum_{k\le3}m_kX_kY_k .
\]
We write $\mathcal H_Q$ for the Hessian of $\Phi_Q$ at a solution in the seven coordinates $X_1,X_2,X_3,Y_1,\dots,Y_4$. A vector is called \emph{proper} if it is not tangent to the orbit of the solution under $(X,Y)\mapsto(cX,c^{-1}Y)$, and the solution is \emph{degenerate} if $\mathcal H_Q$ has a proper kernel vector.

In diagram~$94$ the relation of order one is $V=\sum_{k\le3}m_k(m_5D_{5k}+m_6D_{6k})=0$. The cluster $B=\{4,5,6\}$ has $X_4'=0$ and $m_5X_5+m_6X_6=0$, so as in \eqref{eq:T188}, with $\rho=(m_6/m_5)^{3/2}$,
\begin{equation}\label{eq:T1shared}
\sum_{k=1}^3\frac{\varepsilon_km_k}{\sqrt{X_k}}\,(1+is_k\rho)=0,\qquad\varepsilon_k,s_k\in\{1,-1\}.
\end{equation}
We choose $q_k$ with $q_k^2X_k=1$ such that the signs $\varepsilon_k$ disappear, and put $\gamma_k=1+is_k\rho$ and $u_k=q_k/q_1$. Then \eqref{eq:T1shared} and $\sum_{k\le3}m_kX_k=0$ become
\begin{equation}\label{eq:pairs}
m_1\gamma_1+m_2\gamma_2u_2+m_3\gamma_3u_3=0,\qquad m_1+\frac{m_2}{u_2^2}+\frac{m_3}{u_3^2}=0 .
\end{equation}
If $s_1=s_2=s_3$, the factors $\gamma_k$ cancel, and we speak of \emph{equal signs}. Otherwise one sign differs from the other two, and after a renaming of $1,2,3$ it is $s_3$. Then \eqref{eq:pairs} depends on $\rho$ only through the number $\gamma_3/\gamma_1$ of modulus one. The exchange of the bodies $5$ and $6$ replaces $\rho$ by $1/\rho$ and changes the signs $s_k$. Complex conjugation changes them too.

\begin{lemma}\label{lem:four}
For given masses, $\rho$ and signs, \eqref{eq:pairs} has at most four solutions $(u_2,u_3)$.
\end{lemma}

\begin{proof}
The second equation is $(m_1u_2^2+m_2)u_3^2+m_3u_2^2=0$. We insert $u_3$ from the first equation and obtain
\[
(m_1u_2^2+m_2)(m_1\gamma_1+m_2\gamma_2u_2)^2+m_3^3\gamma_3^2u_2^2=0,
\]
a polynomial of degree four in $u_2$ with leading coefficient $m_1m_2^2\gamma_2^2\ne0$.
\end{proof}

A solution of \eqref{eq:pairs} gives the ratios $x_k=X_k/X_1=u_k^{-2}$ for $k=2,3$. They satisfy $m_1+m_2x_2+m_3x_3=0$, and at an end the numbers $1$, $x_2$, $x_3$ are different and not zero. The other unknowns of \eqref{eq:KC} are determined by five numbers
\[
e=\frac{P_{24}}{P_{14}},\qquad f=\frac{P_{34}}{P_{14}},\qquad\delta_{kl}=\frac{P_{kl}}{P_{14}}\quad(k<l\le3).
\]
Put $\mu_k=m_k/m_1$ and $V_k=Y_k-Y_4$. The distance equation of the pair $k4$ gives $V_k=1/(P_{k4}^2X_k)$, so the ratios $y_k=V_k/V_1$ are
\[
y_2=\frac1{e^2x_2},\qquad y_3=\frac1{f^2x_3}.
\]
The equation of body $4$ and the three other distance equations become
\begin{align}
&1+\mu_2x_2e^3+\mu_3x_3f^3=0,\label{eq:cubic}\\
&\delta_{12}^2(1-x_2)(1-y_2)=1,\quad\delta_{13}^2(1-x_3)(1-y_3)=1,\quad\delta_{23}^2(x_2-x_3)(y_2-y_3)=1.\label{eq:dist}
\end{align}
From the two equations of body $k$ in \eqref{eq:KC} we eliminate the terms with $P_{k4}$ and get
\[
Y_4X_k=\sum_{l\le3}m_l\,t_{kl},\qquad t_{kl}=P_{kl}^3(X_lV_k-X_kV_l)=-t_{lk}.
\]
Now we eliminate $Y_4$ from the equations with $k=1,2$ and use $\sum_{k\le3}m_kX_k=0$. The result is $X_3t_{12}-X_2t_{13}+X_1t_{23}=0$, that is,
\begin{equation}\label{eq:fifth}
x_3(x_2-y_2)\,\delta_{12}^3-x_2(x_3-y_3)\,\delta_{13}^3-(x_2y_3-x_3y_2)\,\delta_{23}^3=0 .
\end{equation}
The five equations \eqref{eq:cubic}, \eqref{eq:dist}, \eqref{eq:fifth} for $(e,f,\delta_{12},\delta_{13},\delta_{23})$ with $e,f\ne0$ are the \emph{block equations}. The common sign of the $\delta_{kl}$ is free. If they are satisfied, the $X$-equations of the bodies $1$ and $2$ are linear in the two remaining unknowns $m_4/m_1$ and $1/(m_1P_{14}^3)$, and they determine them if $e^3\ne1$. By \eqref{eq:cubic} $e^3=1$ is equivalent to $f^3=1$. So, apart from this special case, \emph{the mass $m_4$ is not free: it comes out of the equations, and it has to be real and positive.}

If $e^3=f^3=1$, the mass $m_4$ stays free. Then the three numbers $P_{k4}^3$ are equal, and the $X$-equations of the bodies $1,2,3$ become $(1-m_4P_{14}^3)X_k=\sum_{l\le3}m_lP_{kl}^3(X_k-X_l)$, with the same equations for the $Y_k$ after a translation. The distance equations of the pairs $k4$ become $X_k(Y_k-Y_4)=\kappa\eta_k$ with $\eta_k^3=1$ and a constant $\kappa\ne0$. If $m_4P_{14}^3\ne1$, the bodies $1,2,3$ form a complex central configuration by themselves, up to a scaling, and its shape is given by Lemma~\ref{lem:three}. The elimination of $\kappa$ and $Y_4$ leaves finitely many shapes, and with \eqref{eq:T1shared} there is no solution with positive masses, except for $m_1=m_2=m_3$.\cert{} Appendix~\ref{sec:appcubes} shows how this can be checked. The solutions with three equal masses are described in \S\ref{ss:threeequal}. The case $m_4P_{14}^3=1$ does not occur. Then the sum of the $Y$-equations with the weights $m_1,m_2,m_3$ would give $Y_4=0$, so $1,2,3$ would be balanced, and by Lemma~\ref{lem:balanced} $Y_k-Y_4=\lambda X_k+c$ with real $X_k$, after a rotation and a scaling. Eliminating $\lambda$ and $c$ from $\lambda X_k^2+cX_k=\kappa\eta_k$ we get $\sum_k\eta_ka_k=0$ for the nonzero real numbers $a_1=X_2X_3(X_3-X_2)$, $a_2=X_3X_1(X_1-X_3)$, $a_3=X_1X_2(X_2-X_1)$, whose sum is $(X_1-X_2)(X_2-X_3)(X_3-X_1)\ne0$. Therefore the $\eta_k$ are different and $a_1=a_2=a_3$. It follows that $(X_3-X_2)/X_1=(X_1-X_3)/X_2=(X_2-X_1)/X_3=s\ne0$, and $s(X_1^2+X_2^2+X_3^2)=0$, a contradiction.

\begin{theorem}\label{thm:onetwenty}
Let $\mu_2,\mu_3,x_2,x_3$ be nonzero complex numbers such that $1$, $x_2$ and $x_3$ are different. The block equations have at most $120$ solutions, counted with multiplicity, if solutions that differ by a common sign of $\delta_{12},\delta_{13},\delta_{23}$ are counted once. If $x_k=u_k^{-2}$ with $1+\mu_2u_2+\mu_3u_3=0$, that is, in the case of equal signs, they have at most $108$ solutions.
\end{theorem}

\begin{proof}
Let $a$, $b$, $c$ be the three terms of \eqref{eq:fifth}, so that $a+b+c=0$. By \eqref{eq:dist} their squares $A,B,C$ are rational functions of $(e,f)$:
\begin{gather*}
A=\frac{x_2x_3^2\,e^2(x_2^2e^2-1)^2}{(1-x_2)^3(x_2e^2-1)^3},\qquad
B=\frac{x_2^2x_3\,f^2(x_3^2f^2-1)^2}{(1-x_3)^3(x_3f^2-1)^3},\\
C=\frac{x_2x_3\,e^2f^2(x_2^2e^2-x_3^2f^2)^2}{(x_2-x_3)^3(x_3f^2-x_2e^2)^3}.
\end{gather*}
At a solution the number
\[
A^2+B^2+C^2-2AB-2BC-2CA=(a+b+c)(a+b-c)(a-b+c)(a-b-c)
\]
is zero. We multiply it by the square of the common denominator $(x_2e^2-1)^3(x_3f^2-1)^3(x_3f^2-x_2e^2)^3$ and get a polynomial $F(e,f)$. After this multiplication the three functions $A$, $B$, $C$ are polynomials of degrees $18$, $18$ and $20$, so $F$ has degree $40$.

The projective closure of the cubic \eqref{eq:cubic} is smooth and irreducible, because the coefficients are not zero. It does not divide $F$. Indeed, for $e=0$ we have $A=C=0$, and $F$ is a nonzero multiple of $f^{16}(x_3^2f^2-1)^4$. The cubic has three points with $e=0$, at the values $f$ with $f^3=-1/(\mu_3x_3)$. Their squares are different, so $x_3^2f^2\ne1$ for at least two of them, and $F\ne0$ there. By B\'ezout's theorem $F=0$ and the cubic have at most $3\cdot40=120$ common points in the affine plane, counted with multiplicity.

It remains to count the solutions over one point $(e,f)$. If one of the three factors of the denominator vanishes there, \eqref{eq:dist} has no solution. Otherwise the $\delta_{kl}$ are, near this point, analytic functions of $(e,f)$ up to their signs, and up to a common sign there are four choices. The left sides of \eqref{eq:fifth} for these choices are $a+b+c$, $a+b-c$, $a-b+c$ and $a-b-c$, up to sign. Their product is $F$ times a function without zeros. Hence the intersection multiplicity of $F=0$ with the cubic at $(e,f)$ is the sum of the multiplicities of the solutions over $(e,f)$, and the first bound is proved.

In the case of equal signs the point $(e,f)=(u_2,u_3)$ lies on the cubic, because $x_2e^3=u_2$ and $x_3f^3=u_3$ there. At this point all three factors $x_2e^2-1$, $x_3f^2-1$, $x_3f^2-x_2e^2$ vanish. Each of the three polynomials that replace $A$, $B$, $C$ contains the cubes of two of these factors, so $F$ vanishes to order at least $12$. The point is not a solution, since \eqref{eq:dist} cannot hold there. This leaves at most $108$.
\end{proof}

Hence there are at most $4\cdot120$ solutions over a point $(\mu_2,\mu_3,\rho)$ for each choice of signs. When the parameters move, simple solutions move along sheets. On hypersurfaces two of them can meet, and on others some tend to infinity. Section~\ref{sec:computing} explains how the bound is used: once $120$ different solutions have been enclosed, there are no others.

\subsection{Diagram 94}\label{ss:ninetyfour}
Here Theorem~\ref{thm:orders} applies with $A=Q$ and $B=\{4,5,6\}$. The equations of $B$ can be solved. With $r=m_6/m_5$, $\zeta=P_{46}/P_{45}$ and $\alpha=P_{45}/P_{56}$ they give
\begin{equation}\label{eq:outer94}
\zeta^3=1,\qquad r\alpha^2=(1+r)(1+r\zeta),\qquad P_{56}^3\bigl(m_5(1+r)+m_4\alpha^3\bigr)=1 .
\end{equation}
The first equation follows from the $X$-equation of body $4$ and $m_5X_5+m_6X_6=0$, the second from the distance equations and the third from the $X$-equation of body $5$.

The relation of order two is $R=\frac12\langle dV,\mathcal H_0^{-1}dV\rangle$. The left side is the product of near coordinates in \eqref{eq:R}, the right side is the response of $Q$ to the force of the pair $\{5,6\}$. They depend in different ways on the size of $m_5+m_6$. For a fixed ratio $r$ and a fixed solution of $Q$ the left side is a constant times $m_5\bigl(m_5(1+r)+m_4\alpha^3\bigr)^{-1/3}$, and the right side is a constant times $m_5^2$. So either both sides vanish, or the relation leaves only finitely many values of $m_5$. This leads to the following cases.

\begin{proposition}\cert\label{prop:ninetyfour}
No end of a positive curve has diagram $94$. Three equal masses $m_1=m_2=m_3$ are the subject of \S\ref{ss:threeequal}. For all other masses the proof distinguishes the following cases.
\begin{enumerate}[label=\textup{(\alph*)}]
\item The force of the pair $\{5,6\}$ on the bodies $1,2,3$ is proportional to their masses. Then \eqref{eq:sixty} below holds after a renaming. One ratio of masses is free in this case, and a computation shows that there is no end.
\item The force is not proportional to the masses, and the solution of \eqref{eq:KC} is degenerate. Then the linearized equations of $Q$ have a solution in which only the near coordinates change, and this does not happen for positive masses.
\item The force is not proportional to the masses, the solution is nondegenerate, and both sides of the relation of order two vanish. At every solution of the block equations, \eqref{eq:pairs} and these two conditions the number $m_4/m_1$ is not real or not positive, or \eqref{eq:hoelder} is violated.
\item The solution is nondegenerate, and both sides are different from zero. At every solution $m_4/m_1$ is not real or not positive, or the energy $E_Q+E_B$ is not real and positive, or it violates \eqref{eq:hoelder}, or the relation of order three fails.
\end{enumerate}
\end{proposition}

In case (a) the mass relations come from the following computation. By \eqref{eq:force} the force of $\{5,6\}$ on body $k$ is a common factor times $m_k\gamma_kq_k^3$, with $q_k$ and $\gamma_k$ as in \eqref{eq:pairs}. If it is proportional to the masses, then $q_k=c\,\theta_k\gamma_k^{-1/3}$ with cube roots of unity $\theta_k$ and fixed cube roots of the $\gamma_k$, and \eqref{eq:pairs} becomes
\[
m_1\theta_1\gamma_1^{2/3}+m_2\theta_2\gamma_2^{2/3}+m_3\theta_3\gamma_3^{2/3}=0 .
\]
For equal signs this says $m_1=m_2=m_3$. If $s_3$ is the odd sign, then $\gamma_1=\gamma_2$ and $|\gamma_3|=|\gamma_1|$, and $\theta_1\ne\theta_2$ because $X_1\ne X_2$. Hence
\begin{equation}\label{eq:sixty}
m_3^2=m_1^2-m_1m_2+m_2^2,
\end{equation}
and the argument of $\gamma_3/\gamma_1$, hence $\rho$, is determined by $m_1/m_2$ up to finitely many choices. Over this one ratio the block equations have $118$ solutions with $e^3\ne1$, the roots of one polynomial. (There are also two solutions with $e^3=f^3=1$, which differ in the sign of $\delta_{12}$, but they do not satisfy \eqref{eq:KC}.) The number $m_4/m_1$ is real and positive only at finitely many points. There the solution is nondegenerate, and $B$ and $Q$ answer to the force by common shifts of their near coordinates, so the relation of order two is $R=0$. Since $m_5Y_5+m_6Y_6=-m_4\alpha^3Y_4'$ by the equations of $5$ and $6$, we have
\[
2R=Y_4'\Bigl(\sum_{k\le3}m_kY_k+(1-\alpha^3)\,m_4Y_4\Bigr).
\]
Here $Y_4'\ne0$. Otherwise $m_5=m_6$, as at the end of the proof of Theorem~\ref{thm:sixtysix}, so $\rho=1$ and $(\gamma_3/\gamma_1)^2=-1$. Then $(m_1\theta_1+m_2\theta_2)^3=-m_3^3(\gamma_3/\gamma_1)^2$ would be positive, which is impossible for $\theta_1\ne\theta_2$ by the last step in the proof of Lemma~\ref{lem:half}. So the relation says that $(\alpha^3-1)\,m_4Y_4=\sum_{k\le3}m_kY_k$. Here $\alpha$ is given by \eqref{eq:outer94}, and the other quantities depend only on $Q$. The relation does not hold at these points.\cert

The statement in case (b) follows from Theorem~\ref{thm:orders}(d). (The cluster $B$ is always nondegenerate, see \S\ref{ss:sixtysix}.) Let $v$ be the kernel vector with $dV(v)=0$, and let $v_1,v_2,v_3$ be its components along $X_1,X_2,X_3$. Then $\sum_km_kv_k=0$ by the linearized equations. Let $b$ be the force. The vectors $(m_k)$ and $(b_k)$ are independent, and both are orthogonal to $(X_k)$ and to $(v_k)$. Hence $(v_k)$ is a multiple of $(X_k)$, and after the subtraction of a tangent vector of the orbit it is zero. If only $Y_1,\dots,Y_4$ change, by $u_1,\dots,u_4$, the linearized equations are
\[
\sum_{l\in Q\setminus k}m_lP_{kl}^5(X_k-X_l)^2(u_k-u_l)=0\quad(k\in Q),\qquad u_k=-\tfrac12\sum_{l\in Q\setminus k}m_lP_{kl}^3(u_k-u_l)\quad(k\le3).
\]
That they have a solution $u\ne0$ gives two complex equations, in which the masses $m_5$, $m_6$ do not occur. A cover over the ratio $m_3/m_4$ shows that these equations have no common solution with \eqref{eq:KC} for positive masses $m_1,\dots,m_4$.

The cases (c) and (d) are one family. Over a point of the three-dimensional space of the ratios $m_2/m_1$, $m_3/m_1$, $m_6/m_5$ the equations are the five block equations, for each of the four pairs of Lemma~\ref{lem:four}, and the solutions are the same sheets. Only the tests differ. In case (c) the bound \eqref{eq:hoelder} is needed only for real solutions and for solutions that are their own mirror image after an exchange of two equal masses. These two cases are the largest part of the computation.

\subsection{Three equal masses in diagram 94}\label{ss:threeequal}
Let $m_1=m_2=m_3=1$. If one of the signs $s_1,s_2,s_3$ in \eqref{eq:T1shared} differs from the other two, there is no end. This is shown by a cover over the ratio $m_6/m_5$.\cert{} If the signs are equal, \eqref{eq:pairs} gives $u_2+u_3=-1$ and $u_2u_3=1$, so up to a scaling $X_k=\eta^k$ with a primitive third root of unity $\eta$. For $e^3\ne1$ the block equations form a system without parameters. It has $96$ solutions, and none of them has $m_4>0$.\cert{} The value of $m_4$ closest to the positive axis is about $0.2444\pm0.0043\,i$. Let $e^3=f^3=1$. By \S\ref{ss:block} the products $X_k(Y_k-Y_4)$ differ by third roots of unity, and since $Y_1,Y_2,Y_3$ are different, $Y_k-Y_4$ is a constant times $X_k$ or a constant times $1/X_k$. In both cases the sum of the $Y$-equations gives $Y_4=0$. So there are two solutions, and both exist for every $m_4$.

We use the notation
\[
\Delta=m_5d_5+m_6d_6,\qquad N=m_5Y_5+m_6Y_6+m_4Y_4',\qquad d_l^2=-\frac1{X_l}\quad(l=5,6),
\]
with signs of $d_5$, $d_6$ such that $D_{kl}=X_k^{-1/2}d_l$, where the roots $X_k^{-1/2}$ satisfy $\sum_kX_k^{-1/2}=0$. Since $m_5X_5+m_6X_6=0$, we have $d_6=\pm i\sqrt{m_6/m_5}\,d_5$ and $\Delta\ne0$. By \eqref{eq:force} there is no force on $5$ and $6$, and the force on the bodies $1,2,3$ is the same for all three. Hence $\xi$ is a common shift of $Y_1,\dots,Y_4$.

\emph{The first solution,} $Y_k=\kappa X_k$. Here $E_Q=\sum X_kY_k=0$, so $E=E_B$. By \eqref{eq:outer94} $E_B^3=h(\{5,6\})^3(1+q)^2$ with $q=m_4\alpha^3/(m_5+m_6)$. Hence $1+q$ and $\alpha^3$ are real, $r^3\alpha^6=(1+r)^3(1+r\zeta)^3$ is positive, and $\zeta=1$ as in the proof of Lemma~\ref{lem:half}. Therefore $B$ is a real configuration, up to the symmetries. The kernel of $\mathcal H_Q$ is spanned by the tangent vector and by the vector $v$ with the components $\eta^{2k}$ along $X_k$, $-\kappa\eta^{2k}$ along $Y_k$ and $0$ along $Y_4$. Since $Y_4=\sum_kY_k=0$, we have $R=0$, and since $V$ does not depend on the near coordinates, $c_2=0$. The cubic form of Proposition~\ref{prop:degenerate} is
\[
C(\tau,s)=\tau\Bigl(\tfrac98\,\Delta\,s^2+\tfrac12\sum_{l=5,6}m_ld_l\,(3Y_l+N)\,\tau^2\Bigr).
\]
It has a multiple zero only if the sum vanishes. One of the numbers $d_5$, $d_6$ is real and the other one is imaginary, so then $3Y_5+N=3Y_6+N=0$ and $Y_5=Y_6$. This is impossible, and by Proposition~\ref{prop:degenerate}(b) there is no end.

\emph{The second solution} is the equilateral triangle with body $4$ at its centre, $X_k=a\eta^k$ and $Y_k=a\eta^{-k}$. It is degenerate for every $m_4$. To see this, let $\Theta$ be the linear map $X_k\to\eta X_{k-1}$, $Y_k\to\eta^{-1}Y_{k-1}$, $Y_4\to\eta^{-1}Y_4$, with the indices modulo three, which leaves the coordinates of $B$ fixed. It fixes the solution and the function $\Phi_Q$. On the seven coordinates of $Q$ it has the eigenvalues $1$, $\eta$, $\eta^{-1}$ with the multiplicities $2$, $2$, $3$, and $\mathcal H_Q$ pairs the eigenspace of $\eta$ with that of $\eta^{-1}$. Hence there is a kernel vector $v$ with $\Theta v=\eta^{-1}v$. With $\vartheta=m_4P_{14}^3$ its components are $-\vartheta\eta^{2k}$ along $X_k$, $\frac12\vartheta(3\vartheta-1)$ along $Y_k$ and $\frac12(3\vartheta+2)(\vartheta-1)$ along $Y_4$, and the kernel is not larger. For the whole function we have $\Phi_\tau\circ\Theta=\Phi_{\eta\tau}$. If the slice $\Sigma$ is invariant under $\Theta$, the function $g$ in the proof of Theorem~\ref{thm:orders}(d) satisfies $g(\tau,\eta^{-1}s)=g(\eta\tau,s)$, so only monomials $\tau^ms^n$ with $m+n$ divisible by $3$ occur, and
\[
g(\tau,s)=g(0,0)+C(\tau,s)+D_6(\tau,s)+\cdots,\qquad C=c_{30}s^3+c_{21}s^2\tau+c_{12}s\tau^2+c_{03}\tau^3,
\]
where $D_6$ is a form of degree six and
\begin{gather*}
c_{30}=\frac{3\vartheta}{16a}(\vartheta-1)(10\vartheta^2+2\vartheta+5),\qquad c_{21}=\frac98\,a^{-5/2}\vartheta^2\Delta,\\
c_{12}=\tfrac34\vartheta(3\vartheta-1)Y_4'+\tfrac14(3\vartheta+2)(\vartheta-1)N,\qquad
c_{03}=\tfrac12a^{-3/2}\Bigl(3\sum_{l=5,6}m_ld_l\Bigl(Y_l+\frac{a^2}{X_l}\Bigr)+\Delta N\Bigr).
\end{gather*}
At an end $C$ has a multiple zero. This is one complex equation for the three numbers $m_4,m_5,m_6$, and it has solutions. The multiple zero is not $(0:1)$, because $c_{21}\ne0$. So the direction of the arc has a limit $(1:\nu)$ that is a double or a triple zero of $C$. On the arc $\partial g/\partial s=0$, and the terms after $C$ have degree at least six. It follows that $s-\nu\tau=O(\tau^4)$ for a double zero (compare Proposition~\ref{prop:degenerate}(c)) and $O(\tau^{5/2})$ for a triple zero. In both cases $C(\tau,s)=O(\tau^{15/2})$. Since $g$ is constant on the arc, $D_6(1,\nu)=0$. This is one more complex equation, and a cover over the three ratios $m_4/m_1$, $m_5/m_1$, $m_6/m_1$ shows that it does not hold at the multiple zeros of $C$.\cert{} The energy does not suffice here. At the masses
\[
m_4\approx0.96175,\qquad m_5\approx1.35458\cdot10^{-4},\qquad m_6\approx1.35469\cdot10^{-4}
\]
there is a solution for which all relations up to the order five hold and $E\approx3.999$ is real and satisfies \eqref{eq:hoelder}, but $D_6(1,\nu)\ne0$.

\subsection{Diagram 29}\label{ss:twentynine}
At an end with diagram~$29$ no body of $\{4,5,6\}$ is circled. Therefore the pairs of this triangle have a common value $x=p$ with $0<p<1$ and
\[
\zeta=3p-2,\qquad\omega=2-p ,
\]
while $x=0$ on $Q$, as in Lemma~\ref{lem:split}. For $k\le3$ we have $e(z_k)\ge2$, hence $e(z_4)\ge2$, and therefore $e(z_5)=e(z_6)=3p-2$. The coefficients at this exponent satisfy $m_5Z_5+m_6Z_6=0$, and the $z$-forces inside the triangle, of exponent $-2$, cancel. So the triangle satisfies the hypotheses of Lemma~\ref{lem:half}, with body $4$ at the centre, and
\begin{equation}\label{eq:tri29}
m_5=\lambda^2m_6,\qquad m_4(\lambda^2+1)^2=\lambda^3m_6\qquad\text{for a number }\lambda>0 .
\end{equation}
The exponents of the forces between $\{5,6\}$ and $\{1,2,3\}$ show that $Q$ satisfies the equations \eqref{eq:KC}, with $w_k=\tau^{-1}X_k$, $z_k=\tau Y_k$ and $X_4\to0$. Let $q_0$ be the limit of the coordinates of $Q$.

Let $a_5$, $a_6$ be the leading coefficients of $z_5-z_4$ and $z_6-z_4$, so that $m_5a_5+m_6a_6=0$. By Lemma~\ref{lem:half} we have $P_{45}=P_{46}$. The potential of the pairs between $\{5,6\}$ and $\{1,2,3\}$ has the leading coefficient
\begin{equation}\label{eq:V29}
V=\sum_{l=5,6}\,\sum_{k\le3}m_km_lD_{kl},\qquad D_{kl}^2=\frac1{a_l(X_4-X_k)},
\end{equation}
which we regard as a function of $X_1,\dots,X_4$, and the triangle has at leading order the moment of inertia
\begin{equation}\label{eq:I0}
I_0=\frac{m_5+m_6}{P_{45}^2}
\end{equation}
about body $4$. What makes this diagram different is the motion of the triangle as a whole. Put $M_T=m_4+m_5+m_6$ and
\begin{equation}\label{eq:S}
S=-\bigl(m_1Y_1+m_2Y_2+m_3Y_3+M_TY_4\bigr).
\end{equation}
Since $\sum m_kz_k=0$, the number $S$ is the coefficient of exponent $2$ of $m_5z_{54}+m_6z_{64}$, the moment of the triangle about body $4$. If $S=0$, the triangle moves, at this order, as one body of mass $M_T$ at the place of body $4$, although it pulls the others only with the mass $m_4$, because $5$ and $6$ are far away in the other colour.

For the motion of the triangle we need, besides $\mathcal H_Q$, the Hessian $\widetilde{\mathcal H}$ of
\[
\widetilde\Phi=\Phi_Q+\tfrac12M_TX_4Y_4
\]
at $q_0$ in all eight coordinates of $Q$, with $X_4$ among them.

\begin{theorem}\label{thm:tight}
At an end of a positive curve with diagram $29$ the following holds.
\begin{enumerate}[label=\textup{(\alph*)}]
\item $q_0$ satisfies \eqref{eq:T1shared}, that is $V(q_0)=0$, and $E=E_Q$ is the energy of $Q$ alone.
\item If $\lambda=1$, there is a proper kernel vector $v$ of $\mathcal H_Q$ with $dV(v)=0$ or $D^3\Phi_Q(v,v,v)=0$.
\item If $\lambda\ne1$, then $p\ge\frac23$, and $S\ne0$ if and only if $p=\frac23$. If $S\ne0$, there is a proper kernel vector $v$ of $\mathcal H_Q$ with $D^3\Phi_Q(v,v,v)=0$.
\item If $\lambda\ne1$ and $S=0$, one of the following relations holds.
\begin{enumerate}[label=\textup{(\roman*)}]
\item $p\le\frac45$, and $\mathcal H_Q$ has a proper kernel vector $v$ with $dV(v)=0$.
\item $p>\frac45$, and $\widetilde{\mathcal H}$ has a proper kernel vector $(v,x)$, where $x$ is the component along $X_4$, with $dV(v,x)=0$.
\item $p=\frac45$, and there are a vector $(v,x)$ and a number $n$ with $\widetilde{\mathcal H}(v,x)+dV+(0,\frac12n)=0$, $dV(v,x)=xn=-2I_0$ and $x=m_4P_{45}(1-\lambda^{-2})/a_5$.
\end{enumerate}
\end{enumerate}
\end{theorem}

\begin{proof}
We use the coordinates $a_j$, $b_j$ with $z_j-z_4=\tau^{\frac32p-1}a_j$ and $w_j-w_4=\tau^{1-\frac p2}b_j$ for $j=5,6$. They have limits different from zero, which we denoted by $a_j$ in \eqref{eq:V29}, with $m_5a_5+m_6a_6=0$ and $b_j=1/(P_{45}^2a_j)$. Let $u(a,b)$ be the potential of the triangle in these coordinates, a function that is homogeneous of degree $-\frac12$ in $a$ and in $b$, and
\begin{equation}\label{eq:jnu}
I=\tau^p\sum_{j=5,6}m_ja_jb_j,\qquad\nu=\tau^{\frac32p-2}(m_5a_5+m_6a_6),\qquad\varepsilon=\tau^{1-\frac34p}.
\end{equation}
The sum in $I$ tends to $I_0\ne0$.
Inserting the coordinates into $\Phi=U+\frac12J$ we get
\begin{equation}\label{eq:Phi29}
\Phi=\widetilde\Phi+\tfrac12X_4\nu+K+\tfrac12I+\Psi+O(\tau^{2-\frac p2}),\qquad K=\tau^{-\frac p2}u ,
\end{equation}
where $\Psi$ is the potential of the pairs between $\{5,6\}$ and $\{1,2,3\}$. Up to the error in \eqref{eq:Phi29},
\[
\Psi=\varepsilon\sum_{j=5,6}\sum_{k\le3}m_jm_k\bigl((a_j+\varepsilon^2(Y_4-Y_k))(X_4-X_k)\bigr)^{-1/2}=\varepsilon\,\bigl(V+O(\varepsilon^2)\bigr),
\]
with $V$ as in \eqref{eq:V29}. All derivatives of $\Phi$ vanish along the arc, and $\Phi=\frac32E$. We write $\approx$ for equality up to $o(\tau^p)$. Note that $2-\frac p2>p$. By a rotation, which also changes $a$ and $b$, we move the point of $Q$ into a slice through $q_0$ transversal to the orbit.

\emph{Step 1: scalings.} The derivative with respect to $X_4$ gives $\nu\to S$, since $\partial\Phi_Q/\partial X_4=\frac12\sum_{k\le3}m_kY_k$ at $q_0$ by translation invariance. By Euler's identity the scaling of $b$ gives $-\frac12K+\frac12I\approx0$, so $K\approx I$. Under $a\mapsto\alpha a$ the function $\Psi$ changes in the same way as under $\varepsilon\mapsto\alpha^{-1/2}\varepsilon$, so the scaling of $a$ gives $-\frac12K+\frac12X_4\nu+\frac12I-\frac12\varepsilon\,\partial_\varepsilon\Psi\approx0$, that is, $\varepsilon\,\partial_\varepsilon\Psi\approx X_4\nu$.

Next we show that
\begin{equation}\label{eq:g}
X_4\nu\approx-gI,\qquad g=2\ \text{ if }\lambda\ne1,\qquad g=4\ \text{ if }\lambda=1 .
\end{equation}
The derivative with respect to $a_j$ says that $\partial u/\partial a_j=-\frac12\chi m_j+O(\tau^{\frac32p}+\tau^{1-\frac p4})$ with $\chi=\tau^{2p-2}X_4$. In the limit $(a,b)$ is a critical point of $u$ under the condition $m_5a_5+m_6a_6=0$, and $-\frac12\chi$ is the multiplier. This critical point is nondegenerate up to the scalings of $a$ and $b$: for $a_6=-m_5a_5/m_6$ the function $u$ is $a_5^{-1/2}b_6^{-1/2}h(r)$ with $r=b_5/b_6$, where $h(r)=c_1r^{-1/2}+c_2+c_3(r-1)^{-1/2}$ has a double zero, and $h''(r)=-\frac34c_1r^{-5/2}/(r-1)\ne0$ there. The multiplier vanishes in the limit if and only if the forces inside the triangle cancel in the colour $w$ too, that is, if and only if $m_5=m_6$, $\lambda=1$.

If $\lambda\ne1$, then $\chi$ has the limit $m_4P_{45}(1-\lambda^{-2})/a_5\ne0$, as one sees from the equations for $a_5$ and $a_6$ with $m_5a_5+m_6a_6=0$ and $b_j=1/(P_{45}^2a_j)$, and $u=-\frac12\chi(m_5a_5+m_6a_6)+O(\rho_1^2)$, where $\rho_1$ is the distance from the critical points. Since $K\approx I$, we have $u=O(\tau^{\frac32p})$, so $m_5a_5+m_6a_6=O(\tau^{\frac32p}+\rho_1^2)$ and $\rho_1=O(\tau^{\frac32p}+\tau^{1-\frac p4})$. Hence the square contributes $O(\tau^{\frac52p}+\tau^{2-p})=o(\tau^p)$ to $K$, and $K\approx-\frac12X_4\nu$. If $\lambda=1$, the triangle is balanced, and the computation in the proof of Proposition~\ref{prop:second} gives $u=\kappa'\chi^2(1+o(1))$ with $\kappa'\ne0$. The derivative of the value with respect to the force gives $m_5a_5+m_6a_6=-(4u/\chi)(1+o(1))$, hence $K\approx-\frac14X_4\nu$. This proves \eqref{eq:g}.

If $\lambda\ne1$, the limit of $\chi$ is not zero, and if $\lambda=1$, $|\chi|$ has the order of $\tau^{\frac34p}$. By \eqref{eq:g} we know the orders of all quantities as powers of $\tau$:
\begin{center}
\begin{tabular}{@{}lcccc@{}}
\toprule
 & $\varepsilon$ & $|X_4|$ & $|\nu|$ & $I$\\
\midrule
$\lambda\ne1$ & $1-\frac34p$ & $2-2p$ & $3p-2$ & $p$\\
$\lambda=1$ & $1-\frac34p$ & $2-\frac54p$ & $\frac94p-2$ & $p$\\
\bottomrule
\end{tabular}
\end{center}
Since $\nu$ tends to $S$, we have $p\ge\frac23$ or $p\ge\frac89$, respectively, and $S\ne0$ if and only if equality holds. Now $\varepsilon\,(V+O(\varepsilon^2))=\varepsilon\,\partial_\varepsilon\Psi\approx-gI$, so
\begin{equation}\label{eq:Vsmall}
V=O(\tau^{\frac74p-1}+\varepsilon^2)
\end{equation}
on the arc. Since $p>\frac47$, $V(q_0)=0$, which is \eqref{eq:T1shared}. The limit of \eqref{eq:Phi29} is $\Phi_Q(q_0)=\frac32E_Q$, so $E=E_Q$. This is (a) and the first part of (c). By \eqref{eq:jnu} the direction of $a$ differs from its limit by $O(\varepsilon^2|\nu|)$, and $\varepsilon^3|\nu|=o(\tau^p)$. So we may use the limit direction of $a$ in $V$ from now on.

\emph{Step 2: $\lambda\ne1$ and $S=0$.} Let $\delta$ be the difference of the seven coordinates of $Q$ from those of $q_0$. The derivatives of \eqref{eq:Phi29} with respect to the eight coordinates give
\begin{equation}\label{eq:linear}
\widetilde{\mathcal H}(\delta,X_4)+\varepsilon\,dV+(0,\tfrac12\nu)=O(|\delta|^2+|X_4|^2+\varepsilon|\delta|+\varepsilon|X_4|+\varepsilon^3+\tau^{2-\frac p2}),
\end{equation}
because $q_0$ is a critical point of $\widetilde\Phi$ if $S=0$. The orders of $\varepsilon$, $|X_4|$ and $|\nu|$ are equal for $p=\frac45$. If $p<\frac45$, then $|\nu|$ is the largest of the three, and the last component of \eqref{eq:linear} shows that $|\delta|\ge c|\nu|$ with $c>0$. Hence the limit $v$ of $\delta/|\delta|$ satisfies $\mathcal H_Qv=0$, and by \eqref{eq:Vsmall} $dV(v)=0$, since $\tau^{\frac74p-1}+\varepsilon^2=o(|\nu|)$. This is (i). If $p>\frac45$, then $|X_4|$ is the largest of the three, and the limit $(v,x)$ of the vector $(\delta,X_4)$ divided by its length satisfies $\widetilde{\mathcal H}(v,x)=0$ and $dV(v,x)=0$. This is (ii). Let $p=\frac45$. If $\tau^{-2/5}|\delta|$ is unbounded, we get (i) as before. Otherwise let $(v,x)$ and $n$ be the limits of $\tau^{-2/5}(\delta,X_4)$ and $\tau^{-2/5}\nu$. Then \eqref{eq:linear} gives the first relation in (iii), the next two are \eqref{eq:g} and $\varepsilon V\approx-2I$, and the last one holds because $\chi=\tau^{-2/5}X_4$ tends to $x$.

\emph{Step 3: nondegenerate $q_0$, with $\lambda=1$ or $S\ne0$.} Suppose that $q_0$ is not degenerate. For small $\varepsilon$ and $X_4$ let $W(\varepsilon,X_4)$ be the critical value of $\widetilde\Phi+\Psi$ as a function of $X_k$, $Y_k$ $(k\le3)$ and $Y_4$, near $q_0$ on the slice. It is analytic, and by \eqref{eq:S} and $V(q_0)=0$
\[
W=\Phi_Q(q_0)-\tfrac12SX_4+\sum_{m+n\ge2}A_{mn}\,\varepsilon^mX_4^n .
\]
(The coefficients also depend on the direction of $a$, which converges.) On the arc the variables $X_k,Y_k$ are at this critical point, except that the last term in \eqref{eq:Phi29} moves them by $O(\tau^{2-\frac p2})$, which changes the values below by $o(\tau^p)$. The derivatives of $W$ are the partial derivatives of the function at the critical point. Therefore
\begin{equation}\label{eq:three}
\varepsilon\,\partial_\varepsilon W\approx-gI,\qquad X_4\,\partial_{X_4}W\approx-\tfrac12X_4\nu\approx\tfrac12gI,\qquad W-\Phi_Q(q_0)\approx\tfrac{g-3}2I .
\end{equation}
The last relation is the constancy of \eqref{eq:Phi29}. If $\lambda=1$, or if $\lambda\ne1$ and $p=\frac23$, all terms with $n\ge1$ and $m+n\ge2$ are $o(\tau^p)$. Then the second relation gives $-\frac12SX_4\approx\frac12gI$, which is impossible for $S=0$. The other two relations become
\[
\sum_mA_{m0}\,\varepsilon^m\approx-\tfrac32I,\qquad\sum_mmA_{m0}\,\varepsilon^m\approx-gI .
\]
The first nonzero term of the sums dominates both, so its index is $m=\frac23g$, which is $\frac43$ or $\frac83$. This is a contradiction. Therefore $q_0$ is degenerate if $\lambda=1$ or $S\ne0$.

\emph{Step 4: the cubic form.} Let $\lambda=1$ or $S\ne0$. By Step 3 there are proper kernel vectors. If they form a space of dimension two or more, modulo the tangent vector, then the linear form $dV$ and the cubic form $D^3\Phi_Q$ have nontrivial zeros on a complement of the tangent vector, and (b) and (c) hold. So suppose that the kernel is spanned by $v$ and the tangent vector, and that $D^3\Phi_Q(v,v,v)\ne0$. On the slice we write the point of the arc as $q_0+sv+r$ with $r$ in a complement of the kernel. The equations $d\Phi_Q=O(\varepsilon+|X_4|)$ give $r=O(s^2+\varepsilon+|X_4|)$ and
\[
\tfrac12D^3\Phi_Q(v,v,v)\,s^2+\varepsilon\,dV(v)=O(|s|^3+\varepsilon|s|+\varepsilon^2+|X_4|).
\]
Since $|X_4|=o(\varepsilon)$, we get $s=O(\varepsilon^{1/2})$. With $V(q_0)=0$ this gives
\[
-gI\approx\varepsilon\,\partial_\varepsilon\Psi=\varepsilon\bigl(s\,dV(v)+O(s^2+\varepsilon)\bigr)=O(\varepsilon^{3/2}).
\]
If $S\ne0$ and $\lambda\ne1$, then $p=\frac23$ and $\varepsilon^{3/2}=\tau^{3/4}=o(\tau^p)$, a contradiction. This proves the last statement of (c). If $\lambda=1$ and $dV(v)\ne0$, then $|s|$ has exactly the order of $\varepsilon^{1/2}$, and $\varepsilon\,\partial_\varepsilon\Psi$ exactly that of $\varepsilon^{3/2}=\tau^{\frac32-\frac98p}$. Since $p\ge\frac89$, this is larger than $\tau^p$, a contradiction again. This proves (b).
\end{proof}

The theorem says what a computation has to exclude. By \eqref{eq:tri29} the number $\rho=\lambda^{-3}$ in \eqref{eq:T1shared} is determined by the triangle, and the block equations determine $m_4/m_1$. So only the three ratios $m_2/m_1$, $m_3/m_1$ and $\lambda$ are free. If $\lambda=1$, then $m_5=m_6=4m_4$, and only two are free.

\begin{proposition}\cert\label{prop:twentynine}
No end of a positive curve has diagram $29$. At the solutions of \eqref{eq:KC}, \eqref{eq:T1shared} and \eqref{eq:tri29} with positive masses, $E_Q>0$ and $\sigma^3<ME_Q^3$ the following holds.
\begin{enumerate}[label=\textup{(\alph*)}]
\item If $\lambda=1$, then $q_0$ is not degenerate, or $q_0$ is real, $S\ne0$, the kernel of $\mathcal H_Q$ is spanned by one proper vector $v$ and the tangent vector, and $dV(v)\ne0$ and $D^3\Phi_Q(v,v,v)\ne0$.
\item If $\lambda\ne1$ and $S\ne0$, there is no proper kernel vector $v$ of $\mathcal H_Q$ with $D^3\Phi_Q(v,v,v)=0$.
\item If $\lambda\ne1$ and $S=0$, none of the relations \textup{(i)}, \textup{(ii)}, \textup{(iii)} of Theorem~\ref{thm:tight}\textup{(d)} holds.
\end{enumerate}
\end{proposition}

In most of the parameter space there is no solution at all with $m_4>0$, $E_Q>0$ and $\sigma^3<ME_Q^3$, or in case (c) with $S=0$. Where such solutions exist, the linearized equations are examined. The cover for (a) with $S\ne0$ does not use this condition. So it covers $S=0$ as well, except for the real solutions with $x_2,x_3<0$, which have a cover of their own.

\begin{remark}\label{rem:follow}
The cells of diagram~$29$ distinguish more cases, according to which of the near coordinates $Y_1,\dots,Y_4$ are zero. The covers do not use that these coordinates are different from zero, so the additional cases need no work of their own, with one exception: the cover for (c) assumes $Y_4\ne0$.

Let $S=Y_4=0$. Then $\sum_{k\le3}m_kY_k=0$, so $Q$ is a solution of \eqref{eq:core} with body $4$ at the centre of mass. If $Y$ is not a multiple of $X$, then $(m_k)_{k\le3}$ is, up to a factor, the only vector orthogonal to $(X_k)$ and $(Y_k)$, and Lemma~\ref{lem:dziobek} gives $d_1=d_2=d_3$, hence $e^3=f^3=1$. By \S\ref{ss:block} and \S\ref{ss:threeequal} then $m_1=m_2=m_3$, and $Q$ is the second solution described there, the equilateral triangle with body $4$ at its centre. With $m_1=1$ and $m_4=\mu$ we have $E^3\le27(\mu+3^{-1/2})^2$, while \eqref{eq:tri29} gives $m_5+m_6\ge8\mu$, and
\[
\frac{\sigma^3}{ME^3}\ge\frac{(3+27\mu+8\mu^2)^3}{81(1+3\mu)(\mu+3^{-1/2})^2}>1,
\]
as one sees by comparing coefficients. If $Y$ is a multiple of $X$, then \eqref{eq:T1shared} and \eqref{eq:hoelder} leave only solutions on a real line.\cert{} There we may assume $Y=X$, $X_3=1$, $X_1=-x_1$, $X_2=-h$ with $x_1,h>0$, and $\lambda>1$. With $e^\theta=\lambda^3$, $A=x_1^{3/2}$ and $B=h^{3/2}$ the relation \eqref{eq:T1shared} says, after a renaming of $1$ and $2$, that $m_1=m_3x_1^{1/2}\cosh\theta$ and $m_2=m_3h^{1/2}\sinh\theta$, and the centre of mass and the equation of body $4$ become
\[
A\cosh\theta+B\sinh\theta=1,\qquad\pm A^{-1}\cosh\theta\pm B^{-1}\sinh\theta=1 .
\]
In the second equation only the signs $-$ and $+$ are possible (the signs $+$ and $-$ would give $X_1=X_2$), and then $B<A$, that is, $h<x_1$. So for each choice of the signs of the $P_{kl}$ the solutions form a family with the parameter $h$, which can be computed. The bound \eqref{eq:hoelder} holds only in one of these families, with $P_{14}<0$ and all other $P_{kl}>0$, and only for $h<0.0238$. There
\[
m_1\approx m_3\approx4,\qquad m_2\approx8h^2,\qquad m_4\approx17h^3,\qquad1-x_1\approx\tfrac83h^3,\qquad\lambda-1\approx\tfrac23h^{3/2}.
\]
Let $(Lv)_k=\sum_lm_km_lP_{kl}^3(v_k-v_l)$ and $N=\operatorname{diag}(m_1,m_2,m_3,M_T)$. Because of $Y=X$ the Hessian $\widetilde{\mathcal H}$ splits into the matrices $\mathcal A=L+\frac12N$ and $\mathcal B=\frac12(L-N)$, which act on the sum and on the difference of the displacements $\xi$ of $X$ and $\eta$ of $Y$. Let $\alpha$ be the last component of $\mathcal Au$ for the vector $u$ with $u_4=1$ for which the other components of $\mathcal Au$ are zero, and define $\beta$ by $\mathcal B$ in the same way. For $h<0.0238$ one finds $45<\alpha/h^2<47$ and $17<\beta/h^2<20$. A kernel vector of $\widetilde{\mathcal H}$ satisfies $\alpha(\xi_4+\eta_4)=\beta(\xi_4-\eta_4)=0$, and one of $\mathcal H_Q$ satisfies $\xi_4=0$ and $(\alpha+\beta)\eta_4=0$. In both cases it is tangent to the orbit, so (i) and (ii) of Theorem~\ref{thm:tight}(d) do not hold. In (iii) the first relation and $dV(v,x)=xn$ leave two values of $n$, and for both of them $|x^3n|$ is more than $300$ times larger than $|2I_0x^2|=2(m_5+m_6)m_4^2(1-\lambda^{-2})^2/|a_5|^2$. So (iii) does not hold either.\cert
\end{remark}

\subsection{Diagram 66}\label{ss:sixtysix}
Here the bodies $5$ and $6$ are $z$-circled and no body is $w$-circled. The triangle $B=\{4,5,6\}$ has $x=0$ and satisfies the same equations $d\Phi_B=0$ as in diagram~$94$. The pairs of $Q$ have a common value $x=p$ with $0<p<1$, $\omega=3p-2$ and $\zeta=2-p$. The roles of the two clusters are exchanged: now $Q$ is the small one. Let $X_k$ be the coefficient of $w_k$ at the exponent $3p-2$ and $Y_k-Y_l$ that of $z_{kl}$ at $2-p$, with $Y_4=0$. Then, by \cite[Lemmas~7.4 and~7.5]{TomG} with the two colours exchanged,
\begin{equation}\label{eq:sixtysix}
\begin{gathered}
X_4=0,\qquad\sum_{k\le3}m_kX_k=0,\qquad P_{kl}^2(X_k-X_l)(Y_k-Y_l)=1,\\
\sum_{l\in Q\setminus k}m_lP_{kl}^3(X_k-X_l)=0\quad(k\in Q),\qquad\sum_{l\in Q\setminus k}m_lP_{kl}^3(Y_k-Y_l)=c\quad(k=1,2,3)
\end{gathered}
\end{equation}
with a constant $c$. The four bodies of $Q$ are so close together that their forces cancel in one colour, and in the other they give the bodies $1,2,3$ the same acceleration. The solutions of \eqref{eq:sixtysix} are the critical points of $u_Q=\sum_{k<l\in Q}m_km_l((X_k-X_l)(Y_k-Y_l))^{-1/2}$ under the condition $\sum_{k\le3}m_kX_k=0$, and $u_Q=0$ there. The system has one equation more than unknowns, so solutions exist only on a hypersurface of the space of $m_1,\dots,m_4$: for given ratios of $m_1,m_2,m_3$ the number $m_4^2$ comes out of the equations.

Put $M_Q=m_1+\dots+m_4$ and $I_0=\sum_{k\le3}m_kX_kY_k$. This is the moment of inertia of $Q$, since $\sum_{k<l\in Q}m_km_l(X_k-X_l)(Y_k-Y_l)=M_QI_0$. For the cluster $B$ we use the coordinates of Section~\ref{sec:clusters}, with $z_4=\tau^{-1}X_4'$, $w_4=\tau Y_4'$ and $X_4'\to0$, and we put
\[
S=-(m_5Y_5+m_6Y_6+M_QY_4').
\]

\begin{theorem}\label{thm:sixtysix}
At an end $P$ of a positive curve with diagram $66$ and $\ell(x(P))\le0$ we have $E=E_B$, and \eqref{eq:T1shared} holds. If $c\ne0$, one of the following holds.
\begin{enumerate}[label=\textup{(\alph*)}]
\item $I_0=0$.
\item $p=\frac23$, and in a slice transversal to the scalings of $X$ and of $Y$ there are points arbitrarily close to the solution of \eqref{eq:sixtysix} at which the derivative of $u_Q$ under the condition $\sum_{k\le3}m_kX_k=0$ is $O(\delta^5)$, where $\delta$ is the distance from the solution.
\item $p=\frac45$, $m_5=m_6$ and $11(m_1+m_2+m_3)<5m_4$.
\end{enumerate}
\end{theorem}

In case (b) the second derivative is degenerate. If its kernel is spanned by one vector $v$ and by the scalings, the other directions can be eliminated by the implicit function theorem. Then (b) says that in the function of one variable that is left the coefficients of the orders three, four and five vanish as well.

\begin{proof}
As in the proof of Theorem~\ref{thm:tight}, with the clusters exchanged, we write $w_k-w_4=\tau^{\frac32p-1}a_k$ and $z_k-z_4=\tau^{1-\frac p2}b_k$ for $k\le3$, and we get
\[
\Phi=\widetilde\Phi_B+\tfrac12X_4'\nu+K+\tfrac12I+\Psi+O(\tau^{2-\frac p2}),\qquad\widetilde\Phi_B=\Phi_B+\tfrac12M_QX_4'Y_4',
\]
with $K=\tau^{-\frac p2}u_Q(a,b)$, $I=\tau^p\sum_{k\le3}m_ka_kb_k$ and $\nu=\tau^{\frac32p-2}\sum_{k\le3}m_ka_k\to S$. Here $\Psi=\varepsilon\bigl(V+O(\varepsilon^2)\bigr)$ with $\varepsilon=\tau^{1-\frac34p}$ is the potential of the pairs between $\{5,6\}$ and $\{1,2,3\}$. The scalings of $b$ and $a$ give $K=I$ and $\varepsilon\,\partial_\varepsilon\Psi=X_4'\nu$ up to $O(\tau^{2-\frac p2})$. Hence $K\to0$ and $E=E_B$. The equations for $a$ say that $c$ is the limit of $\chi=\tau^{2p-2}X_4'$. So $|X_4'|$ has the order of $\tau^{2-2p}$ if $c\ne0$, and a smaller one if $c=0$. The sum of the exponents is $\ell(x(P))=6p+6\cdot\frac{3p-4}2=15p-12$, hence $p\le\frac45$.

The cluster $B$ is always nondegenerate. Indeed, after the elimination of $Y_4'$, which is the multiplier of $m_5X_5+m_6X_6=0$, and with $X_5=1$, $y_5=Y_5-Y_4'$, $y_6=Y_6-Y_4'$, the function $\Phi_B$ has the form $c_5y_5^{-1/2}+c_6y_6^{-1/2}+F(y_5-y_6)$ with $F(y)=c_{56}y^{-1/2}+\frac12m_5y$, and its Hessian at a critical point has the determinant $-\frac98m_5F'/(y_5y_6)\ne0$. Therefore the critical value $W(\varepsilon,x)$ of $\widetilde\Phi_B+\Psi$, as a function of $X_5,X_6,Y_5,Y_6,Y_4'$ on a slice, with $X_4'=x$, is analytic,
\[
W=W(0,0)+\sum_{m+n\ge1}A_{mn}\,\varepsilon^mx^n,\qquad A_{10}=V,\quad A_{01}=-\tfrac12S .
\]
(Except for $W(0,0)$ and $A_{01}$ the coefficients depend on $a$, which converges.) As in Step~3 of the proof of Theorem~\ref{thm:tight} we have on the arc, up to $O(\tau^{2-\frac p2})$,
\[
\varepsilon\,\partial_\varepsilon W=x\nu,\qquad x\,\partial_xW=-\tfrac12x\nu,\qquad W-W(0,0)=-\tfrac12x\nu-\tfrac32I .
\]
We eliminate $\nu$ and get, again up to $O(\tau^{2-\frac p2})$,
\begin{equation}\label{eq:twosums}
\sum(m+2n)\,A_{mn}\,\varepsilon^mx^n=0,\qquad\sum(m+3n-1)\,A_{mn}\,\varepsilon^mx^n=\tfrac32I .
\end{equation}
In the second relation $V$ does not occur.

\emph{The case $p<\frac45$.} Here $x=o(\varepsilon)$, and the first relation gives $V\to0$, which is \eqref{eq:T1shared}. In the second one the terms with $m+n\ge2$ are $O(\varepsilon^2)=O(\tau^{2-\frac32p})=o(\tau^p)$, so with the limit $I_0$ of $\sum m_ka_kb_k$
\begin{equation}\label{eq:Sx}
-S\,x=\tfrac32\,I_0\,\tau^p+o(\tau^p).
\end{equation}
Let $c\ne0$, so that $|x|$ has the order of $\tau^{2-2p}$. If $p<\frac23$, the left side is $o(\tau^p)$, and $I_0=0$. If $p>\frac23$, then $\tau^p=o(|x|)$, so $S=0$ and again $I_0=0$. This leaves $p=\frac23$ with $I_0\ne0$. We multiply $\Phi$ by $\tau^{p/2}=\tau^{1/3}$. The point $(a,b)$ is critical for $u_Q+\frac12\tau\sum m_ka_kb_k+\varphi\,(V+O(\varepsilon^2))$ under the condition $\sum m_ka_k=\tau\nu$, with $\varphi=\tau^{5/6}$, and $\varphi V=\chi\tau\nu+o(\tau)=-\frac32I_0\tau+o(\tau)$ by \eqref{eq:Sx}. Hence $|V|$ has the order of $\tau^{1/6}$. The function $V$ of $a$, $X_5$ and $X_6$ is zero at the limit, and $X_5$, $X_6$ differ from their limits by $O(\tau^{1/2})$. We move $(a,b)$ into the slice by scalings of $a$ and of $b$ with factors close to $1$. They multiply $V$ and the derivative of $u_Q$ by factors close to $1$. Hence the distance $\delta$ of $(a,b)$ from its limit is at least of the order of $\tau^{1/6}$. On the other hand the derivative of $u_Q$ under the condition is $O(\varphi)=O(\tau^{5/6})$ at this point, also after a displacement of the size $O(\tau)$ to a point with $\sum m_ka_k=0$. Therefore it is $O(\delta^5)$, which is (b).

\emph{The case $p=\frac45$, $c\ne0$.} Now $\varepsilon$ and $|x|$ have the order of $\tau^{2/5}$ and $I$ that of $\tau^{4/5}$ or less. The second relation of \eqref{eq:twosums} gives $S=0$, and then the first one $V\to0$. (If $c=0$, then $x=o(\varepsilon)$, and the first relation gives $V\to0$.) With the notation of \eqref{eq:outer94} the sum of the $Y$-equations of $5$ and $6$ is $m_5Y_5+m_6Y_6=-m_4\alpha^3Y_4'$, so $S=(m_4\alpha^3-M_Q)Y_4'$. If $m_4\alpha^3=M_Q$, then $P_{56}^3=1/M$, and the energy is
\[
E_B=P_{56}\bigl(m_5m_6+m_4\alpha(m_5+\zeta m_6)\bigr)=P_{56}\,\frac{M\,m_5m_6}{m_5+m_6},
\]
so $M|E_B|^3=\bigl(m_5m_6+M_Qm_5m_6/(m_5+m_6)\bigr)^3<\sigma^3$, in contradiction to \eqref{eq:hoelder}. So $Y_4'=0$. Then $m_5Y_5+m_6Y_6=0$ and $m_5X_5+m_6X_6=0$, hence $m_5^2X_5Y_5=m_6^2X_6Y_6$, while $X_6Y_6=\zeta X_5Y_5$ by the distance equations. It follows that $\zeta=1$, $m_5=m_6$, $\alpha=\pm2$, and $E_B^3=\frac12m_5^3(m_5\pm4m_4)^2$. Put $\mu=m_4/m_5$ and $n=(m_1+m_2+m_3)/m_5$. By \eqref{eq:hoelder}
\[
\bigl(1+2\mu+n(2+\mu)\bigr)^3<\tfrac12(2+\mu+n)(1\pm4\mu)^2 .
\]
For the lower sign this is false, as one sees by comparing coefficients. For the upper sign we subtract $(1+2\mu)^3$ and use $\bigl(1+2\mu+n(2+\mu)\bigr)^3\ge(1+2\mu)^3+3(1+2\mu)^2(2+\mu)\,n$. The result is $n\bigl(\frac{11}2+23\mu+28\mu^2+12\mu^3\bigr)<\frac52\mu+8\mu^2$, and hence $11n<5\mu$.
\end{proof}

\begin{proposition}\cert\label{prop:sixtysix}
No end of a positive curve with $\ell(x(P))\le0$ has diagram $66$. For the solutions of \eqref{eq:sixtysix} with positive masses and $c\ne0$:
\begin{enumerate}[label=\textup{(\alph*)}]
\item If $I_0=0$, then \eqref{eq:T1shared} does not hold for any $\rho>0$.
\item The kernel of the second derivative of $u_Q$ under the condition has at most one dimension beyond the scalings. If there is a further vector $v$, the coefficients of the orders three, four and five, in the function of one variable that is left after the elimination of the other directions, do not all vanish.
\item If $11(m_1+m_2+m_3)<5m_4$, then \eqref{eq:T1shared} does not hold for $\rho=1$.
\end{enumerate}
\end{proposition}

The proof consists of covers and, at some special solutions, of algebra.

If $c=0$, the forces inside $Q$ cancel in both colours. Such solutions with positive masses exist, for instance on a line. For them we use the second derivative $\mathcal H$ of $u_Q$ in all six coordinates, without the condition.

\begin{proposition}\cert\label{prop:balancedfour}
For the solutions of \eqref{eq:sixtysix} with positive masses and $c=0$ the following holds.
\begin{enumerate}[label=\textup{(\alph*)}]
\item $I_0\ne0$.
\item The kernel of $\mathcal H$ consists of the scalings.
\item Let $\mathcal Hw=(m_1,m_2,m_3;0,0,0)$, and let $w_1,w_2,w_3$ be the components of $w$ along $X_1,X_2,X_3$. If $\sum_km_kw_k=0$, then the four bodies lie on a line and \eqref{eq:T1shared} holds for no $\rho>0$, or $m_1=m_2=m_3=\sqrt3\,m_4$ and $1,2,3$ form an equilateral triangle with body $4$ at its centre.
\end{enumerate}
\end{proposition}

If $Y$ is a multiple of $X$, the proof is elementary. It is given in Appendix~\ref{sec:appline}. If $X$, $Y$ and $(1,1,1,1)$ are linearly independent, then the matrix $L$ with $(Lv)_k=\sum_lm_km_lP_{kl}^3(v_k-v_l)$ annihilates all three of them. So it has rank one, and the three products $P_{12}^3P_{34}^3$, $P_{13}^3P_{24}^3$ and $P_{14}^3P_{23}^3$ are equal. Then $(X_1-X_2)(X_3-X_4)(Y_1-Y_2)(Y_3-Y_4)$ and the two similar products are equal up to third roots of unity, and the cross ratio of $X_1,\dots,X_4$ takes one of finitely many values. For these the statement is proved by elimination.\cert

The proposition excludes the ends with $c=0$ as follows. We use the notation of the proof of Theorem~\ref{thm:sixtysix}. Since $c=0$, the multiplier $\chi$ tends to zero, and $Q$ answers to it at first order by a multiple of the vector $w$ in (c). The condition on the centre of mass then leaves only the triangle in (c), and for the triangle the terms of second order contradict the relation for $V$. Relation \eqref{eq:Sx} holds for $p\le\frac45$. Indeed, for $p=\frac45$ we have $x=o(\varepsilon)$, and $A_{20}\to0$, because by \eqref{eq:T1shared} the forces on $5$ and $6$ are proportional to their masses, and $B$ answers by a common shift of its near coordinates. Since $I_0\ne0$, we get $S\ne0$, and $|x|$ has the order of $\tau^p$. Hence $|\chi|$ has the order of $\tau^{3p-2}$, and $p>\frac23$. The point $(a,b)$ is critical for
\[
u_Q+\tfrac12\chi\sum m_ka_k+\tfrac12\tau^{\frac32p}\sum m_ka_kb_k+\tau^{1-\frac p4}\bigl(V+O(\varepsilon^2)\bigr),\qquad\text{and}\quad\sum m_ka_k=\tau^{2-\frac32p}\nu .
\]
For $\frac23<p\le\frac45$ the exponents $\frac32p$, $1-\frac p4$ and $2-\frac32p$ are at least $2(3p-2)$. By (b) the displacement of $(a,b)$ from the limit is $-\frac12\chi w+O(\chi^2)$, up to scalings, with $w$ as in (c), and $-\frac12\chi\sum m_kw_k=\sum m_ka_k+O(\chi^2)=O(\chi^2)$. So $\sum m_kw_k=0$, and by (c) and \eqref{eq:T1shared} we are in the case of the triangle. There $w_k$ is proportional to $Y_k$, and the other three components of $w$ are zero, up to scalings. So $\sum_kw_kY_k=0$. Also $dV(w)=0$, because $\sum_kw_k=0$ and by \eqref{eq:T1shared} the numbers $X_k^{-3/2}$, which occur in $dV$, are equal. The equation for the displacement, applied to $w$, gives
\[
\sum m_ka_k=-\tfrac18\chi^2D^3u_Q(w,w,w)+o(\chi^2),
\]
and $D^3u_Q(w,w,w)=-80/m_1$ if we scale the triangle such that $X_k=\eta^k$ and $Y_k=\eta^{-k}$. Since $\nu$ is bounded, this is possible only for $p=\frac45$. But in this case $V=O(\chi^2)$ on the arc. For the displacement of $(a,b)$ this follows from $dV(w)=0$. The coordinates $X_5$, $X_6$ move by $O(\varepsilon)$, and the derivatives of $V$ with respect to them are zero at the limit, since for the triangle \eqref{eq:T1shared} holds only with equal signs. The relation $\varepsilon\,\partial_\varepsilon\Psi=x\nu+O(\tau^{2-\frac p2})$, multiplied by $\tau^{\frac p2}$, now says that $\chi\sum m_ka_k=O(\chi^4)$, a contradiction.
\section{How a case is closed by computing}\label{sec:computing}

Most of the statements marked with $\dagger$ in Sections~\ref{sec:triangles} to~\ref{sec:shared} have the same form. In this section we describe this form, the way in which such a statement is reduced to finitely many inequalities between integers, and the list of the cases.

\subsection{The form of the statements}\label{ss:form}
There is a set $\mathcal B$ of parameters, for most cases a set of ratios of masses of dimension two or three, and a system
\begin{equation}\label{eq:system}
G(p,v)=0,\qquad p\in\mathcal B,\ v\in\C^n,
\end{equation}
of polynomial equations. In fourteen of the \NumCases{} cases of Table~\ref{tab:cases}, which take nearly all of the time, the unknowns are the solutions of one of two systems for four bodies: the equations \eqref{eq:core} of a complex central configuration in diagram~$88$, and the equations \eqref{eq:KC}, in which one body lies at the centre of mass in the far coordinate, in the diagrams $94$ and $29$, with \eqref{eq:sixtysix} as their variant in diagram~$66$. They are often used in a reduced form, as the block equations of \S\ref{ss:block} or as the equations for $d_k$ and $R_{kl}$ from Lemma~\ref{lem:dziobek}. Over a general point $p$ the system has finitely many solutions. The claim is that \emph{for every $p\in\mathcal B$ and every solution $v$ of \eqref{eq:system} one of finitely many explicit numbers $T_1(p,v),T_2(p,v),\dots$ has a certain property}, for instance that $m_4/m_1$ is not real, that it is negative, that $c_2\ne0$, or that $ME^3<\sigma^3$. Each of these properties is open, so it can be verified on small sets by estimates.

\subsection{Tubes with one solution}\label{ss:tubes}
We cover $\mathcal B$ by boxes. Let $\mathcal B_0$ be one of them. Near a simple solution over the centre of $\mathcal B_0$ the solutions over $\mathcal B_0$ form a sheet. A computer program finds a polynomial $v_0(p)$ that approximates it, and an approximate inverse $\Lambda$ of the Jacobian $\partial G/\partial v$ at the centre. These data are only proposals. The proof is the following estimate.

\begin{lemma}\label{lem:tube}
Let $r>0$, let $v_0:\mathcal B_0\to\C^n$ be continuous, and let $\Lambda$ be an invertible matrix. Suppose that, in a norm on $\C^n$ and the corresponding norm of matrices,
\[
\bigl\|\Lambda\,G(p,v_0(p))\bigr\|\le\eta,\qquad\Bigl\|1-\Lambda\,\frac{\partial G}{\partial v}(p,v)\Bigr\|\le\kappa<1\qquad\text{for }p\in \mathcal B_0,\ \|v-v_0(p)\|\le r,
\]
and $\eta+\kappa r<r$. Then for every $p\in \mathcal B_0$ there is exactly one solution $v(p)$ of \eqref{eq:system} with $\|v(p)-v_0(p)\|\le r$, and it depends continuously on $p$.
\end{lemma}

\begin{proof}
The map $f(v)=v-\Lambda G(p,v)$ has the derivative $1-\Lambda\,\partial G/\partial v$. It is a contraction with constant $\kappa$ on the ball of radius $r$ around $v_0(p)$, and it maps this ball into its interior, since $\|f(v_0(p))-v_0(p)\|\le\eta<(1-\kappa)r$. Its fixed points are the solutions. The fixed point of a contraction that depends continuously on $p$ is continuous in $p$.
\end{proof}

\begin{example}\label{ex:tube}
We show one check with all its numbers. For equal signs the polynomial in the proof of Lemma~\ref{lem:four} is, with $u=u_2$ and up to a factor,
\[
G(\mu_2,\mu_3,u)=(u^2+\mu_2)(1+\mu_2u)^2+\mu_3^3u^2 .
\]
Let $\mathcal B_0$ be the box $|\mu_2-\frac12|\le\frac1{100}$, $|\mu_3-\frac13|\le\frac1{100}$, and take
\[
v_0=-0.01+0.7\,i,\qquad\Lambda=-0.4-0.5\,i,\qquad r=0.05 .
\]
The triangle inequality, applied at the centre of the box, gives $|\Lambda G(\mu_2,\mu_3,v_0)|\le0.013=\eta$ on $\mathcal B_0$ and $|1-\Lambda\,\partial G/\partial u|\le0.2=\kappa$ for $|u-v_0|\le r$, and $\eta+\kappa r=0.023<r$. So for every point of the box there is exactly one root $u_2$ with $|u_2-v_0|\le0.05$. All numbers in this example are fractions with small denominators, so the two bounds can be verified with integers. The complex conjugate disk contains a second root. The other two roots are enclosed in the same way, if $v_0$ is a linear function of $\mu_2$ and $\mu_3$ instead of a constant. Then all four pairs of Lemma~\ref{lem:four} are known over $\mathcal B_0$.
\end{example}

Lemma~\ref{lem:tube} is the method of Krawczyk \cite{Kra69,Moo77} with parameters. For central configurations with fixed masses it was used in \cite{MZ19}. We call the set $\{(p,v):\|v-v_0(p)\|\le r\}$ a \emph{tube}. Inside a tube the numbers $T_j(p,v)$ are estimated by Taylor's formula, with an explicit bound for the remainder.

\subsection{Why the solutions found are all solutions}\label{ss:complete}
For the block equations of the diagrams $29$ and $94$ the number of solutions is bounded in advance by Theorem~\ref{thm:onetwenty}. Then it is enough to find that many.

\begin{lemma}\label{lem:rigid}
Suppose that \eqref{eq:system} has at most $N$ solutions for every $p$ in a connected set $\mathcal B_0$, and that there are $N$ tubes over $\mathcal B_0$ as in Lemma~\ref{lem:tube}. If at one point of $\mathcal B_0$ the solutions in different tubes are different, then the tubes contain all solutions over $\mathcal B_0$.
\end{lemma}

\begin{proof}
Let $v_i(p)$ and $v_j(p)$ be the solutions in two of the tubes. The set of $p\in \mathcal B_0$ with $v_i(p)=v_j(p)$ is closed. It is also open: if $v_i(p_1)=v_j(p_1)$, this point lies in the interior of the tube of $v_i$, so for $p$ near $p_1$ the solution $v_j(p)$ lies in this tube as well, and it is equal to the only solution there. Therefore the two solutions are different everywhere or nowhere. Hence over each point there are $N$ different solutions in the tubes, and there are no others.
\end{proof}

So for each point of $\mathcal B$, each choice of signs and each of the at most four pairs of Lemma~\ref{lem:four}, it is enough to enclose $120$ different solutions of the block equations, or $108$ for equal signs, apart from the places described in \S\ref{ss:edges}. Here two solutions that differ by the common sign count once: the lemma is applied to the solutions in which this sign is fixed on each tube, and different tubes must not contain solutions that differ by the sign.

Where no such bound is used, there are two other ways. In the first one the space of the unknowns is itself covered by boxes. Each box either contains no solution, because some equation of \eqref{eq:system} is not zero on it, or one of the tests holds on the whole box. This is possible where the unknowns run over a compact set of small dimension, for example for case~(I) of diagram~$88$, where they are the shapes of diameter one. In the second one all solutions over some points of $\mathcal B$ are enclosed in this way, and then one goes from these points to all others along paths.

\begin{lemma}\label{lem:path}
Let $G(s,v)=0$ be a system of $n$ equations for $v\in\C^n$ that are polynomials in $s$ and $v$, and let $N$ be the set of its solutions $(s,v)$ with $0\le s\le1$. Let $\mathcal T\subset[0,1]\times\C^n$ be a closed set such that every point of $N\cap\mathcal T$ is an interior point of $\mathcal T$ relative to $[0,1]\times\C^n$. If $\mathcal T$ contains all solutions with $s=0$, and if $N\setminus\mathcal T$ is bounded, then $N\subset\mathcal T$.
\end{lemma}

\begin{proof}
Since $N\cap\mathcal T$ is open in $N$, the set $N'=N\setminus\mathcal T$ is closed, and it is compact. Suppose that it is not empty, and let $s_0$ be the least value of $s$ on $N'$. Then $s_0>0$. The points of $N'$ over $s_0$ form a bounded set that is open and closed in the algebraic set $\{v:G(s_0,v)=0\}$, so it is a union of connected components of this set. Each of these components is again an algebraic set, and a bounded algebraic set in $\C^n$ is finite. Hence there are finitely many points of $N'$ over $s_0$. Let $v'$ be one of them. It is an isolated solution of $n$ equations for $n$ unknowns, so for $s<s_0$ close to $s_0$ there is a solution $(s,v)$ close to $(s_0,v')$. It does not lie in the closed set $\mathcal T$. This contradicts the choice of $s_0$.
\end{proof}

Here $\mathcal T$ is a union of tubes, or of the sets of \S\ref{ss:edges}, and near the places where some solutions tend to infinity other coordinates are used. Table~\ref{tab:cases} says for each case in which of the three ways all solutions are known: by a count, by a cover of the unknowns, or by paths. For the type (C) of diagram~$7$ and for case (a) of diagram~$94$ the count is the degree of one polynomial.

\begin{example}\label{ex:480}
As an illustration we take one point of $\mathcal B$ and compute all solutions in floating-point arithmetic. Let $m_2/m_1=\frac12$, $m_3/m_1=\frac13$ and $\rho=\frac12$. Up to complex conjugation there are four choices of signs, $(s_1,s_2,s_3)=(1,1,1)$, $(1,1,-1)$, $(1,-1,1)$ and $(-1,1,1)$. For each of them the polynomial of Lemma~\ref{lem:four} has four different roots $u_2$. For each root the elimination of $f$ from \eqref{eq:cubic} and $F=0$ gives a polynomial of degree $120$ in $e$. For equal signs it has the root $u_2$ of multiplicity $12$, which gives no solution, and $108$ simple roots. In the other cases it has $120$ simple roots. Each simple root gives one solution of the block equations up to the common sign. So the bounds of Theorem~\ref{thm:onetwenty} are attained, and there are $4\cdot108+12\cdot120=1{,}872$ solutions.

Each solution gives two values of $m_4/m_1$, one for each sign. None of these $3{,}744$ numbers is real and positive. The one with positive real part that is closest to the real axis, relative to its size, is $0.018273+0.000016i$. So at this point diagram~$94$ is excluded by the first test, whatever $m_4$ is, and the same is true for diagram~$29$ with $\lambda=2^{1/3}$. In a small box around the point the same conclusion would follow from $1{,}872$ tubes.
\end{example}

\subsection{Double solutions and edges of the mass space}\label{ss:edges}
The number of solutions is counted with multiplicity, and along a hypersurface of $\mathcal B$ two solutions can meet. There the Jacobian is singular, and Lemma~\ref{lem:tube} does not apply. In a neighbourhood of such a point we take out the quadratic equation that the two solutions satisfy, solve the other equations as before, and work with the two solutions together: the tests are symmetric functions of them or are verified for both roots. The set that contains them is disjoint from the tubes, holds exactly two solutions counted with multiplicity over every point, and replaces two tubes in the count. This is allowed because the bound of Theorem~\ref{thm:onetwenty} holds for solutions counted with multiplicity.

Solutions can also tend to infinity inside $\mathcal B$. For the block equations the proof of Theorem~\ref{thm:onetwenty} shows where this happens: over hypersurfaces on which the curves \eqref{eq:cubic} and $F=0$ also meet at infinity, or at a point with $e=0$ or $f=0$, which gives no solution. One of them is $\mu_2^2x_3^4=\mu_3^2x_2^4$. Over such a hypersurface there are at most $116$ solutions, or $104$ for equal signs, and near it the solutions that run away are enclosed in other coordinates, in which they stay bounded.

The same happens where two of the numbers $1,x_2,x_3$ come together. For equal signs this does not occur. If $s_3$ is the odd sign, it occurs on curves inside $\mathcal B$. For $\rho<1$ one of the pairs of Lemma~\ref{lem:four} has $x_3=1$ at the masses
\[
m_1:m_2:m_3=(1-\rho^2):2\rho^{2/3}:(1+\rho^2),
\]
and one has $x_2=x_3$ if $m_1$ and $m_2$ are exchanged. (For $\rho>1$ replace $\rho$ by $1/\rho$.) For $\rho=1$ one of the pairs has $x_2=1$ if $m_3=m_1+m_2$ (then it is a double one) or $m_3^3=(m_1+m_2)(m_1-m_2)^2$. On such a curve this pair belongs to no end, because $X_1,X_2,X_3$ are different at an end. When a point of $\mathcal B$ moves to the curve, none of the $120$ solutions over this pair stays, since \eqref{eq:dist} has no solution there. The limit of the equation $F=0$ in the proof of Theorem~\ref{thm:onetwenty} shows what they do. For $96$ of them $e$ and $f$ converge, and one or two of the $\delta_{kl}$ tend to infinity. For the other $24$ solutions $e$ or $f$ tends to $0$ or to infinity. They are enclosed in other coordinates as well.

At $m_1=m_2=m_3$ and equal signs the polynomial of Lemma~\ref{lem:four} is a square. The four pairs come together two by two, and on the sheets on which $e^3$ tends to $1$ the mass $m_4$ is not determined in the limit. This point needs coordinates of its own.

The set $\mathcal B$ is not compact, because ratios of masses can tend to $0$ or $\infty$. When $m_3/m_1\to0$, for instance, some of the solutions tend to infinity or to a collision. Each of them follows a power law, $v\sim\epsilon^{a}v^*$ with a rational exponent $a$ in a small quantity $\epsilon$. After the substitution of these powers the system extends to $\epsilon=0$, and the solutions with $\epsilon=0$ are those of a smaller problem, such as that of a light body in the field of the others. The boxes of the cover are then closed at the edge, and the same estimates apply. The symmetries of the problem, renamings of the bodies, the exchange of $5$ and $6$ and complex conjugation, restrict $\mathcal B$ to a fundamental domain such as $m_1\ge m_2\ge m_3$, $m_5\le m_6$.

\subsection{Exact arithmetic}\label{ss:exact}
All estimates are carried out with integers. A real number is replaced by an interval $[a2^{-k},b2^{-k}]$ with integers $a,b$ and a fixed $k$, a complex number by a disk or a rectangle, and a function on a box by a polynomial with such coefficients and a bound for the remainder. The rules for sums, products and remainders are theorems. So each hypothesis of Lemma~\ref{lem:tube}, and each test, becomes a finite set of inequalities between integers. No rounding of floating-point numbers is involved, and the programs that propose the boxes, the polynomials $v_0$ and the matrices $\Lambda$ do not belong to the proof.

\subsection{The cases}\label{ss:cases}
Table~\ref{tab:cases} lists the statements that are proved by covers of this kind. The last two columns say how large the computation is: the number of files of the formal proof (Section~\ref{sec:formal}) that belong to the line, and their share in the processor time of a complete check of the proof, estimated from a random sample, with one standard error. Outside this table there are only the enumeration of the diagrams and cells, the certificates of \S\ref{ss:short}, and the elimination in the proof of Proposition~\ref{prop:twenty}. The other statements with $\dagger$ have proofs without a cover, which are too long to be printed. They are the reasons of \S\ref{ss:others}, except for seven cells, the reduction to three types in Proposition~\ref{prop:seven}, the collinear shapes with $P_{kl}>0$ in \S\ref{ss:eightyeight}, the case $e^3=f^3=1$ in \S\ref{ss:block}, the case $e^3\ne1$ in \S\ref{ss:threeequal}, the shapes with $Y=\kappa X$ in Remark~\ref{rem:follow}, and Proposition~\ref{prop:balancedfour} if $Y$ is not a multiple of $X$.

\begin{table}[p]
\centering\footnotesize
\begin{tabular}{@{}>{\raggedright\arraybackslash}p{0.17\linewidth}>{\raggedright\arraybackslash}p{0.19\linewidth}c>{\centering\arraybackslash}p{0.085\linewidth}>{\raggedright\arraybackslash}p{0.215\linewidth}rr@{}}
\toprule
diagram, case & what is shown & free & solutions & relations used & \multicolumn{2}{c@{}}{size}\\
\cmidrule(l){6-7}
 & & & & & files & time\\
 & & & & & (mill.) & (\%)\\
\midrule
seven cells of $30$, $101$, $102$, $117$ & no end & $\le2$ & cover & the next orders, \eqref{eq:hoelder} & \FilesOth & $<0.5$ \\
$7$ (C) & no end & $1$ & count & the next two orders & \FilesSEc & $<0.5$ \\
$47$ & no end & $3$ & cover & two or three orders of $U=E$ & \FilesFS & $<0.5$ \\ \addlinespace
$98$ (a), (b), (d) & no end & $2$, $3$ & cover & orders one to three, \eqref{eq:hoelder} & \FilesNE & $<0.5$ \\ \addlinespace
$88$ (I), $P_{kl}>0$ & no end & $3$ & cover & orders one to three, \eqref{eq:hoelder}; for the square order four & \FilesEEIp & \ShareEEIp \\
$88$ (I), some $P_{kl}<0$ & no end & $3$ & cover & orders one to three, \eqref{eq:hoelder}; on a few curves order four, near one point order five & \FilesEEIs & \ShareEEIs \\
$88$ (II) & no end & $3$ & cover & orders one, two, four, \eqref{eq:polygon}, \eqref{eq:hoelder} & \FilesEEII & \ShareEEII \\
$88$ (III), $X$ a kite & $Y$ is a kite & $2$ & paths & \eqref{eq:eff}, \eqref{eq:sharper} & \FilesEEIIIx & \ShareEEIIIx \\
$88$ (III), $X$, $Y$ kites & no end & $2$ & cover & orders one to three, once order four, \eqref{eq:hoelder} & \FilesEEIIIk & \ShareEEIIIk \\
$88$ (IV) & no end & $3$ & paths & \eqref{eq:eff}, \eqref{eq:sharper}, else orders one to three & \FilesEEIV & \ShareEEIV \\ \addlinespace
$94$, three equal masses & no end & $3$ & count; cover & orders one to three, in one case six & \FilesNFe & \ShareNFe \\
$94$ (a), (b) & no end & $1$ & count; paths & orders one and two in (a); $m_1,\dots,m_4>0$ in (b) & \FilesNFd & \ShareNFd \\
$94$ (c) & no end & $3$ & count & orders one and two, $m_4>0$, \eqref{eq:hoelder} & \FilesNFz & \ShareNFz \\
$94$ (d) & no end & $3$ & count & orders one to three, $m_4>0$, \eqref{eq:hoelder} & \FilesNFn & \ShareNFn \\ \addlinespace
$29$ (a) & $q_0$ not degenerate, or as in Prop.~\ref{prop:twentynine} & $2$ & count & order one, $m_4>0$, \eqref{eq:hoelder} & \FilesTNa & \ShareTNa \\
$29$ (b) & no $v$ with vanishing cubic form & $3$ & cover & order one, $m_4>0$, \eqref{eq:hoelder} & \FilesTNb & \ShareTNb \\
$29$ (c) & none of (i), (ii), (iii) of Thm.~\ref{thm:tight}(d) & $3$ & count; cover & order one, $S=0$, $m_4>0$, \eqref{eq:hoelder} & \FilesTNc & \ShareTNc \\ \addlinespace
$66$ (a), (b), (c) & as in Prop.~\ref{prop:sixtysix} & $2$ & paths; cover in (c) & order one; orders three to five of $u_Q$ & \FilesSS & \ShareSS \\
not needed here & type (B) of diagram~$7$ & & & & \FilesFol & \ShareFol \\
\bottomrule
\end{tabular}

\smallskip
\caption{The cases that are closed by covers of the parameter space (the cell of diagram $30$ by an elimination). ``Free'' is the number of real parameters, mostly ratios of masses, over which the cover runs. The other masses come out of the equations, or they are tested for all their values at once, or they do not enter. ``Solutions'' says how all solutions are known (\S\ref{ss:complete}); in the cell of diagram $101$ they are given by explicit roots. The last line contains computations of the formal proof that this paper does not need.}\label{tab:cases}
\end{table}

The two large cases of diagram~$94$ take more than half of the time.
\section{Proof of the theorem}\label{sec:proof}

\begin{proof}[Proof of Theorem~\ref{thm:main}]
Suppose that for some positive masses $m_1,\dots,m_6$ there are infinitely many central configurations in the plane, no two of them similar. By Proposition~\ref{prop:curve} the variety $V_m$ contains a positive curve $C$. By Propositions~\ref{prop:balance} and~\ref{prop:twenty} it has an end $P$ with $\ell(x(P))\le0$ whose type is not one of the types $T(a,b;c)$.

The diagram of $P$ is one of the \NumClasses{} diagrams of Proposition~\ref{prop:enum}, after a relabelling of the bodies and possibly an exchange of $z$ and $w$, and by Proposition~\ref{prop:cells} the exponents at $P$ lie in one of the \NumCells{} cells of the list. Proposition~\ref{prop:short} excludes \NumShort{} of them. The remaining \NumLeft{} cells are those of Table~\ref{tab:left}. The cells of the diagrams $98$ and $88$ are excluded by Propositions~\ref{prop:ninetyeight} and~\ref{prop:eightyeight}, those of the diagrams $94$, $29$ and $66$ by Propositions~\ref{prop:ninetyfour}, \ref{prop:twentynine}, \ref{prop:sixtysix} and~\ref{prop:balancedfour}. The cells of the diagrams $7$ and $11$ are excluded by Proposition~\ref{prop:seven} and Lemma~\ref{lem:eleven}, those of diagram~$47$ by Proposition~\ref{prop:fortyseven}, and those of the other diagrams in \S\ref{ss:others}. In the nine cells of diagram~$58$ the type of $P$ would be one of the $T(a,b;c)$. So $P$ does not exist, a contradiction.
\end{proof}

\begin{proof}[Proof of Corollary~\ref{cor:bound}]
As in \cite{Kuz77} we use a theorem of Milnor, but with equations of degree at most four. Let $W\subset\R^{27}$ be the set of the real solutions $(x,y,p)$ of the equations \eqref{eq:sys} with $z_k=x_k+iy_k$, $w_k=x_k-iy_k$ and $y_1=y_2$. The three linear equations $\sum m_kx_k=\sum m_ky_k=0$ and $y_1=y_2$ are independent and hold on $W$, so $W$ is an algebraic set in a space $\R^{24}$, given by equations of degree at most four. By \cite[Theorem~2]{Mil64} it has at most $4\cdot7^{23}$ connected components. No $p_{kl}$ vanishes on $W$, so the points with $p_{kl}>0$ for all pairs form a union of components. These points are the central configurations with $\lambda=1$, centre of mass $0$ and $q_1-q_2$ real, and by Theorem~\ref{thm:main} there are finitely many of them. So each of them is a component. A class of central configurations that do not lie on a line contains four of these points, $q$, $-q$ and their mirror images. By a theorem of Moulton \cite{Mou10} there are $6!/2=360$ classes on a line, each with two points. If $n$ is the number of the other classes, then $4n+720\le4\cdot7^{23}$, and the number of all classes is $n+360\le7^{23}+180$.
\end{proof}

The positivity of the masses is used at many places. For five bodies it cannot be dropped: Roberts \cite{Rob99} found a curve of relative equilibria with masses $1,1,1,1,-\frac14$. The reality of the configurations is used only through Proposition~\ref{prop:curve}. For five bodies with masses $4,4,4,4,1$ the system corresponding to \eqref{eq:sys} has a curve of complex solutions \cite[pp.~543, 583]{AK12}.
\section{The formal proof}\label{sec:formal}

Lean \cite{dMU21} is a language in which definitions, statements and proofs are written, together with a program that checks them. Its \emph{kernel}, a small part of the program, verifies every step of a proof, down to the axioms. \emph{Mathlib} \cite{mathlib20} is the library of mathematics written in Lean. A long proof is divided into files. A file can use, or \emph{import}, theorems of other files. When Lean compiles it, the kernel checks the proofs in it and takes the imported theorems as given. So a theorem is proved if its file and all files below it, that is, all that it imports directly or through others, have been checked, each of them over the others in their present form.

A complete proof of Theorem~\ref{thm:main}, including what it needs of the statements marked with $\dagger$, is formalized in Lean~4 (version \LeanVersion{}, with Mathlib, version \MathlibVersion{}). In Lean the main theorem, \texttt{\TheoremName}, says that for all masses $m:\{0,\dots,5\}\to\R$ with positive values there is a finite set of configurations such that each central configuration $q:\{0,\dots,5\}\to\C$ is similar to one of them. Here central configurations are defined by \eqref{eq:cc}, and similar means equal up to translation, rotation, change of scale and reflection. The inequalities between integers of \S\ref{ss:exact} are evaluated by the kernel. Compiled evaluation (\lean{native_decide}) is not used. The general statements of Propositions~\ref{prop:second} and~\ref{prop:degenerate} and of Theorems~\ref{thm:orders}, \ref{thm:tight} and~\ref{thm:sixtysix} are proved in this paper; the formal proof derives the relations that it needs case by case. Corollary~\ref{cor:bound} is not part of it.

\emph{What has been checked, and by whom.} The proof consists of \NumFiles{} files, the file of the main theorem among them, of \NumTB{} terabytes in compiled form. Most of them are boxes of the covers of Section~\ref{sec:computing}. Table~\ref{tab:checks} says what was checked. By the rule above the proof is complete if two{} things are true that rest on the author and not on Lean: that the calculations, which the second pass took as stated, were carried out as the records of the first runs say, and that the files fit together, as the programs of the author found.{}
{}
All checks were made with the author's own programs, apart from Lean and \lean{nanoda}.

\begin{table}[ht]
\centering\small
\begin{tabular}{@{}>{\raggedright\arraybackslash}p{0.40\linewidth}>{\raggedright\arraybackslash}p{0.17\linewidth}>{\raggedright\arraybackslash}p{0.36\linewidth}@{}}
\toprule
what & by whom & how much\\
\midrule
each file with all its calculations, when it was compiled or in a later run & Lean's kernel & all files but \NumPacked{}, which were assembled by a program from about five million files that the kernel had accepted, with every definition, statement and proof unchanged\\ \addlinespace
each step of logic once more, over exactly the files of the published list & Lean's kernel & all files; none was refused\\ \addlinespace
a file with all its calculations once more & Lean's kernel & a random sample of \NumSample{} files; none was refused\\ \addlinespace
the same, by a checker written independently of Lean's & \lean{nanoda} \cite{nanoda} & the \NumFilesNew{} files that were made last, the one with the main theorem among them\NanodaRow; in a second random sample, of \NanodaSample{}, it accepted $2{,}508$, refused none, and gave no answer on one, for which it ran out of memory\\ \addlinespace
a name always stands for the same statement, no reference is circular, no theorem rests on an axiom other than the three of Lean & programs of the author & all files\\
\midrule
the statement of the theorem with its definitions & the reader, with Lean & $3$ files, in minutes\\ \addlinespace
the computations for two of the \NumCases{} cases & the reader, with Lean & $1{,}023$ files, $6.2$ vCPU-hours\\
\bottomrule
\end{tabular}

\smallskip
\caption{What has been checked, and what a reader can check.}\label{tab:checks}
\end{table}

\RestText{}
\RunADate{} the kernel had gone once more, file by file, over every step of logic in all files, and had refused none. For the \NumFilesNew{} files that were made last this pass included every calculation. For the other \NumFilesOld{} it takes closed calculations, that is, equations between finished numerical terms, \NCALC{} in all, as stated; they were carried out by the kernel in the first check of each file (for the \NumPacked{} assembled files, in the check of the files that they were assembled from) and have not all been carried out again.
If one file in \SampleBound{} were refused, \SampleAll{} in all, a sample like the first one in the table would have met one with a probability of $95$ percent; it tests the records and is not a proof. \par \NanodaText

For the main theorem Lean printed its three standard axioms, \lean{propext}, \lean{Classical.choice} and \lean{Quot.sound}. It had then loaded only a part of the files (\NumLoaded{} of \NumFiles), so this alone does not settle the question for the others. The programs of the author settled it for all files. File by file they found no theorem that rests on another axiom, and they found that each name that a file uses is declared in that file or in a file below it. With all files in memory they found that no name stands for two different statements, and that each file comes after all files that it imports. They did not compute the proofs again. These programs read the compiled files. The release contains programs that put the same questions to any set of compiled files, with small examples in which they have to find a fault.{} A small program in the release checks on the lists alone that each import is in the list or belongs to Lean or Mathlib, and that no chain of imports closes. With all files in one memory, read there by a program of the author, Lean's kernel accepted the \NumFilesNew{} files that were made last, the one with the main theorem among them, once more. Lean's own import has never been run over all files at once.

\emph{What a reader can check.} The files that belong to this paper, the \emph{release}, are described under Data availability. They contain the statement of the theorem with all definitions, which can be compared with the definitions of Section~\ref{sec:curves} in minutes, and the complete computations for two of the cases of Table~\ref{tab:cases}: for the kites ($88$ (III), $X$ and $Y$ kites, $620$ files, \KiteHours{} vCPU-hours, that is, hours of one virtual processor) and for case (II) of diagram~$88$ ($403$ files, \InMinkHours{} vCPU-hours). These computations are part of the proof. They start from the leading equations. That an end satisfies these equations is proved in Section~\ref{sec:clusters}. The statement and these computations can be checked with Lean and Mathlib alone. They are a very small part of the whole, as Table~\ref{tab:cases} shows.

\emph{How the whole proof can be rebuilt.} The compiled files are not part of the release. \FilesKept{} The release contains what is needed to rebuild the proof.{} The proof has files of three kinds. \NumLib{} files are definitions, general theorems, the files that put the parts together, and single computations. They are in the release as Lean texts. \NumGen{} files belong to families, and nearly all of them were written by programs. Most of them are boxes of the covers of Section~\ref{sec:computing}, and the file of a box contains the data of the box and the call of a general theorem. For \ShareProg{} percent of these files the release contains the programs that write the texts and the tables that the programs read. For \ShareSearch{} percent it contains programs that write the same statement and search the data for its proof anew. These data can differ from ours, but other files use only the statement. \SearchFailText{} For \ShareBox{} percent it contains programs that make all files of a box anew. Their number and their names can differ from ours. The theorems at the top of the box, the only ones that other files use, have the same names and the same statements. For \ShareText{} percent it contains the Lean texts. \CommandText{} In about \HeadShare{} percent of all texts we changed a comment before the release or, in a small part of them, the path of a data file that Lean reads. Apart from that the texts are as they were. Where we found a wrong copy, the release also contains the right text, except in one case: our compiled file of \texttt{CPZS.CPLQ00000} was made from another version of its text. In the published text the proof of one theorem has other numbers; Lean accepts it, and it gives the same statements. {}A table gives for each family the program and its data or the place of the texts, the number of files, how many of them were made again as a test, and the theorem that uses them. The remaining \NumPacked{} files were assembled by a program from $5{,}089{,}217$ further files. The release contains this program, and for the further files it contains the Lean texts or the programs that write them.

With Lean and Mathlib in the versions named above, and with the options that the release gives for each kind of file, for some files also with a program or a data file that it names, a file can be compiled as soon as the files below it are there. Lean loads all of them. In a random sample of $2{,}000$ files half had at most $263$ files below them, and all but two had fewer than $20{,}000$. So almost every file can be checked by itself, together with what lies below it. The texts, tables and lists of the release take about \GBAll{} gigabytes, and one file with everything below it needs a small part of that: in a random draw of forty files between \GBMin{} and \GBMax{} gigabytes, for half of them less than \GBHalf{}, beside \GBLists{} gigabytes of lists. {}Near the top Lean would need more memory than a usual machine has, for the main theorem several terabytes. We compiled the main theorem over copies of $41$ files in which only the list of imports is shortened, and some other files near the top in the same way; the program that writes such copies is in the release. This concerns only how these files were made. The second pass of the kernel read every file, and every definition and theorem that it uses from other files, from the files of the published list and not from such copies. Lists give for each file its imports, the SHA-256 sum of its Lean text in the release if it has one, and four sums for the compiled file, because we keep the compiled files in another layout than Lean writes them. The first is that of the file as Lean wrote it. The second is that of the file as we keep it, and a program in the release brings a file into this layout. The third is a sum of the content, that is, of the names, the statements and the values (the definitions and the proofs) of all constants. The content is all that the proof needs. In a file with theorems the fourth leaves out the proofs and the definitions on which no statement of the file depends; it is meant for the files whose data are searched anew. About $4$ percent of the files contain a warning of Lean together with the path of the text, and about $1$ percent were compiled under another module name, which Lean writes into the file. Where Lean stores a comment that we changed, our file contains the old one. For nearly all of these files{} only the third and the fourth sum can agree. In rare cases these two can differ, too, for instance because Lean builds the first word of the module name into the names of some instances, or because it stores with a definition a number that depends on how the files below were compiled, while the definition itself is the same.

\ProgTest{} \SearchTestText{} \par \LibTestText{} \par For six of the assembled files we wrote all texts below them from the release alone, \NumSixTexts{} texts, and compared them with ours. The $15{,}591$ texts from which the assembled files are made were the same, byte for byte; of the others \NumSixHeads{} had a changed comment, and the rest were the same, too. For this test the texts were compared, not compiled again. Five small assembled files, which we chose, were also made from Lean texts alone: the texts were compiled, the program put the files together, and all five are the same as ours, byte for byte. \MakeText{} \par We rebuilt one case of Table~\ref{tab:cases} as a whole from the release, the type (C) of diagram~$7$: all \NumCaseFiles{} files up to the theorem that closes the case, \NumCaseLib{} of which belong to no family. Lean accepted all of them. For \NumCaseSame{} of them every definition, statement and proof is the same as ours. For the other \NumCaseOther{} the only difference is a module name under which we first compiled some of the files and which Lean writes into the names of helpers; compiled under that name, they are the same as ours, too. In another test{} we drew \NumDrawn{} files at random from the whole proof. For \NumRebuilt{} of them we compiled the file and everything below it again, from our Lean texts alone, before the comments were changed, \NumRebuiltTotal{} files in all. Lean accepted all of them. The other \NumNotRebuilt{} \WhyNotRebuilt{}. Of the \NumRebuiltTotal{} files, \RebuiltCounts. We drew \NumLot{} files by lot, \NumLotAll{} of them from all files and the others one from each family with a program, and obtained their texts from the release alone, with its programs or out of its packs. \LotCounts{} \par When Lean compiles a file, its kernel checks it. To compile all files would take \HoursRebuild{} vCPU-hours on \HoursMachine{}, estimated from \HoursSample{} files drawn at random{} (standard error \HoursRebuildErr). For \HoursKernelFiles{} of these files the check by the kernel was also timed by itself, and it took \HoursKernel{} percent of their time. On the machines that we used, a complete{} new check of the full proof by Lean's kernel, calculations included, would take about \NumHoursNew{} vCPU-hours, that is, more than $800$ years on one virtual processor (estimated from the first sample in Table~\ref{tab:checks}, whose files were checked one by one, nearly all of them together with the loading of the files below them, on machines in full use; standard error \NumHoursErr{}). A much shorter form of the computations is in preparation.

The formal proof contains a computation that this paper does not need, for the type (B) of diagram~$7$, which is excluded by hand in \S\ref{ss:seven}. The theorem also stands in a longer form of the proof, in which more of the cases, for instance those of Remark~\ref{rem:follow}, have computations of their own.
\appendix
\section{The energy of three bodies}\label{sec:app}

We prove Lemma~\ref{lem:threeenergy}. The quotient $E_A/h(A)$ does not change if all masses are multiplied by the same number, so we may assume that $M(A)=1$. For $i=1,2,3$ let $g_i$ be the product of the masses of the two other bodies, and let $u_i=1/P_{kl}$ for the pair $kl$ of these two bodies. We write $E$ for $E_A$ and $h=h(A)=g_1+g_2+g_3$. If $P_{kl}^3=1$ for the three pairs, then $|E|\le h$. So by Lemma~\ref{lem:three} we may assume that $Y$ is a multiple of $X$, and after a rotation and a scaling that $Y=X$. The three differences $X_2-X_3$, $X_3-X_1$, $X_1-X_2$ are then equal to $\varepsilon_1u_1$, $\varepsilon_2u_2$, $\varepsilon_3u_3$ with $\varepsilon_i=\pm1$. The matrix $L$ in the proof of Lemma~\ref{lem:three} annihilates $(1,1,1)$ and $X$, so it is a multiple of the matrix with the entries $\varepsilon_i\varepsilon_ju_iu_j$. Comparing the entries outside the diagonal we find a number $K$ with
\begin{equation}\label{eq:app1}
g_i(u_i^{-2}-u_i)=\varepsilon_iK,\qquad\sum_i\varepsilon_iu_i=0,\qquad E=\sum_i\frac{g_i}{u_i}=\sum_ig_iu_i^2 .
\end{equation}
The solution is a configuration of Euler if all $u_i$ are positive. We suppose that this is not the case and show that $\re E\le h$. We compare the arguments of the complex numbers in \eqref{eq:app1}.

\emph{Step 1: at least one $\re u_i$ is negative.} The imaginary part of \eqref{eq:app1} is
\begin{equation}\label{eq:app2}
-g_i\Bigl(1+\frac{2\re u_i}{|u_i|^4}\Bigr)\im u_i=\varepsilon_i\im K .
\end{equation}
If $\re u_i\ge0$ for all $i$, the three numbers $\varepsilon_i\im u_i$ are all positive, all negative or all zero. Since their sum is zero, all $u_i$ are real, and hence positive.

\emph{Step 2.} Let $I$ be the set of all $i$ with $\re u_i>0$. If $|u_i|\ge1$ for all $i\in I$, then $\re E=\sum g_i\re(1/u_i)\le\sum_{i\in I}g_i\le h$. Now let $I$ be not empty and $|u_i|\le1$ for all $i\in I$. Let $\rho$ be the smallest of these $|u_i|$, and put $k=\rho(1+\rho)$. Then $(1+k)E=\sum g_i(u_i^2+k/u_i)$, and
\begin{equation}\label{eq:app3}
\re\Bigl(u^2+\frac ku\Bigr)\le1+k\qquad\text{if }\rho\le|u|\le1,\text{ or if }\re u\le0\text{ and }|u|\le1+\rho .
\end{equation}
Indeed, in the first case the left side is at most $|u|^2+k/|u|$, a convex function of $|u|$ that has the value $1+k$ at $|u|=\rho$ and at $|u|=1$. In the second case it is $v^2(2y^2-1)-ky/v$ with $v=|u|$ and $y=|\cos\arg u|$. This is convex in $y$, negative at $y=0$, and at $y=1$ it is $v^2-k/v\le(1+\rho)^2-\rho=1+k$. So $\re E\le h$ if $|u_j|\le1+\rho$ for all $j\notin I$. If $I$ has two elements, this follows from $\sum\varepsilon_iu_i=0$.

Let $I=\{i\}$, and suppose that $|u_j|>1+\rho$ for some $j\ne i$. The third index $l$ satisfies $|u_l|\ge|u_j|-|u_i|>1$. If $\varepsilon_j=\varepsilon_l=-\varepsilon_i$, then $u_i=u_j+u_l$ and $\re u_i\le0$, a contradiction. Otherwise put $c=-u_j$, and $d=-u_l$ if $\varepsilon_j=-\varepsilon_l$ or $d=u_l$ if the three signs are equal. Then $|c-d|=|u_i|=\rho$. Since $|u_j|\ne1$, we have $K\ne0$, and by \eqref{eq:app1} the quotient of $c+c^{-2}$ and $d+d^{-2}$, or of $c+c^{-2}$ and $d-d^{-2}$, is negative. Since $c+c^{-2}=c(1+c^{-3})$, the arguments of $c+c^{-2}$ and $c$ differ by at most $\arcsin|c|^{-3}$, those of $d\pm d^{-2}$ and $d$ by at most $\arcsin|d|^{-3}<\frac\pi2$, and the angle between $c$ and $d$ is at most $\arcsin(\rho/|c|)$. So
\[
\pi<\arcsin\frac1{(1+\rho)^3}+\frac\pi2+\arcsin\frac\rho{1+\rho} .
\]
This is false, because $(1+\rho)^{-6}+\rho^2(1+\rho)^{-2}<1$.

\emph{Step 3.} There remains the case that two of the numbers, $p$ and $q$, have positive real parts, $|p|<1<|q|$, and that the third one is $-c$ with $\re c\ge0$. We write $\varepsilon_p,\varepsilon_q,\varepsilon_c$ and $g_p,g_q,g_c$ for their signs and weights, and put $s=|p|$, $x=|c|$, $\alpha=|\arg c|$. If $\im K=0$, then $p$ and $q$ are real by \eqref{eq:app2}, and so is $c$. In this case \eqref{eq:app1} shows that $\varepsilon_pK$ and $\varepsilon_cK$ are positive and $\varepsilon_qK$ is negative, so $q=p-c\le p$, a contradiction. So $\im K\ne0$, and we may assume that $\im q>0$. Since $p+q=-c$ is impossible, we have $c=p+q$ with three equal signs, or $c=p-q$ with $\varepsilon_c=\varepsilon_p=-\varepsilon_q$, or $c=q-p$ with $\varepsilon_c=\varepsilon_q=-\varepsilon_p$. By \eqref{eq:app2} $\varepsilon_p\im p$ and $\varepsilon_q\im q$ have the same sign, so $|\im c|=|\im p|+|\im q|$ in the three cases. For the number $-c$ the factor in \eqref{eq:app2} is $1-2x^{-3}\cos\alpha$, and a comparison of the signs shows that it is negative, $x^3<2\cos\alpha$. Hence
\[
\im q<x\sin\alpha<(2\cos\alpha\sin^3\alpha)^{1/3}\le\tfrac{\sqrt3}2 .
\]
Since $|q|>1$, it follows that $0<\theta<\frac\pi3$ for $\theta=\arg q$, and $\re q>\frac12$. The number $q-q^{-2}$ has a positive real part, because $\cos\theta\ge\cos2\theta$, and a positive imaginary part. Let $\varphi\in(0,\frac\pi2)$ be its argument. By \eqref{eq:app1} it is the argument of $-\varepsilon_qK$.

(i) Let $c=p+q$. Then $c+c^{-2}$ is a positive multiple of $\varepsilon_cK=\varepsilon_qK$. Its real part is negative, so $x^3\cos\alpha+\cos2\alpha<0$. If $\cos\alpha\le\frac12$, then $x^3<2\cos\alpha\le1$, and if $\cos\alpha>\frac12$, then $x^3<(1-2\cos^2\alpha)/\cos\alpha<1$. But the arguments of $p$ and $q$ lie between $0$ and $\frac\pi2$, so $x^2>|p|^2+|q|^2>1$, a contradiction.

(ii) Let $c=p-q$. Then $c+c^{-2}$ has the argument $\varphi$, and $x^3\cos\alpha+\cos2\alpha>0$. With $x^3<2\cos\alpha$ we get $1+2\cos2\alpha>0$ and $\alpha<\frac\pi3$. On the other hand $\im p<0$, so for $t=\re q>\frac12$ we have $|\im c|>\im q>\sqrt{1-t^2}$ and $\re c=\re p-t<1-t$, and $\tan\alpha>\sqrt{(1+t)/(1-t)}>\sqrt3$, a contradiction.

(iii) Let $c=q-p$. Then $c+c^{-2}$ has the argument $\varphi+\pi$, so $x^3\cos\alpha+\cos2\alpha<0$ and $\alpha>\frac\pi4$. It follows that $-2\cos3\alpha=2\cos\alpha\,(1-2\cos2\alpha)>2\cos\alpha>x^3$ and $|1+c^3|^2=1+x^3(x^3+2\cos3\alpha)<1$. Put $Q(u)=1+u+u^2$. Since $\frac1u-1=(u^{-2}-u)\,u/Q(u)$, \eqref{eq:app1} gives
\[
E-h=\sum_ig_i\Bigl(\frac1{u_i}-1\Bigr)=\frac{g_c}c\Bigl(-(1+c)+(1+c^3)\frac{1-pq}{Q(p)Q(q)}\Bigr).
\]
The real part of $-(1+c)/c$ is $-(x+\cos\alpha)/x$. So it is enough to show that
\begin{equation}\label{eq:app4}
|1-pq|\le(x+\cos\alpha)\,|Q(p)|\,|Q(q)| .
\end{equation}
Let $\beta=|\arg p|$. Since $\im p<0$, the number $p^{-2}-p$ is a sum of two numbers with the arguments $2\beta$ and $\pi-\beta$, and by \eqref{eq:app1} it has the argument $\varphi<\frac\pi2$. So $2\beta\le\varphi$ and $\beta<\frac\pi4$. Hence $\re p^2>0$, and
\[
|Q(p)|\ge|1+p^2|\ge|1-p^2|,\qquad|Q(p)|\ge\re Q(p)\ge1+\frac s{\sqrt2} .
\]
Moreover $|Q(q)|=|q|\,|1+q+q^{-1}|\ge|q|+(1+|q|^2)\cos\theta>2$, and $1-pq=1-p^2-pc$ gives $|1-pq|\le|1-p^2|+sx$. If $\alpha\le\frac\pi3$, then $|1-pq|\le(1+x)|Q(p)|\le2(x+\cos\alpha)|Q(p)|$, and \eqref{eq:app4} holds. If $\alpha>\frac\pi3$, then $c+c^{-2}$ is a sum of two numbers with the arguments $\alpha$ and $2\pi-2\alpha$, which differ by less than $\pi$. So $\varphi+\pi\le2\pi-2\alpha$, and $\beta\le\frac\pi2-\alpha$. With $x\ge|q|-s>1-s$ we get
\[
|1-p^2|\le1-s^2+2s^2\sin\beta\le(1+s)x+2\cos\alpha,\qquad|1-pq|\le(1+2s)x+2\cos\alpha\le2(x+\cos\alpha)|Q(p)|,
\]
and \eqref{eq:app4} holds again. This proves the lemma. \qed
\section{The ends with diagram 11}\label{sec:appeleven}

We prove Lemma~\ref{lem:eleven}. Let $A=\{4,5,6\}$ be the triangle of $z$-strokes and $B=\{1,2,3\}$ the triangle of $w$-strokes, and let $x$ and $y$ be the values of $x_{kl}$ on $A$ and on $B$. They are positive, because a stroke with $x_{kl}=0$ would have a circled body, and less than $1$, because there are no $zw$-edges. By Lemma~\ref{lem:orders}(b) we have $\zeta_{kl}=\zeta_A=3x-2$ and $\omega_{kl}=\omega_A=2-x$ on $A$, and $\zeta_{kl}=\zeta_B=2-y$ and $\omega_{kl}=\omega_B=3y-2$ on $B$. So $\zeta_A<1<\zeta_B$ and $\omega_B<1<\omega_A$.

From now on $k$ is a body of $A$ and $l$ a body of $B$. For every pair $e(Z^{\mathrm f}_{kl})=\zeta_{kl}-3x_{kl}$ and $e(W^{\mathrm f}_{kl})=\omega_{kl}-3x_{kl}$. So a force between bodies with $x_{kl}<0$ has a larger exponent than their distance in the same colour. The forces inside $A$ have the exponents $-2$ in $z$ and $2-4x$ in $w$, and those inside $B$ have $2-4y$ in $z$ and $-2$ in $w$. By Lemma~\ref{lem:orders}(c) there are three possibilities for the position of the triangles in the colour $z$:
\begin{enumerate}[label=($z$\arabic*)]
\item all $\zeta_{kl}$ have the same value $a<\zeta_A$;
\item $\zeta_{kl}=\zeta_A$ for all $k,l$;
\item there is a body $k_0\in A$ with $\zeta_{kl}=\zeta_A$ for $k\ne k_0$ and $\zeta_{k_0l}>\zeta_A$, for all $l$.
\end{enumerate}
In the colour $w$ there are the corresponding possibilities ($w$1), ($w$2) and ($w$3), with $\omega_B$ and a body $l_0\in B$. If we exchange the colours and the two triangles, the diagram stays the same.

\emph{The position} ($z$1). At the exponent $a$ the bodies of $A$ have a common coefficient $Z_A$ in $z$, those of $B$ have a common coefficient $Z_B\ne Z_A$, and $M(A)Z_A+M(B)Z_B=0$. So $Z_A$ and $Z_B$ are not zero. By \eqref{eq:subset} for $S=A$ one of the forces between the triangles has an exponent of at most $a$, that is, $x_{kl}\ge0$ for some pair. In the positions ($w$1) and ($w$2) all nine $x_{kl}$ are equal, and $\ell(x(P))>0$. In the position ($w$3) we may assume that $x_{kl}<0$ for $l\ne l_0$, because otherwise all nine numbers are nonnegative. The $z$-equation of a body $l\ne l_0$ has a left side of exponent $a$, and the forces of $A$ on $l$ have larger exponents. So $2-4y\le a$, and $x_{kl}=\frac12(a+\omega_B)\ge-\frac y2$. One of the numbers $x_{kl_0}$ is nonnegative. If $\omega_{kl_0}$ does not depend on $k$, all three are, and $\ell(x(P))\ge3x+3y-6\cdot\frac y2>0$. Otherwise $\omega_{kl_0}\ge\omega_A$ for all $k$, hence $x_{kl_0}\ge\frac12(a+\omega_A)>-\frac x2$, because $a>-2$, and $\ell(x(P))>3x+3y-3y-x>0$. The position ($w$1) is the same after the exchange.

\emph{The other positions.} Now all $z_j$ have exponents of at least $\zeta_A$ and all $w_j$ have exponents of at least $\omega_B$, for the six bodies $j$. We claim that $x_{kl}\ge0$ for some pair. Suppose that all nine numbers are negative. Then the outer terms $F_k$ of $A$ in \eqref{eq:outer} have exponents of at least $\zeta_A$. By \eqref{eq:virialT} the part of $U$ that belongs to the pairs in $A$ is $U_A=\sum_k(w_k-w_4)F_k$. So it has an exponent of at least $\omega_A+\zeta_A=2x>0$. In the same way $U_B$ has an exponent of at least $2y>0$, and the nine other pairs contribute the exponents $-x_{kl}>0$. This contradicts $U=E$. In the position ($z$2), ($w$2) the nine $x_{kl}$ are equal, so they are nonnegative, and $\ell(x(P))>0$.

\emph{The position} ($z$2), ($w$3). The pairs $kl_0$ are not $z$-strokes, so $\omega_{kl_0}<\omega_A$, and $\omega_{kl_0}=\omega'$ does not depend on $k$. The numbers $x_{kl_0}$ are equal and larger than the other six, so they are nonnegative, and we may assume that $x_{kl}<0$ for $l\ne l_0$. At the exponent $\zeta_A$ let $Z_k$ be the coefficients of the $z_k$ and $Z_B$ the common coefficient of the $z_l$. If $Z_B\ne0$, the $z$-equation of a body $l\ne l_0$ shows as above that $2-4y\le\zeta_A$, that is $3x+4y\ge4$. Then
\[
\ell(x(P))\ge3x+3y+6\cdot\tfrac12(\zeta_A+\omega_B)=3(3x+4y-4)+3x>0 .
\]
If $Z_B=0$, then $\sum_km_kZ_k=0$ and all $Z_k\ne0$. The left side of \eqref{eq:subset} for $S=B$ has an exponent larger than $\zeta_A$, and on the right side the forces of the pairs $kl_0$ have the least exponent $\zeta_A-3x_{kl_0}\le\zeta_A$. So their coefficients cancel, $\sum_km_kP_{kl_0}^3Z_k=0$. Since the $w_{kl_0}$ have a common leading coefficient $W'$, and $P_{kl_0}^2Z_kW'=1$, this says $\sum_km_kP_{kl_0}=0$. On the other hand $A$ is balanced. In the colour $z$ this holds because there are no circles and no other $z$-strokes. In the colour $w$ the forces of $B$ on $A$ have exponents of at least $-\frac12(3\zeta_A+\omega')>-\frac12(3\zeta_A+\omega_A)=2-4x$, and by \eqref{eq:subset} the $w_k$ have exponents larger than $2-4x$, too, because $\omega_A=2-x$. By Lemma~\ref{lem:balanced} and $\sum_km_kZ_k=0$ the numbers $Z_k$ are real multiples $\rho_k$ of one complex number. Since $\sum_km_k\rho_k=0$, one of the $\rho_k$ has another sign than the two others. Up to a common factor $P_{kl_0}$ is real if $\rho_k>0$ and imaginary if $\rho_k<0$. So $\sum_km_kP_{kl_0}\ne0$, a contradiction. The position ($z$3), ($w$2) is the same after the exchange.

\emph{The position} ($z$3), ($w$3). For $l\ne l_0$ the pair $k_0l$ is not a $w$-stroke, and for $k\ne k_0$ the pair $kl_0$ is not a $z$-stroke. This gives $\zeta_{k_0l}<\zeta_B$ and $\omega_{kl_0}<\omega_A$, so $\zeta_{k_0l}=\zeta'$ and $\omega_{kl_0}=\omega'$ do not depend on $l$ and $k$. The largest of the nine $x_{kl}$ is $x_{k_0l_0}$, so $s=\zeta'+\omega'=2x_{k_0l_0}\ge0$. Among the nine forces in the colour $w$ the one of $k_0l_0$ alone has the least exponent $g=-\frac12(3\zeta'+\omega')$. By \eqref{eq:subset} this is the exponent of the centre of mass of $A$ in $w$. So if $g<\omega_A$, the outer term $G_k$ has the exponent $g$ for $k\ne k_0$. Since $G_k$ is a sum of forces inside $A$, and $\omega_A>2-4x$, it follows that $g\ge2-4x$ in every case, that is $3\zeta'+\omega'\le8x-4$. The exchange gives $\zeta'+3\omega'\le8y-4$. We add the two inequalities and obtain $x+y\ge1+\frac s2$. Hence
\[
\ell(x(P))=3x+3y+3(\zeta_A+\omega_B)+\tfrac32s=12(x+y-1)+\tfrac32s\ge\tfrac{15}2s\ge0 .
\]
Suppose that $\ell(x(P))=0$. Then $s=0$, $x+y=1$ and $\zeta'=-\omega'=4x-2$. All pairs $kl$ except $k_0l_0$ have $x_{kl}<0$, and $x_{k_0l_0}=0$. As above $U_A$ and $U_B$ have positive exponents, so $U=E$ says $E=m_{k_0}m_{l_0}P$ with $P=P_{k_0l_0}$. Let $Z'$ and $W'$ be the leading coefficients of $z_{k_0l_0}$ and $w_{k_0l_0}$, and $c=m_{k_0}m_{l_0}P^3$. By \eqref{eq:subset} the centres of mass of $A$ and of $B$ have the exponent $\zeta'$ in $z$, with the coefficients $cZ'/M(A)$ and $-cZ'/M(B)$, and the centre of mass of $A$ has the exponent $\omega'$ in $w$, with the coefficient $cW'/M(A)$. Since $\zeta_B>\zeta'$, the coefficient of $z_{l_0}$ at the exponent $\zeta'$ is also $-cZ'/M(B)$, and $z_{k_0}$ has an exponent of at least $\zeta'$. In the identity $\sum_{k\in A}z_kG_k=U_A$ only the terms $\bigl(\sum_{k\in A}m_kz_k\bigr)\cdot cW'/M(A)$ and $-z_{k_0}\cdot cW'$ contribute at the exponent zero, because the others have exponents of at least $2x$ or of at least $-x_{kl}$ for a pair with $x_{kl}<0$, since $z_l$ has an exponent of at least $\zeta'$ and so $z_k$ one of at least $\zeta_{kl}$. So the coefficient of $z_{k_0}$ at the exponent $\zeta'$ is that of the centre of mass of $A$. Therefore $Z'=cZ'\bigl(1/M(A)+1/M(B)\bigr)$, and $c=M(A)M(B)/M$. It follows that $ME^3=(m_{k_0}m_{l_0})^2M(A)M(B)<\bigl(M(A)M(B)\bigr)^3<\sigma^3$, which contradicts \eqref{eq:hoelder}. This proves the lemma. \qed
\section{Degenerate triangles of the second kind}\label{sec:appsecond}

In this appendix we complete the proof of Proposition~\ref{prop:degtriangle}. Let $A=\{1,2,3\}$ and $B$ be the triangles at an end with diagram~$98$, let $B$ be a configuration of Euler, let $Y=\kappa X$ on $A$, and suppose that $\sum_{k<l\in A}(m_k+m_l)P_{kl}^3=\frac12$. We may assume that $M(A)=1$ and, after a scaling, that $Y=X$. Put
\[
y_1=X_2-X_3,\qquad y_2=X_3-X_1,\qquad y_3=X_1-X_2,
\]
let $g_i$ be the product of the masses of the two bodies different from $i$, and let $\varepsilon_i/y_i$ with $\varepsilon_i=\pm1$ be the number $P_{kl}$ of these two bodies. For $Y=X$ and $\sum_km_kX_k=0$ the function $\Phi_A$ is $U+\frac12I$ with
\[
U=\sum_i\frac{\varepsilon_ig_i}{y_i},\qquad I=\sum_km_kX_k^2=\sum_ig_iy_i^2 .
\]
By the proof of Lemma~\ref{lem:degkinds} the matrix $N^{-1}L$ has the eigenvalues $0$, $1$ and $-\frac12$. Let $e$ be an eigenvector for $-\frac12$. The second derivative of $U+\frac12I$ at $X$ is the quadratic form with the matrix $2L+N$, which annihilates $e$. So $X$ is a degenerate critical point of $U+\frac12I$, in a direction that is not the one of the scaling. At $X$ we have $U=I=E_A$, and this number is not zero. Otherwise $X$ would span the space of all $v$ with $\sum_km_kv_k=\sum_km_kv_kX_k=0$, but $e$ lies in this space too.

\emph{A form of degree six.} If $y$ is multiplied by $s$, the function becomes $U/s+\frac12s^2I$. As a function of $s$ it has a nondegenerate critical point near $s=1$, with the value $\frac32(U^2I)^{1/3}$. So on the projective line $y_1+y_2+y_3=0$ the rational function $U^2I$ takes the value $E_A^3$ at the point $y^0$ of our solution at least three times. The number $E_A$ is real, because $E$ and $E_B$ are. The point $y^0$ is not real. Otherwise the solution would be real up to a cube root of unity, and it would be nondegenerate by Lemma~\ref{lem:degkinds}. So the value $E_A^3$ is taken at least three times at the complex conjugate point as well. With $T=y_1y_2y_3U$ we get
\begin{equation}\label{eq:sextic}
T^2I-E_A^3\,(y_1y_2y_3)^2=k\,q^3
\end{equation}
with a real number $k$ and a positive definite real quadratic form $q$. At $y_1=0$ the left side is positive, so $k>0$.

\emph{The signs $\varepsilon_i$ are not all equal.} Suppose that they are. After a change of the sign of $X$ they are $1$. The three points with $y_i=0$ divide the real projective line into three arcs. On the arc where $y_1$ and $y_2$ are positive $U$ tends to $+\infty$ at both ends. So $U^2I$ has a critical point on this arc that is not a simple zero of $U$: a minimum, or a point between the two zeros of $U$ or at their common place. The same holds for the other arcs. A rational function of degree six on the projective line has ten critical points, counted with multiplicity. Three of them are the double poles, two are the zeros of $U$, and $y^0$ and its conjugate count twice each. So only one is left for the three arcs, a contradiction.

\emph{The masses.} After a renaming and a change of the sign of $X$ we have $\varepsilon_1=-1$ and $\varepsilon_2=\varepsilon_3=1$. Let $a_1,a_2,a_3>0$ be the values of $q$ at $(0,1,-1)$, $(-1,0,1)$ and $(1,-1,0)$. At these points the second term of \eqref{eq:sextic} vanishes to order two, so $T^2I$ and $kq^3$ have the same value and the same derivative. At the first point this gives
\begin{equation}\label{eq:threevalues}
k\,a_1^3=g_1^2(g_2+g_3),\qquad\frac{2(\varepsilon_2g_2-\varepsilon_3g_3)}{\varepsilon_1g_1}+\frac{g_3-g_2}{g_2+g_3}=\frac{3(a_2-a_3)}{a_1},
\end{equation}
and at the other points the same holds with the indices permuted cyclically. Here $a_2-a_3$ has the sign of $g_2-g_3$, because $k(a_2^3-a_3^3)=(g_2-g_3)(g_1g_2+g_1g_3+g_2g_3)$. But the left side of the second relation is $-(g_2-g_3)\bigl(\frac2{g_1}+\frac1{g_2+g_3}\bigr)$. Hence $g_2=g_3$ and $a_2=a_3$, that is, $m_2=m_3$. Put $r=g_1/g_2=m_2/m_1$. The values at the first two points and the second relation at $(-1,0,1)$ now say
\[
\Bigl(\frac{a_1}{a_2}\Bigr)^3=\frac{2r^2}{1+r},\qquad\frac{3a_1}{a_2}=\frac{2(1-r-r^2)}{1+r} .
\]
So $z=r+r^2$ satisfies $27z^2=4(1-z)^3$, that is, $(1-4z)(z+2)^2=0$. Hence $r+r^2=\frac14$ and $a_1=2ra_2$, and $q$ is a multiple of $(1-r)y_1^2+r(y_2^2+y_3^2)$, because a quadratic form in two variables is determined by its values at three points. Its zeros are $(-2\cos\varphi,e^{\pm i\varphi},e^{\mp i\varphi})$ with $\cos2\varphi=r-1$. Up to complex conjugation and a common factor this means
\[
X_1=-2im_2\sin\varphi,\qquad X_2=-\cos\varphi+im_1\sin\varphi,\qquad X_3=\cos\varphi+im_1\sin\varphi .
\]
So there is only one shape, and its masses are $m_1:m_2:m_3=(2+2\sqrt2):1:1$.

\emph{The relation of order one.} The kernel of the Hessian of $\Phi_A$ is spanned by the tangent vector $(X,-X)$ and by $(e,e)$. By \eqref{eq:T1} and Theorem~\ref{thm:orders}(d) $dV$ vanishes on both. In the notation of the proof of Proposition~\ref{prop:degtriangle} this says that $\sum_jm_jv_jx_jW_j/X_j=0$ for $v=X$ and for $v=e$. The multiples of $(1,1,1)$ are the only vectors that are orthogonal to $X$ and to $e$ in this sense. So $x_jW_j/X_j$ does not depend on $j$, and neither does $W_j^2/X_j^3$. Put $w=X_3/X_1$. Since $X_1$ is imaginary and $X_2=-\bar X_3$, the numbers $W_3^2/W_1^2=w^3$ and $W_2^2/W_1^2$ are complex conjugate. We have $w=-a+ib$ with
\[
a=\frac{m_1}{2m_2}=\frac1{2r}=\sqrt2+1,\qquad b^2=\frac{\cot^2\varphi}{4m_2^2}=\frac1{2r(2-r)}=\frac a{2-r} .
\]
So $1<b^2<a$, and the imaginary part $b(3a^2-b^2)$ of $w^3$ is not zero. Hence $W_2^2$ and $W_3^2$ are two different ones of the four numbers $(\alpha\pm i\beta)^2$, $(\alpha\pm i\beta')^2$ in that proof, up to a common real factor, and they have the same modulus. So they are complex conjugate, and $W_1^2$ is real, which leaves only $\beta'=0$ and $W_1^2=\alpha^2$. It follows that $w^3=(1+it)^2$ with a real number $t$, and $|w^3|+\re w^3=2$. But $|w|>a$ and $\re w^3=-a^3+3ab^2$, so $|w^3|+\re w^3>3ab^2>6$. This contradiction completes the proof of Proposition~\ref{prop:degtriangle}. \qed
\section{The solutions with \texorpdfstring{$e^3=f^3=1$}{equal cubes}}\label{sec:appcubes}

In \S\ref{ss:block} we said that for $e^3=f^3=1$ and $m_4P_{14}^3\ne1$ the relation \eqref{eq:T1shared} holds only if $m_1=m_2=m_3$. The formal proof treats this case with exact arithmetic. Here we describe an elimination by which a reader can check it.

Put $V_i=Y_i-Y_4$, so that $X_iV_i=\kappa\eta_i$ with $\eta_i^3=1$ and $\kappa\ne0$, and let $(i,j,k)$ run through the cyclic permutations of $(1,2,3)$. The bodies $1,2,3$ form a complex central configuration by themselves, up to a scaling, and Lemma~\ref{lem:three} leaves two types.

If the configuration is of Lagrange type, the three numbers $P_{jk}^3$ are equal. So there are cube roots of unity $\theta_i$ and a number $\delta\ne0$ with $(X_j-X_k)(V_j-V_k)=\kappa\delta\theta_i$. Hence $X_j/X_k$ is a root $r$ of
\[
\eta_kr^2-(\eta_j+\eta_k-\delta\theta_i)\,r+\eta_j=0,
\]
and the relation of Cayley and Menger for the points $(X_i,V_i)$ and $(0,0)$ is a quadratic equation for $\delta$,
\[
\theta_1\theta_2\theta_3\,\delta^2-\delta\sum_i\eta_i\theta_i(\theta_j+\theta_k-\theta_i)=\sum_i\bigl(\eta_i\theta_i(\eta_j+\eta_k-\eta_i)-\eta_j\eta_k\theta_i\bigr).
\]

If the configuration is collinear, then $V_i=\lambda X_i+c$, and $P_{jk}=\epsilon_i\lambda^{-1/2}(X_j-X_k)^{-1}$ with $\epsilon_i=\pm1$. We eliminate $\lambda$ and $c$ from the equations $X_iV_i=\kappa\eta_i$. The $X$-equations say that $X$ is a multiple of the vector product of $(m_i)_i$ and $(\epsilon_i(X_j-X_k)^{-2})_i$, so its scalar products with these two vectors are zero. The first one is $\sum_im_iX_i=0$, and the masses drop out of the second one. We get
\[
\sum_i\eta_iX_jX_k(X_k-X_j)=0,\qquad\sum_i\frac{\epsilon_iX_i}{(X_j-X_k)^2}=0 .
\]
Here the $\eta_i$ are not all equal, because $\sum_iX_jX_k(X_k-X_j)=(X_1-X_2)(X_2-X_3)(X_3-X_1)\ne0$.

So in both cases the masses do not occur in the equations for the shape. A common factor of the $\eta_i$ or of the $\theta_i$ and a common sign of the $\epsilon_i$ change nothing. Up to these, the names of the bodies and complex conjugation there are $13$ systems of the first kind and $5$ of the second. Each has finitely many solutions up to a scaling of $X$, at most four of the first kind and at most eight of the second. The masses follow from $\sum_im_iX_i=0$, and they are positive only if $0$ lies inside the triangle $X_1,X_2,X_3$. Besides $m_1=m_2=m_3$ this happens for the nine shapes of Table~\ref{tab:cubes}.

With $u_i=X_i^{-1/2}$ the first equation of \eqref{eq:pairs} implies $|m_iu_i|=|m_ju_j\pm m_ku_k|$ for some $i$ and one of the signs, because $\gamma_1,\gamma_2,\gamma_3$ have the same modulus and at least two of them are equal. The last column of the table shows the least of the six numbers $\bigl||m_iu_i|^2-|m_ju_j\pm m_ku_k|^2\bigr|$. None of them is zero. The fourth line is the closest case. There, with $\omega=e^{2\pi i/3}$,
\[
X_1=-\tfrac12\bigl(1+\sqrt{1-4\omega^2}\,\bigr),\qquad X_2=-\tfrac12\bigl(\omega+\sqrt{\omega^2-4\omega}\,\bigr),
\]
and the two squares are $0.994741\ldots$ and $0.994914\ldots$

\begin{table}[ht]
\centering\small
\begin{tabular}{@{}lllrrl@{}}
\toprule
type & $m_1$ & $m_2$ & $X_1$ & $X_2$ & least difference\\
\midrule
Lagrange & $0.178154$ & $0.422082$ & $-3.49117-1.05376i$ & $-0.89564+0.44477i$ & $0.7399$\\
 & $0.178154$ & $0.422082$ & $2.65816-2.49656i$ & $-3.49117+1.05376i$ & $0.7864$\\
 & $0.178154$ & $0.756071$ & $3.39233-4.47206i$ & $-2.12196+1.05376i$ & $0.6297$\\
 & $0.339314$ & $0.803904$ & $-1.47356-0.44477i$ & $-0.62196+0.18773i$ & $0.000173$\\
collinear & $0.073731$ & $0.073731$ & $-6.78138-1.11678i$ & $-6.78138+1.11678i$ & $0.9954$\\
 & $0.129150$ & $0.626528$ & $-1.68509-1.30025i$ & $-1.24874+0.26803i$ & $0.5958$\\
 & $0.177257$ & $0.262825$ & $-2.80266-0.87264i$ & $-1.91462+0.58854i$ & $0.9181$\\
 & $0.203422$ & $0.203422$ & $-2.45794-1.26994i$ & $-2.45794+1.26994i$ & $0.9422$\\
 & $0.246942$ & $0.854616$ & $-0.08947-0.83780i$ & $-1.14426+0.24208i$ & $0.0182$\\
\bottomrule
\end{tabular}

\smallskip
\caption{The shapes with $e^3=f^3=1$, $m_4P_{14}^3\ne1$ and three positive masses that are not all equal, with $m_3=X_3=1$, up to the names of the bodies and complex conjugation. The numbers are rounded.}\label{tab:cubes}
\end{table}
\section{Four balanced bodies on a line}\label{sec:appline}

We prove Proposition~\ref{prop:balancedfour} for the solutions in which $Y$ is a multiple of $X$. For $c=0$ the equations \eqref{eq:sixtysix} allow scalings of $X$ and of $Y$ separately, so we may assume $Y=X$. Then $P_{kl}=\sigma_{kl}/(X_k-X_l)$ with $\sigma_{kl}=-\sigma_{lk}=\pm1$, and the equation of a body $k\in Q$ is $\sum_{l\ne k}\sigma_{kl}m_l(X_k-X_l)^{-2}=0$.

\emph{$X$ is real, up to a rotation.} Otherwise $0$ lies inside the triangle $X_1X_2X_3$, because $\sum_{k\le3}m_kX_k=0$. For $k\ne l$ in $\{1,2,3\}$ let $\beta_{kl}$ be the angle at $X_k$ in the triangle with the vertices $0,X_k,X_l$. We multiply the equation of $k\le3$ by $X_k^2$ and take the imaginary part, to which body $4$ does not contribute. By the law of sines, applied to these triangles and to $\sum m_kX_k=0$, it says that
\[
\frac{\sigma_{kl}\cos\beta_{kl}}{|X_k-X_l|^3}=\frac{\sigma_{kj}\cos\beta_{kj}}{|X_k-X_j|^3}\qquad(\{k,l,j\}=\{1,2,3\}).
\]
The product of these equations for $(k,l,j)=(1,2,3)$, $(2,3,1)$, $(3,1,2)$ is
\[
\cos\beta_{12}\cos\beta_{23}\cos\beta_{31}=-\cos\beta_{13}\cos\beta_{21}\cos\beta_{32}.
\]
The six angles add up to $\pi$. None of them is a right angle, because then both angles at the same vertex would be. So exactly one of them is obtuse, say $\beta_{12}=\frac\pi2+\varepsilon$, and the five others add up to $\frac\pi2-\varepsilon$. Hence $\cos\beta_{13}\cos\beta_{21}\cos\beta_{32}\ge\cos(\beta_{13}+\beta_{21}+\beta_{32})>\sin\varepsilon=|\cos\beta_{12}|$, a contradiction.

So let $X$ be real. Then $I_0=\sum m_kX_k^2>0$, which is (a).

(b) Put $c_{kl}=m_km_lP_{kl}^3$ and $(Lv)_k=\sum_{l\in Q\setminus k}c_{kl}(v_k-v_l)$ for $v\in\C^4$. As in the proof of Proposition~\ref{prop:second}, $\mathcal H$ is the restriction of $\frac14\bigl(\begin{smallmatrix}3L&L\\L&3L\end{smallmatrix}\bigr)$ to vectors whose components at body $4$ are zero, and a kernel vector consists of two vectors in the kernel of $L$, because the components of $Lv$ have the sum zero, so that the equation of body $4$ holds as well. This kernel contains $(1,1,1,1)$ and $X$. If (b) were wrong, $L$ would have rank one, and $P_{12}P_{34}$, $P_{13}P_{24}$ and $P_{14}P_{23}$ would have the same absolute value. Then the same would be true for the real numbers $(X_1-X_2)(X_3-X_4)$, $(X_1-X_3)(X_4-X_2)$ and $(X_1-X_4)(X_2-X_3)$. But their sum is zero, a contradiction.

(c) We show that $\sum_km_kw_k=0$ and \eqref{eq:T1shared} do not hold together. The numbers $|1+is_k\rho|$ in \eqref{eq:T1shared} are equal. So \eqref{eq:T1shared} implies that the three numbers $A_k=m_k|X_k|^{-1/2}$ satisfy the triangle inequalities. We may assume that $X_1<0<X_2<X_3$. Put $d_{kl}=|X_k-X_l|$ and $P_{kl}=s_{kl}/d_{kl}$ with $s_{kl}=s_{lk}=\pm1$ and $s_{14}=1$. (A common change of the signs of the $P_{kl}$ only turns $w$ into $-w$.) The equations say that the forces $s_{kl}m_km_l/d_{kl}^2$, which are attracting for $s_{kl}=1$, are in equilibrium.

\emph{Case} 1: $s_{24}=s_{34}=1$. The function $m_2(X_2/|X_1|)^\nu+m_3(X_3/|X_1|)^\nu$ of $\nu$ is strictly convex. It takes the value $m_1$ at $\nu=1$ by the centre of mass and at $\nu=-2$ by the equation of body $4$. So it is smaller than $m_1$ at $\nu=-\frac12$, and $A_2+A_3<A_1$.

\emph{Case} 2: $s_{24}=-1$. By the equation of body $4$ we have $s_{34}=1$ and
\[
\frac{m_3}{X_3^2}=\frac{m_1}{X_1^2}+\frac{m_2}{X_2^2} .
\]
If $s_{23}=1$, the equation of body $2$ gives $m_1/d_{12}^2>m_3/d_{23}^2$, but $m_1/d_{12}^2<m_1/X_1^2<m_3/X_3^2<m_3/d_{23}^2$. So $s_{23}=-1$, and the equations of the bodies $2$ and $1$ are
\[
\frac{m_3}{d_{23}^2}=\frac{m_4}{X_2^2}-s_{12}\frac{m_1}{d_{12}^2},\qquad\frac{m_4}{X_1^2}=-s_{12}\frac{m_2}{d_{12}^2}-s_{13}\frac{m_3}{d_{13}^2} .
\]
If $s_{12}=1$, then $m_4<m_3$ and $m_3/d_{23}^2<m_3/X_2^2$. If $s_{12}=-1$, then $m_4<m_2+m_3$ and $m_3/d_{23}^2<(m_2+m_3)/X_2^2+m_1/X_1^2=m_3/X_2^2+m_3/X_3^2$. In both cases $p=X_2/X_3$ satisfies $(1-p)^{-2}<p^{-2}+1$, and it follows that $p<0.54$. Let $\mu=m_2/m_3$. Then $\mu<p^2$, $A_2=\mu p^{-1/2}A_3$ and $A_1^2=(m_1|X_1|)(m_1/X_1^2)=(1+\mu p)(1-\mu p^{-2})A_3^2$. Since $p^{-2}-p>2p^{-1/2}$ for $p<0.54$, this is less than $(1-\mu p^{-1/2})^2A_3^2$, and $A_1+A_2<A_3$.

\emph{Case} 3: $s_{24}=1$ and $s_{34}=s_{13}=-1$. Let $a=(w_1,w_2,w_3,0)$. The definition of $w$ says that $(La)_k=\frac32m_k$ for $k\le3$, so $\sum_km_kw_k=\frac23\langle a,La\rangle$. Since $(1,1,1,1)$ and $X$ lie in the kernel of $L$, the form $\langle v,Lv\rangle=\sum_{k<l}c_{kl}(v_k-v_l)^2$ is $\alpha D_1^2+2\beta D_1D_2+\gamma D_2^2$ with
\[
D_1=\frac{v_4-v_1}{d_{14}}-\frac{v_2-v_4}{d_{24}},\qquad D_2=\frac{v_2-v_4}{d_{24}}-\frac{v_3-v_2}{d_{23}},\qquad\beta=-d_{14}d_{23}c_{13},
\]
$\alpha=d_{14}^2(c_{12}+c_{13}+c_{14})$ and $\gamma=d_{23}^2(c_{13}+c_{23}+c_{34})$, as one sees from the coefficients of $v_1^2$, $v_1v_3$ and $v_3^2$. The equations $\sum_lc_{1l}d_{1l}=0$ and $\sum_lc_{3l}d_{3l}=0$ of the bodies $1$ and $3$ give
\[
c_{12}+c_{13}+c_{14}=\frac{|c_{13}|d_{23}+c_{14}d_{24}}{d_{12}},\qquad c_{13}+c_{23}+c_{34}=\frac{|c_{13}|d_{12}+|c_{34}|d_{24}}{d_{23}} .
\]
So $\alpha\gamma>\beta^2$ and $\alpha>0$. The form is positive modulo the kernel of $L$, and $La\ne0$. Hence $\sum_km_kw_k>0$.

\emph{Case} 4: $s_{24}=s_{13}=1$ and $s_{34}=-1$. The equation of body $1$ gives $s_{12}=-1$ and $m_2/d_{12}^2>m_4/X_1^2>m_4/d_{12}^2$. If $s_{23}=1$, the equation of body $3$ gives $m_4/X_3^2>m_2/d_{23}^2>m_2/X_3^2$, a contradiction. So $s_{23}=-1$. We scale $X_1=-1$ and put $u=X_2$ and $v=X_3$. The equation of body $4$ and the centre of mass, $m_2u^{-2}=m_1+m_3v^{-2}$ and $m_1=m_2u+m_3v$, give $u<1$ and
\[
\frac{m_1}{m_2}=\frac{u^3+v^3}{u^2(1+v^3)},\qquad\frac{m_3}{m_2}=\frac{v^2(1-u^3)}{u^2(1+v^3)} .
\]
Since $m_4>0$, the equations of the bodies $3$ and $1$ say that $m_1/(1+v)^2>m_2/(v-u)^2$ and $m_2/(1+u)^2>m_3/(1+v)^2$, that is,
\begin{equation}\label{eq:linecase}
(v-u)^2(u^3+v^3)>u^2(1+v)^2(1+v^3)>v^2(1+u)^2(1-u^3) .
\end{equation}
Put $U=u^{3/2}$ and $W=v^{3/2}$. One computes that $A_1>A_2+A_3$ is equivalent to $(W+1)(U-1)\bigl(U-W\frac{W-1}{W+1}\bigr)>0$, that is, to $W(W-1)>U(W+1)$, and this holds if $W\ge1+2U$. The first inequality in \eqref{eq:linecase} implies $v-u>u(1+v)$, so $v>2$ if $u\ge\frac12$, and then $W(W-1)>W+1$. If $u<\frac12$ and $v\ge\frac32$, then $W>1.8>1+2U$. If $u<\frac12$ and $v<\frac32$, then $(1-u/v)^{-2}>1+\frac43u$, and by \eqref{eq:linecase}
\[
W^2=v^3>(1+u)^2(1-u^3)\bigl(1+\tfrac43u\bigr)-u^3>(1+2u^{3/2})^2 .
\]
So $A_1>A_2+A_3$ in all cases. \qed
\section*{Index of notation}

\begin{center}\small
\begin{tabular}{@{}l>{\raggedright\arraybackslash}p{0.60\linewidth}l@{}}
\toprule
$z_k,w_k,p_{kl}$ & coordinates of a complex configuration, $z_{kl}=z_k-z_l$ & \eqref{eq:sys}\\
$U$, $J$, $E$ & potential, moment of inertia, energy (the constant value of $U$) & \S\ref{ss:equations}\\
$M$, $\sigma$, $h(A)$ & $\sum m_k$, $\sum m_km_l$, lower bound for the energy of the set $A$ & \eqref{eq:h}\\
$e(f)$, $\lc fe$ & exponent of $f$ at an end, coefficient of $f$ at the exponent $e$ & \S\ref{ss:ends}\\
$\zeta_{kl},\omega_{kl},x_{kl}$ & exponents of $z_{kl}$ and $w_{kl}$, and their mean & \S\ref{ss:ends}\\
$\ell(x)$ & sum of the fifteen $x_{kl}$ & Prop.~\ref{prop:balance}\\
$Z_{kl},W_{kl},P_{kl}$ & leading coefficients of $z_{kl}$, $w_{kl}$, $p_{kl}$ & \S\ref{ss:short}\\
$T(a,b;c)$ & special type of an end & \S\ref{ss:twenty}\\
$\tau$ & inverse of the distance of the clusters & \S\ref{ss:split}\\
$X_k$, $Y_k$ & far and near coordinate & \eqref{eq:XY}\\
$\Phi=U+\frac12J$, $\Phi_A$ & function whose critical points are the configurations, the same for a cluster & \S\ref{ss:reduced}\\
$D_{kl}$, $V$, $R$ & leading coefficient of $p_{kl}$ between the clusters, coefficients of $\tau$ and $\tau^2$ in $\Phi$ & \eqref{eq:Phitau}\\
$\xi$, $c_j$ & response of the clusters, coefficient of the critical value; $c_j=0$ is the relation of order $j$ & Thm.~\ref{thm:orders}\\
$g(\tau,s)$, $C(\tau,s)$ & reduced function and its cubic form at a degenerate solution & Prop.~\ref{prop:degenerate}\\
$\rho$, $\varepsilon_k$, $s_k$ & $(m_6/m_5)^{3/2}$ and signs in the relation of order one & \eqref{eq:T188}, \eqref{eq:T1shared}\\
$d_k$, $R_{kl}$ & numbers of Dziobek, $R_{kl}=P_{kl}^{-2}$ & Lemma~\ref{lem:dziobek}\\
$x_k$, $u_k$; $e,f,\delta_{kl}$ & ratios of the $X_k$ and of their inverse roots; ratios of the $P_{kl}$ & \S\ref{ss:block}\\
$S$, $I_0$ & moment and moment of inertia of the small cluster & \eqref{eq:S}, \eqref{eq:I0}\\
$\mathcal B$, $T_j$ & set of parameters of a cover, the numbers that are tested & \S\ref{ss:form}\\
\bottomrule
\end{tabular}
\end{center}

\section*{Data availability}
\DataAvailability

\section*{\ToolsHeading}
\ToolsStatement

\bibliographystyle{amsplaindoi}
\bibliography{refs}

\end{document}